\documentclass[12pt,letterpaper]{article}

\usepackage[letterpaper,margin=1in]{geometry}

\usepackage{algorithm}
\usepackage{algpseudocode}
\usepackage{tikz}
\usetikzlibrary{arrows.meta,positioning}
\usepackage{hyperref}
\usepackage{amsmath,amssymb,amsthm}
\usepackage{natbib}

\newcommand{\fbeta}{f_{\beta_\phi}}
\newcommand{\gbeta}{g_{\beta_\psi}}
\newcommand{\tphi}{\tilde{\phi}}
\newcommand{\tpsi}{\tilde{\psi}}
\newcommand{\ystar}{y^*_{\beta_\phi}}
\newcommand{\wstar}{w^*_{\beta_\psi}}
\newcommand{\bphi}{\beta_\phi}
\newcommand{\bpsi}{\beta_\psi}
\DeclareMathOperator{\prox}{prox}
\DeclareMathOperator{\dist}{dist}
\providecommand{\argmin}{}
\providecommand{\argmax}{}
\renewcommand{\argmin}{\mathop{\mathrm{arg\,min}}}
\renewcommand{\argmax}{\mathop{\mathrm{arg\,max}}}

\definecolor{crevgreen}{rgb}{0.00,0.39,0.00}
\newcommand{\crev}[1]{{\color{black}#1}}
\definecolor{nrevblue}{rgb}{0.00,0.20,0.80}
\newcommand{\nrev}[1]{{\color{black}#1}}

\newsavebox{\theorembox}
\newsavebox{\lemmabox}
\newsavebox{\defnbox}
\newsavebox{\corollarybox}
\newsavebox{\propositionbox}
\newsavebox{\remarkbox}
\newsavebox{\assbox}
\savebox{\theorembox}{\noindent\bf Theorem}
\savebox{\lemmabox}{\noindent\bf Lemma}
\savebox{\defnbox}{\noindent\bf Definition}
\savebox{\corollarybox}{\noindent\bf Corollary}
\savebox{\propositionbox}{\noindent\bf Proposition}
\savebox{\remarkbox}{\noindent\bf Remark}
\savebox{\assbox}{\noindent\bf Assumption}

\newtheorem{assumption}{Assumption}
\newtheorem{definition}{Definition}
\newtheorem{theorem}{Theorem}
\newtheorem{lemma}[theorem]{Lemma}
\newtheorem{proposition}[theorem]{Proposition}
\newtheorem{corollary}[theorem]{Corollary}
\newtheorem{remark}{Remark}

\numberwithin{assumption}{section}
\numberwithin{definition}{section}
\numberwithin{theorem}{section}
\numberwithin{remark}{section}

\usepackage{hyperref}
\hypersetup{colorlinks=true,citecolor=blue,linktocpage=true,breaklinks=true}

\allowdisplaybreaks

\title{\Large Max-Structured Nonsmooth Nonconvex Semi-Infinite Optimization}

\author{
  Cody Melcher\thanks{School of Mathematical Sciences, University of Arizona, Tucson, AZ, USA. \texttt{cmelcher@arizona.edu}} 
  \quad
  \quad
  Erfan Yazdandoost Hamedani \thanks{Department of Systems and Industrial Engineering, University of Arizona, Tucson, AZ, USA. \texttt{\{afrooz, erfany\}@arizona.edu}}
}
\date{}

\begin{document}
\maketitle
\begin{abstract} 
We study a class of nonsmooth nonconvex constrained optimization problems in which the objective and the constraint are max-functions of smooth functions that are merely concave in the maximization variables, so that the constraint is semi-infinite. We propose an inexact dynamic barrier primal-dual method whose direction-finding subproblem relaxes a normalized dynamic barrier constraint through a penalized slack variable. The subproblem is feasible at every iterate and is solved through a one-dimensional concave dual problem, which admits a closed-form solution when the primal domain is the whole space. Under a {\L}ojasiewicz-type regularity condition with exponent $\theta\in[1/2,1)$, we show that the proposed method computes an $\mathcal O(\varepsilon)$-KKT point within $\mathcal O(\varepsilon^{-2/(1-\theta)})$ outer iterations and $\mathcal O(\varepsilon^{-3/(1-\theta)}\log(1/\varepsilon))$ inner gradient evaluations; for $\theta=1/2$, these bounds are $\mathcal O(\varepsilon^{-4})$ and $\mathcal O(\varepsilon^{-6}\log(1/\varepsilon))$. Numerical experiments on safe reinforcement learning illustrate the behavior of the method.
\end{abstract}

\section{Introduction}\label{sec:intro}
Modern machine learning and AI systems are increasingly deployed in settings where robustness, fairness, and safety requirements \crev{must be enforced explicitly} \citep{abrecht2024deep,tran2021differentially}. These requirements can be incorporated into optimization models \crev{through} worst-case objectives, as in min-max formulations, \crev{through} constraints that must hold uniformly over a continuum of inputs or perturbations, or both \citep{kuhn2025distributionally,goodfellow2014explaining}. At the same time, \crev{modern learning models are highly nonlinear and heavily parameterized, which leads to high-dimensional nonconvex optimization problems} \citep{dauphin2014identifying,li2018visualizing}.

These considerations motivate the problem class studied in this paper, \crev{namely nonsmooth nonconvex optimization problems with a max-structured objective and a semi-infinite constraint}. Specifically, we consider
\begin{align}\label{original-problem}
    \min_{x\in X}~ f(x) \quad \text{s.t.}\quad g(x)\leq 0,
\end{align}
where the objective and the constraint are \crev{max-functions},
\begin{align}\label{eq:envelopes-intro}
    f(x)\triangleq\max_{y\in Y} \phi(x,y),
    \qquad
    g(x)\triangleq\max_{w\in W} \psi(x,w).
\end{align}
We assume that $\phi:\mathbb{R}^n\times\mathbb{R}^m\rightarrow \mathbb{R}$ and $\psi:\mathbb{R}^n\times\mathbb{R}^\ell\rightarrow\mathbb{R}$ are continuously differentiable, possibly nonconvex in $x$, and merely concave in $y$ and $w$, respectively. The set $X\subseteq\mathbb R^n$ is nonempty, closed, and convex, \crev{and the Euclidean projection $\Pi_X$ onto $X$ can be computed}. Further, the sets $Y\subseteq\mathbb{R}^m$ and $W\subseteq\mathbb{R}^\ell$ are nonempty, convex, and compact. The maximization over $Y$ gives the worst-case objective, while
$g(x)\leq 0$ \crev{holds if and only if} $\psi(x,w)\leq 0$ for all $w\in W$,
so the single constraint $g(x)\leq 0$ represents an infinite family of constraints indexed by $W$. Problem~\eqref{original-problem} is therefore a nonconvex semi-infinite problem with a max-structured objective and constraint.

Although $\phi$ and $\psi$ are smooth, \crev{the max-functions} in \eqref{eq:envelopes-intro} are generally not. Without strong concavity in the maximization variables, the maximizers need not be unique, and therefore $f$ and $g$ may be nondifferentiable. \crev{Consequently, gradient-based methods for smooth constrained optimization do not apply directly to \eqref{original-problem}. A second difficulty is verifying feasibility: a candidate solution must satisfy infinitely many constraints indexed by $W$, which requires solving the inner maximization problem that defines $g(x)$. A third difficulty is the nonconvexity of the constraint in $x$. For general nonconvex constraints, computing a feasible point is itself a nonconvex problem; complexity guarantees for approximate stationary points are therefore established either for methods initialized sufficiently close to the feasible set or under a regularity condition on the constraint function. We return to this point in Section~\ref{RegularityConditionsSection}.}


\crev{Next, we review related work in the main areas connected to problem~\eqref{original-problem}.}

\subsection{Literature Review}\label{sec:litrev}

\textbf{Nonconvex constrained optimization.}
Consider the smooth constrained problem
\crev{$\min_{x\in X} h(x)$ subject to $G(x)\leq 0$,
where $h$ and $G$ are continuously differentiable, $h$ is nonconvex, $G$ may also be nonconvex,} and $X$ is closed and convex. When \crev{$G$} is affine or convex, augmented Lagrangian methods \citep{hestenes1969multiplier,hong2016convergence} and penalty methods \citep{kong2019complexity} \crev{are standard, and nonasymptotic guarantees for computing approximate Karush--Kuhn--Tucker (KKT) points are available \citep{hong2016convergence,kong2019complexity}. For nonconvex $G$, convergence to an approximate KKT point has been established under a constraint qualification, a regularity or error bound condition, or an initialization sufficiently close to the feasible set} \citep{de2022constrained,ma2020quadratically,li1485rate}.

More recently, dynamic barrier methods have been proposed for smooth nonconvex constrained problems \citep{gong2021bi}. Instead of using a fixed penalty parameter, these methods compute the primal direction from a small quadratic program that enforces sufficient decrease of the constraint violation. The same subproblem determines the multiplier at each iteration. \crev{The method proposed in this paper uses a subproblem of this type and additionally accounts for nonsmooth max-functions, a closed convex set $X$, and inexact solutions of the two inner maximization problems.}

\textbf{Nonsmooth optimization.}
\crev{Many applications lead to nonsmooth problems} \citep{chen2010smoothing,phan2012nonsmooth,iutzeler2020nonsmoothness,bian2025flash,bolte2021nonsmooth}, motivating a long line of work based on subdifferential calculus and variational analysis \citep{clarke1990optimization,rockafellar1994nonsmooth}. Common approaches include subgradient, smoothing, and proximal methods. Subgradient methods replace the gradient at each iteration with an element of the subdifferential. \crev{Although these methods are simple to implement, their performance depends on the selected subgradients, and convergence can be slow} \citep{bagirov2013subgradient}. Smoothing methods replace the nonsmooth function with a smooth surrogate controlled by a smoothing parameter. \crev{This parameter must balance the approximation error against the smoothness of the surrogate} \citep{nesterov2005smooth,chen2012smoothing}. Finally, proximal methods replace the gradient update with a proximal subproblem involving either the full objective or its nonsmooth component. \crev{These methods are practical only when the proximal subproblem can be solved efficiently} \citep{wang2013incremental,bolte2014proximal}. \crev{For a max-function, each function value or subgradient evaluation requires the solution of the associated maximization problem. Penalty methods based on the hinge function have recently been analyzed for problems with nonsmooth weakly convex constraints~\citep{yang2026singleloop}; these methods assume access to subgradients of the constraint functions and a uniform regularity condition at infeasible points, whereas in our setting the constraint function is available only through an inner maximization problem.}

\crev{Moreover, since $f$ and $g$ are weakly convex, problem~\eqref{original-problem} is also an instance of weakly convex constrained optimization. However, methods for that class assume direct access to function values and subgradients of $f$ and $g$, whereas here each such evaluation requires the solution of an inner maximization problem, whose cost must be included in the overall complexity.}

\textbf{Min-max optimization.}
Min-max, or saddle point, problems model adversarial interactions, robustness requirements, and, more broadly, optimization under noise, perturbations, or worst-case scenarios \citep{madry2017towards,ehrgott2014minmax,wang2019solving}. In the smooth convex-concave setting, primal-dual, extragradient, and optimistic gradient methods attain the optimal $\mathcal{O}(1/k)$ rate on the primal-dual gap \crev{\citep{hamedani2021primal,mokhtari2020convergence,chambolle2016ergodic}}. For problems that are nonconvex in $x$, existing analyses often assume strong concavity in the maximization variable. This assumption makes the inner maximizer unique and allows gradient descent-ascent and its variants to find an $\varepsilon$-stationary point in $\mathcal{O}(\kappa^2\varepsilon^{-2})$ iterations, where $\kappa$ is the ratio of the smoothness constant to the strong concavity constant \citep{lin2020gradient,xu2023unified}. In the weaker nonconvex-concave setting, two-timescale gradient descent-ascent requires $\mathcal{O}(\varepsilon^{-6})$ iterations \citep{lin2020gradient}, single-loop smoothing methods require $\mathcal{O}(\varepsilon^{-4})$ iterations \citep{zhang2020single}, and inexact proximal point methods require $\tilde{\mathcal{O}}(\varepsilon^{-3})$ gradient evaluations to find an $\varepsilon$-stationary point of the Moreau envelope \crev{of the max-function \citep{thekumparampil2019efficient,lin2020near,ostrovskii2021efficient}. Extending such results to the constrained problem \eqref{original-problem} requires controlling feasibility and complementary slackness together with stationarity, and the accuracy required from the inner maximization of the constraint depends on the multiplier.}

\textbf{Robust optimization.}
Robust optimization seeks a decision that performs well under the worst realization of uncertainty. A standard formulation takes the form
$\min_{x\in X}\sup_{y\in Y}\phi(x,y)$ \crev{subject to} $\sup_{w\in W}\psi(x,w)\le0$,
where $Y$ and $W$ \crev{are} uncertainty sets. When the model is convex and the uncertainty sets are polyhedral, ellipsoidal, or \crev{of another tractable form}, duality can replace the inner supremum with a finite-dimensional problem \citep{ben2002robust,bertsimas2011theory}. When a dual reformulation is unavailable, \crev{cutting-set} methods solve the problem over a finite subset of the uncertainty set and then add \crev{an} uncertainty realization that violates the current solution \citep{mutapcic2009cutting}. Sampling methods instead replace the uncertainty set with a finite sample \citep{campi2011sampling}. Distributionally robust optimization extends this framework by allowing the uncertainty to follow any distribution in \crev{an} ambiguity set $\mathcal{P}$\crev{, which leads to problems of the form $\min_x\allowbreak\sup_{P\in\mathcal{P}}\allowbreak\mathbb{E}_P[\mathcal L(x,\xi)]$ for a loss function $\mathcal L$}. In convex settings, duality can again convert the distributional supremum into a single-level problem \citep{delage2010distributionally,mohajerin2018data}. \crev{These approaches rely on convexity or on a finite approximation of the uncertainty sets.}

\textbf{Semi-infinite programming.}
Semi-infinite programming refers to finite-dimensional optimization problems with \crev{infinitely many constraints}. Charnes, Cooper, and Kortanek developed much of the early theory in the 1960s \citep{charnes1962duality,charnes1965representations}. For convex semi-infinite programs, common approaches include discretization, exchange methods, and penalty methods. Discretization replaces the continuous index set with a finite approximation \citep{blankenship1976infinitely}. Cutting-surface and exchange methods solve a finite restriction of the problem and then add constraints violated by the current solution \citep{hettich1993semi}. Finally, penalty methods move the constraint violation into the objective \citep{lin2014new} and solve the penalized problem. For nonconvex problems, adaptive discretization methods combine finite approximations of the index set with lower and upper bounds on the optimal value \citep{turan2025bounding}\crev{; \citet{djelassi2021recent} survey deterministic methods for nonconvex semi-infinite programs. In contrast, the complexity results in this paper are stated in terms of first-order oracle calls, including those used to solve the inner maximization problems, under a {\L}ojasiewicz-type regularity condition.}

\crev{Finally, the most closely related work is that of \citet{melcher2026semi}, who study the semi-infinite constrained min-max problem with $X=\mathbb R^n$ under the assumption that the inner maximization problems are strongly concave or satisfy a Polyak--{\L}ojasiewicz condition. In that setting, the max-functions $f$ and $g$ are differentiable, the search direction is obtained in closed form from a quadratic program with a single linear inequality, and approximate optimality is measured through the gradients of $f$ and $g$. However, this paper differs from \citep{melcher2026semi} in the problem class, in the algorithm, and in the analysis. First, the inner problems are merely concave, so that their maximizers may be nonunique and $f$ and $g$ may be nonsmooth. We address this difficulty through quadratic regularization of the maximization variables, which yields smooth regularized max-functions with an explicit bound on the error relative to the original problem. Second, we allow a general closed convex set $X$. The direction-finding subproblem of \citep{melcher2026semi} does not extend directly to this case as the subproblem may become infeasible. The subproblem proposed here is therefore different, and it is feasible at every iterate. Third, since $f$ and $g$ are nonsmooth, stationarity cannot be measured through their gradients and we use instead the Moreau envelope of a weakly convex Lagrangian function, and the guarantees established for the smooth regularized formulation must be translated into this measure for the original problem.}

\subsection{Applications}\label{sec:applications}

\textbf{Robust multi-task learning with task priorities.}\label{app}
Consider training a shared parameter vector $x\in\mathbb R^n$ across multiple tasks \crev{indexed by a finite set $\mathcal I$, where task $i\in\mathcal I$ has data $\mathcal D_i=\{\xi_j^i\}_{j=1}^{m_i}$ and a task-specific loss $\mathcal L_i(x,\xi_j^i)$. Learning shared parameters allows related tasks to transfer information, which can improve performance on tasks with limited data} \citep{caruana1997multitask}. Multi-task learning often treats all tasks equally, but this may not reflect the application. \crev{When some tasks have priority over others, one can optimize the primary tasks while requiring the loss on each secondary task to remain below a prescribed budget.} Additionally, the empirical distribution within each task may not accurately represent the data encountered after training. This uncertainty is handled by allowing the empirical weights for task $i$ to vary over a nonempty, convex, and compact set $Y_i\subseteq\Delta_{m_i}$\crev{, where $\Delta_d$ denotes the unit simplex in $\mathbb R^d$}.

Let \crev{$\mathcal I_0\subseteq\mathcal I$ index the primary tasks included in the objective\nrev{, and let} $\mathcal I_c\subseteq\mathcal I$ index the secondary tasks imposed as constraints\nrev{, with} loss budgets $b_i$ for $i\in\mathcal I_c$.} Setting $Y\triangleq\prod_{i\in\mathcal I_0}Y_i$, this problem can be formulated as 
\begin{align*}
\min_{x\in\mathbb R^n} \max_{y\in Y} \sum_{i\in\mathcal I_0} \sum_{j=1}^{m_i}y_j^{(i)}\crev{\mathcal L_i}(x,\xi_j^i)
\quad \text{s.t.}\quad
\nrev{\sum_{j=1}^{m_i}w_j^{(i)}\mathcal L_i(x,\xi_j^i) - b_i \leq 0,
\quad \forall w^{(i)}\in Y_i,\ i\in\mathcal I_c .}
\end{align*}
\crev{Note that this problem is of the form \eqref{original-problem} with \nrev{$\phi(x,y)=\sum_{i\in\mathcal I_0}\sum_{j}y_j^{(i)}\mathcal L_i(x,\xi_j^i)$ and
\begin{equation*}
\psi(x,w)=\sum_{i\in\mathcal I_c}\sum_{j=1}^{m_i}w_j^{(i)}\big(\mathcal L_i(x,\xi_j^i)-b_i\big),\qquad
W\triangleq\big\{[\nu_iu^{(i)}]_{i\in\mathcal I_c}\mid\nu\in\Delta_{|\mathcal I_c|},\ u^{(i)}\in Y_i,\ \forall i\in\mathcal I_c\big\}.
\end{equation*}
The set $W$ is convex and compact, and since $Y_i\subseteq\Delta_{m_i}$, the maximum of $\psi(x,\cdot)$ over $W$ is the largest left-hand side of the constraints above.} If each loss is smooth in $x$, then $\phi$ and $\psi$ are smooth in $x$ and affine, hence concave but not strongly concave, in the weights. The resulting max-functions $f$ and $g$ are therefore nonsmooth in general.}

\textbf{Semi-infinite safe reinforcement learning.}
A second application, \crev{motivated by \citet{zhang2025exchange},} is safe reinforcement learning, which seeks a policy that achieves good performance while keeping the cumulative cost of unsafe behavior below a prescribed limit. \crev{Several reward functions measure different aspects of performance, and a family of safety costs represents different ways in which unsafe behavior may arise or be evaluated. Since the relative importance of the rewards may be uncertain, and safety may need to hold under several cost functions or operating conditions, we consider adversarial weights over the reward criteria and require the safety constraint to hold for every index $w\in W$. Consider a discounted Markov decision process with state space $\mathcal S$, action space $\mathcal A$, transition kernel $P$, initial distribution $p_0$, and discount factor $\varrho\in(0,1)$, and let $\pi_x$ be a policy parameterized by $x\in\mathbb R^n$. For reward functions $r_i:\mathcal S\times \mathcal A\to\mathbb R$, $i=1,\dots,m$, the discounted returns are $J_i(x)\triangleq\mathbb E_{p_0,\pi_x,P}\big[\sum_{t=0}^{\infty}\varrho^t r_i(\mathrm{s}_t,\mathrm{a}_t)\big]$, where $(\mathrm{s}_t,\mathrm{a}_t)$ denotes the state-action pair at time $t$. For a safety specification indexed by $w\in W$ with cost function $c_w:\mathcal S\times\mathcal A\to\mathbb R$ and budget $b(w)$, the discounted safety cost is $J_c(x,w)\triangleq\mathbb E_{p_0,\pi_x,P}\big[\sum_{t=0}^{\infty}\varrho^t c_w(\mathrm{s}_t,\mathrm{a}_t)\big]$. The robust semi-infinite safe reinforcement learning problem is
\begin{align}\label{eq:safe-rl}
\min_{x\in\mathbb R^n}\max_{y\in\Delta_m}\ -\sum_{i=1}^{m}y_iJ_i(x) \quad \text{s.t.}\quad  J_c(x,w)-b(w)\leq 0, \quad\forall w\in W,
\end{align}
where $y$ collects the adversarial weights over the reward criteria. The objective is linear, hence concave, in $y$ over the simplex $\Delta_m$. When the safety cost is a mixture $c_w=\sum_{j=1}^{\ell} w_j c_j$ over a convex compact set $W\subseteq\mathbb R^\ell$ of mixture weights and $b$ is affine, the function $\psi(x,w)=J_c(x,w)-b(w)$ is affine, hence concave, in $w$. Both inner problems are therefore concave but not strongly concave, the returns are nonconvex in $x$, and the resulting max-functions are nonsmooth in general.}

\subsection{Contributions}\label{sec:contrib}

\crev{In this paper, we study a class of nonsmooth nonconvex optimization problems of the form \eqref{original-problem}, in which the objective and the semi-infinite constraint are max-functions of smooth functions that are merely concave in the maximization variables, and the decision variable is restricted to a closed convex set $X$. \nrev{In} our setting, the inner maximizers are not necessarily unique, and hence the max-functions $f$ and $g$ may be nondifferentiable. To handle the lack of smoothness, we regularize the inner maximization problems with quadratic terms, which leads to smooth regularized max-functions, and we characterize explicitly how the regularization parameters $\bphi$ and $\bpsi$ affect the approximation error and the Lipschitz constants of the gradients. 

We then propose a novel \emph{inexact dynamic barrier primal-dual method}, called iDB-PD, in which the primal direction is obtained from a strongly convex subproblem over $X$ with a single linear constraint defined through a normalized barrier function, while the maximization variables are updated by a finite number of projected gradient ascent steps. To ensure that the subproblem is feasible at every iterate, we relax the linear constraint by a nonnegative slack variable with a linear penalty; the resulting subproblem reduces to a one-dimensional concave dual problem over a bounded interval $[0,\Lambda]$, which can be solved efficiently, e.g., using bisection, and has a closed-form solution when $X=\mathbb R^n$. Moreover, since $f$ and $g$ are nonsmooth, we measure stationarity for the original problem through the gradient of the Moreau envelope of the weakly convex Lagrangian function $f(x)+\bar\lambda g(x)+\iota_X(x)$ for a multiplier $\bar\lambda\geq 0$, and we show that the residuals computed by the algorithm provide an upper bound on this quantity. 

Assuming that the squared constraint violation satisfies a {\L}ojasiewicz-type regularity condition with exponent $\theta\in[1/2,1)$ (Assumption~\ref{assum:reg}) and that the primal iterates remain bounded (Assumption~\ref{assum:bounded-primal}), we show that the multiplier stays bounded and the slack variable vanishes, so that the dynamic barrier constraint holds without relaxation. In particular, we establish that iDB-PD finds an $\mathcal O(\varepsilon)$-KKT point of \eqref{original-problem} within $\mathcal O(\varepsilon^{-2/(1-\theta)})$ outer iterations and $\mathcal O(\varepsilon^{-3/(1-\theta)}\log(1/\varepsilon))$ inner gradient evaluations, which reduce to $\mathcal O(\varepsilon^{-4})$ and $\mathcal O(\varepsilon^{-6}\log(1/\varepsilon))$, respectively, when $\theta=1/2$. \nrev{The same bounds hold for a schedule of the barrier parameter that does not depend on $\theta$ and may start with a large value.} Finally, we illustrate the performance of the proposed method on safe reinforcement learning problems.}

\subsection{Organization of the Paper}\label{sec:organization}
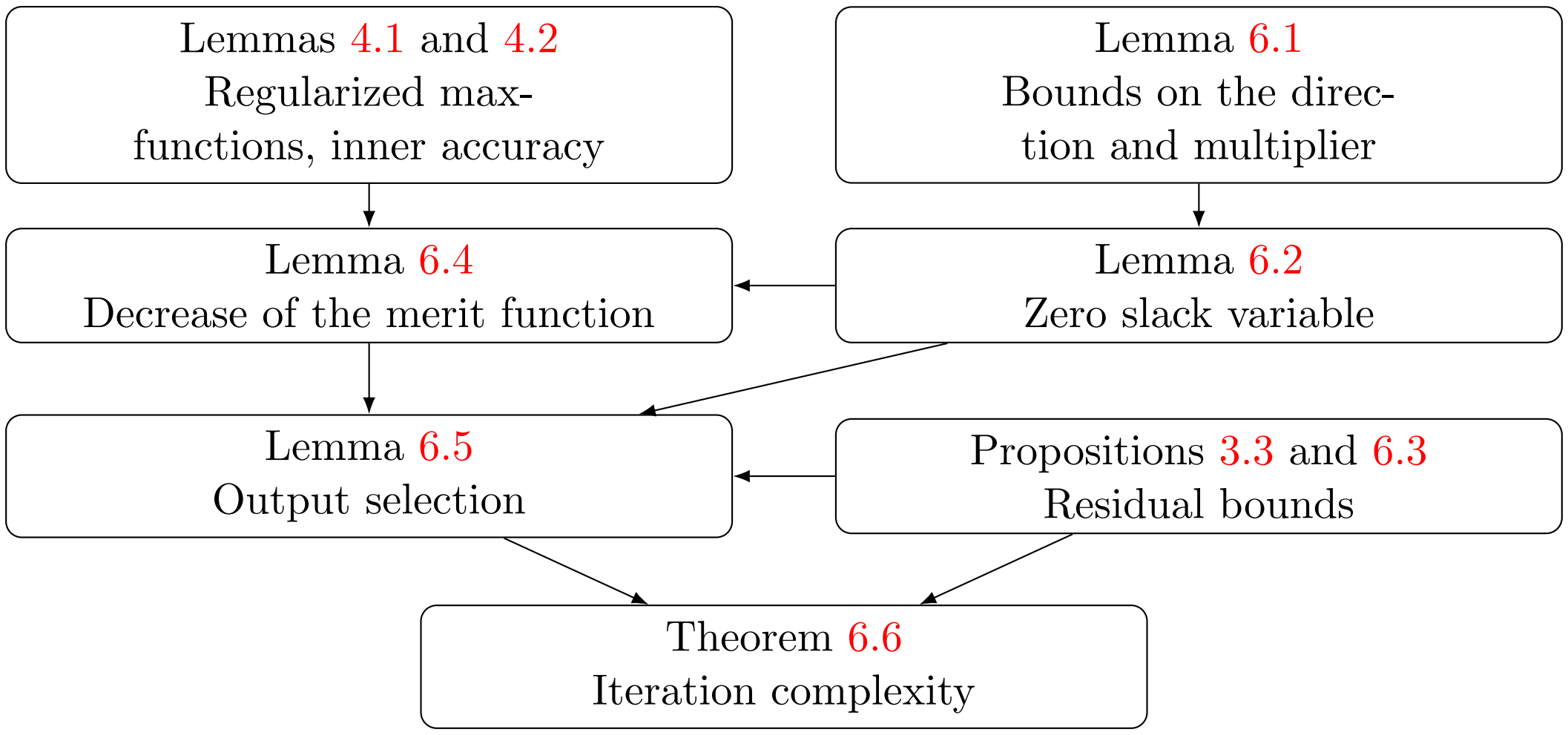
\begin{figure}[t]
\centering
{\begin{tikzpicture}[font=\small,box/.style={draw,rounded corners,align=center,text width=62mm,minimum height=10mm},ar/.style={-{Latex[length=1.5mm]}}]
\node[box] (inner) at (0,0) {Lemmas~\ref{lem:pen-obj-env} and \ref{lem:inner-loop-accuracy}\\Regularized max-functions, inner accuracy};
\node[box] (dual) at (7.4,0) {Lemma~\ref{lem:barrier-bounds}\\Bounds on the direction and multiplier};
\node[box] (descent) at (0,-1.7) {Lemma~\ref{lem:db-merit}\\Decrease of the merit function};
\node[box] (feas) at (7.4,-1.7) {Lemma~\ref{lem:hard-enforcement}\\Zero slack variable};
\node[box] (out) at (0,-3.4) {Lemma~\ref{lem:db-output}\\Output selection};
\node[box] (moreau) at (7.4,-3.4) {Propositions~\ref{prop:KKTconnection} and \ref{thm:pen-unpen}\\Residual bounds};
\node[box] (rate) at (3.7,-5.1) {Theorem~\ref{thm:db-complexity}\\Iteration complexity};
\draw[ar] (inner)--(descent);\draw[ar] (dual)--(feas);\draw[ar] (feas)--(descent);
\draw[ar] (descent)--(out);\draw[ar] (feas)--(out);\draw[ar] (moreau)--(out);\draw[ar] (out)--(rate);\draw[ar] (moreau)--(rate);
\end{tikzpicture}}
\caption{\crev{Dependency structure of the main convergence results.}}\label{fig:roadmap}
\end{figure}

\crev{Section~\ref{sec:prelim} introduces the notation, the assumptions, and the regularity condition. Section~\ref{sec:optimality} defines the notions of approximate KKT points and relates them through the Moreau envelope. Section~\ref{sec:penalized} presents the quadratic regularization of the inner maximization problems. Section~\ref{sec:approach} describes the proposed method, and Section~\ref{sec:conv} contains its convergence analysis; the dependence among the main results is shown in Figure~\ref{fig:roadmap}. Section~\ref{sec:numeric} reports numerical experiments, and Section~\ref{sec:conclusion} concludes the paper.}

\section{Preliminaries}\label{sec:prelim}

\subsection{Notation and Assumptions}\label{sec:assumptions}
We denote the Euclidean norm by $\|\cdot\|$ and the nonnegative orthant by $\mathbb{R}_+^n$. For $x\in\mathbb{R}^n$, $[x]_+\in\mathbb{R}_+^n$ denotes $\max\{x,0\}$ taken componentwise. For a \crev{nonempty closed} convex set $C\subseteq\mathbb R^n$, \crev{$\Pi_C$ denotes the Euclidean projection onto $C$, $\dist(u,C)\triangleq\min_{z\in C}\|u-z\|$ the distance from $u\in\mathbb R^n$ to $C$, and $\iota_C$ the indicator function of $C$, which is zero on $C$ and $+\infty$ elsewhere. For $x\in C$, the normal cone is $\mathcal N_C(x)\triangleq\{v\in\mathbb R^n \mid v^\top x\geq v^\top z,~\forall z\in C\}$ and the tangent cone is $T_C(x)\triangleq\operatorname{cl}\{t(z-x) \mid t\ge0,\ z\in C\}$.} For a differentiable map \crev{$G:\mathbb R^n\to\mathbb R^d$, $\mathbf{J}G:\mathbb R^n\to\mathbb{R}^{d\times n}$} denotes the Jacobian, whose rows are the gradients of the components of \crev{$G$}. \crev{The unit simplex in $\mathbb R^d$ is denoted by $\Delta_d$, $\mathbf 1_{\{\cdot\}}$ equals one if the condition in braces holds and zero otherwise, and $\operatorname{diam}(K)\triangleq\max_{x,x'\in K}\|x-x'\|$ for a compact set $K$.}

Next, we state our main assumptions throughout the paper.

\begin{assumption}\label{assum:diameters}
The set $X\subseteq\mathbb R^n$ is nonempty, closed, and convex, and its Euclidean projection $\Pi_X$ \crev{can be computed}. The sets $Y\subseteq\mathbb R^m$ and $W\subseteq\mathbb R^\ell$ are nonempty, convex, and compact\crev{; in particular, there exist} $D_Y,D_W>0$ such that $\max_{y\in Y}\|y\|\le D_Y$ and $\max_{w\in W}\|w\|\le D_W$.
\end{assumption}

\begin{assumption}[Bounded primal iterates]\label{assum:bounded-primal}
\crev{There exists a nonempty compact convex set $K\subseteq X$ such that, for every choice of the algorithm parameters considered in Section~\ref{sec:conv} (in particular, for every target accuracy $\varepsilon\in(0,1]$ in Theorem~\ref{thm:db-complexity}), the primal iterates $\{x_k\}_{k\ge0}$ generated by Algorithm~\ref{alg1} belong to $K$. If $X$ is compact, one may take $K=X$.}
\end{assumption}

\begin{assumption}[Objective properties]\label{assum:obj}
(i) For any $x\in\mathbb{R}^n$, $\phi(x,\cdot)$ is concave on $Y$. (ii) $\phi$ is continuously differentiable and there exist constants $L_{xx}^\phi,L_{yy}^\phi,L_{xy}^\phi>0$ such that for all $x,x'\in \mathbb R^n$ and $y,y'\in Y$,
\begin{align}
&\|\nabla_x\phi(x,y)-\nabla_x\phi( x', y')\|\leq L_{xx}^\phi \|x-x'\| + L_{xy}^\phi \|y-y'\|,\label{eq:phi-Lx}\\
&\|\nabla_y\phi(x,y)-\nabla_y\phi(x',y')\|\leq L_{xy}^\phi \|x-x'\| + L_{yy}^\phi \|y-y'\|.\label{eq:phi-Ly}
\end{align}
(iii) There exist $C_\phi,C_\phi^y>0$ such that $\|\nabla_x\phi(x,y)\|\leq C_\phi$ and $\|\nabla_y\phi(x,y)\|\leq C^y_\phi$ for all $x\in K$ and $y\in Y$.
\end{assumption}

\begin{assumption}[Constraint properties]\label{assum:con}
(i) For any $x\in\mathbb{R}^n$, $\psi(x,\cdot)$ is concave on $W$. (ii) $\psi$ is continuously differentiable and there exist constants $L_{xx}^\psi,L_{ww}^\psi,L_{xw}^\psi>0$ such that for all $x, x' \in \mathbb{R}^n$ and $w, w' \in W$,
\begin{align}
&\|\nabla_x \psi(x, w) - \nabla_x \psi(x', w')\|
\leq L_{xx}^\psi \|x -x'\| + L_{xw}^\psi \|w - w'\|,\label{eq:psi-Lx}\\
& \|\nabla_w \psi(x, w) - \nabla_w \psi(x', w')\|
\leq L_{xw}^\psi \|x - x'\| + L_{ww}^\psi \|w - w'\|.\label{eq:psi-Lw}
\end{align}
(iii) There exist $C_\psi,C^w_\psi > 0$ such that $\|\nabla_x \psi(x, w)\| \leq C_\psi$ and $\|\nabla_w\psi(x,w)\|\le C^w_\psi$ for all $x\in K$ and $w\in W$.
\end{assumption}

\crev{We next recall two standard properties of the Euclidean projection \citep{bertsekas1997nonlinear}, which are used repeatedly in the analysis.}
\begin{lemma}[\crev{Properties of the Euclidean projection}]\label{lemma:eucl-proj}
Let $C\subseteq \mathbb{R}^d$ be nonempty, closed, and convex. \crev{For every $u\in\mathbb R^d$, $\Pi_C(u)$ is the unique point of $C$ satisfying $\langle u-\Pi_C(u),\,z-\Pi_C(u)\rangle\le 0$ for all $z\in C$. Moreover, $\|\Pi_C(u)-\Pi_C(v)\|\leq \|u-v\|$ for all $u,v\in\mathbb{R}^d$.}
\end{lemma}

\subsection{Regularity Condition and Connection to Existing Literature}\label{RegularityConditionsSection}
\crev{Computing a global, or even a local, solution of a nonconvex constrained problem is intractable in general \citep{murty1987some}, so the goal is instead to compute an (approximate) KKT point. For a smooth problem $\min_{x\in X} h(x)$ subject to $G(x)\le 0$, a KKT point is a pair $(x,\lambda)\in X\times\mathbb R^d_+$ with $0\in \nabla h(x)+ \mathbf{J}G(x)^\top \lambda+\mathcal N_X(x)$, $G(x)\leq \mathbf{0}$, and $\lambda_i G_i(x)=0$ for all $i$.} \crev{An approximate KKT point is obtained by requiring the corresponding residuals to be at most $\varepsilon$.
Computing an approximate KKT point remains challenging when the constraints are nonconvex. Existing complexity results rely either on a (nearly) feasible initial point, possibly combined with a Slater-type condition \citep{ma2020quadratically,sun2024dual}, or on a regularity condition on the constraint map \citep{sahin2019inexact,li1485rate,lin2022complexity}, which requires the existence of} a constant $\mu>0$ such that
\begin{equation}\label{eq:reg-cond-const}
\crev{\|[G(x)]_+\|\leq\mu\dist\big(\mathbf{J}G(x)^\top[G(x)]_+,-\mathcal N_X(x)\big), \qquad \forall x\in X.}
\end{equation}
\crev{To relate this condition to our setting, define} the squared infeasibility residual
\crev{$\omega(x)\triangleq\|[G(x)]_+\|^2$. Since
$\nabla \omega(x)=2\mathbf{J}G(x)^\top[G(x)]_+$ and $\mathcal N_X(x)$ is a cone},
condition \eqref{eq:reg-cond-const} is equivalent to
\begin{equation}\label{eq:reg-cond-p}
\crev{\omega(x)\leq\frac{\mu^2}{4}{\dist}^2\big(\nabla \omega(x),-\mathcal N_X(x)\big).}
\end{equation}
If the feasible set is nonempty, then \crev{$\min_{x\in X} \omega(x)=0$}. Thus, when $X=\mathbb R^n$, \eqref{eq:reg-cond-p} is the Polyak--{\L}ojasiewicz inequality for \crev{the function $\omega$}.
\begin{definition}[{\L}ojasiewicz inequality]\label{def:lojineq}
Let $q:\mathbb R^n\to\mathbb R$ be differentiable on an open set $U\subseteq\mathbb R^n$ containing a critical point $x^*$ of $q$. We say that $q$ satisfies the {\L}ojasiewicz inequality at $x^*$ with exponent $\theta\in[0,1)$ if there exists $c>0$ such that $c\,|q(x)-q(x^*)|^\theta\leq\|\nabla q(x)\|$ for all $x\in U$.
\end{definition}
\crev{This inequality bounds the gradient norm from below by a power of the gap between the function value and the critical value.} It was first established for real-analytic functions \citep{lojasiewicz1963propriete,lojasiewicz1982trajectoires}. The case $\theta=\frac{1}{2}$ \crev{corresponds to} the Polyak--{\L}ojasiewicz inequality \citep{karimi2016linear,yue2023lower}. Later work extended the theory to functions definable in an o-minimal structure and to nonsmooth functions \citep{kurdyka1998gradients,bolte2007lojasiewicz}, \crev{and the inequality has become} a standard tool in the analysis of nonconvex optimization algorithms \citep{attouch2010proximal,attouch2013convergence}.

\crev{For problem \eqref{original-problem}, we combine the regularity condition \eqref{eq:reg-cond-p} with the {\L}ojasiewicz inequality by applying the latter to the squared constraint violation $[\psi(\cdot,w)]_+^2$ for each $w\in W$, with constants that are uniform in $w$.} Since $\nabla_x([\psi(x,w)]_+^2)=2[\psi(x,w)]_+\nabla_x\psi(x,w)$, this leads to the following assumption.

\begin{assumption}[\crev{Regularity condition}]\label{assum:reg}
\crev{Let $K$ be the set in Assumption~\ref{assum:bounded-primal}.} There exist $\theta\in[\frac12,1)$ and $\mu>0$ such that, for every $w\in W$,
\begin{equation}\label{eq:reg}
[\psi(x,w)]_+^{2\theta}
\leq\mu[\psi(x,w)]_+
\dist\big(\nabla_x\psi(x,w),-\mathcal N_X(x)\big),
\quad \forall x\in K.
\end{equation}
\end{assumption}

\begin{remark}\label{regul-notes}
\crev{Whenever $\psi(x,w)>0$, condition \eqref{eq:reg} is equivalent to $\dist\big(\nabla_x\psi(x,w),-\mathcal N_X(x)\big)\ge\mu^{-1}\psi(x,w)^{2\theta-1}$; in particular, no $x\in K$ with $\psi(x,w)>0$ is a stationary point of $\psi(\cdot,w)$ relative to $X$. When $0<\psi(x,w)<1$, decreasing $\theta$ increases the left-hand side of \eqref{eq:reg} and therefore strengthens the assumption; accordingly, the complexity bounds in Section~\ref{sec:conv} improve as $\theta$ decreases.} When $W$ is a singleton and $\theta=\frac{1}{2}$, condition \eqref{eq:reg} reduces to \eqref{eq:reg-cond-const} for a single smooth constraint\crev{, restricted to $x\in K$}. 

Let $X=\mathbb R^n$ and $\psi(x,w)=h(x,w)-r$, where $h(\cdot,w)$ satisfies the Polyak--{\L}ojasiewicz inequality $\|\nabla_xh(x,w)\|^2\ge2\kappa\big(h(x,w)-h_w^*\big)$ on $K$ for some $\kappa>0$ and all $w\in W$, with $h_w^*\triangleq\inf_xh(x,w)$. This inequality does not require convexity and holds, e.g., for least-squares losses of certain overparameterized models. Whenever $\psi(x,w)>0$, we have $\|\nabla_x\psi(x,w)\|^2\ge2\kappa\big(\psi(x,w)+r-h_w^*\big)$. Therefore, if $r\ge h_w^*+\sigma$ for all $w\in W$ and some $\sigma>0$, then \eqref{eq:reg} holds with $\theta=1/2$ and $\mu=(2\kappa\sigma)^{-1/2}$; if only $r\ge h_w^*$ for all $w\in W$, then \eqref{eq:reg} holds with $\theta=3/4$ and $\mu=(2\kappa)^{-1/2}$. This shows that exponents larger than $1/2$ cover constraints without a strictly feasible point, for which the constraint gradient may vanish on the boundary of the feasible set. A simple instance is $X=\mathbb R$, $K=[-1,1]$, $W=[0,1]$, and $\psi(x,w)=x^2+w-1$. Whenever $\psi(x,w)>0$, we have $\psi(x,w)\le x^2$ and $|\nabla_x\psi(x,w)|=2|x|\ge2\psi(x,w)^{1/2}$, so \eqref{eq:reg} holds with $\theta=3/4$ and $\mu=1/2$, while the gradient of $g(x)=x^2$ vanishes at the unique feasible point $x=0$. More generally, for each fixed $w$, local {\L}ojasiewicz inequalities are available for broad classes of real-analytic and definable functions \citep{shiota1997geometry,krantz2002primer,bochnak2013real}; Assumption~\ref{assum:reg} requires in addition that the same $\theta$ and $\mu$ apply for all $x\in K$ and $w\in W$. 
\end{remark}


\subsection{\crev{Properties of the Max-Functions}}\label{sec:envelopes}
Recall \crev{the max-functions} $f(x)\triangleq\max_{y\in Y}\phi(x,y)$ and $g(x)\triangleq\max_{w\in W}\psi(x,w)$, which are finite and well defined under Assumptions~\ref{assum:diameters}, \ref{assum:obj}, and \ref{assum:con}.
\crev{Since the maximizer sets $\argmax_{y\in Y}\phi(x,y)$ and $\argmax_{w\in W}\psi(x,w)$ are not necessarily singletons, $f$ and $g$ are not guaranteed to be differentiable.} Nevertheless, they retain useful regularity properties. Since $\phi(\cdot,y)+\frac{L^\phi_{xx}}{2}\|\cdot\|^2$ is convex for every $y\in Y$, taking the pointwise maximum over $Y$ shows that $f$ is $L^\phi_{xx}$-weakly convex. The same argument shows that $g$ is $L^\psi_{xx}$-weakly convex. Further, Assumptions~\ref{assum:obj}(iii) and \ref{assum:con}(iii) imply that $f$ and $g$ are Lipschitz on $K$ with constants $C_\phi$ and $C_\psi$, respectively. These properties allow us to measure stationarity through the Moreau envelope introduced in the next section.

\section{Optimality Measures}\label{sec:optimality}
Because $f$ and $g$ are nonsmooth, optimality for \eqref{original-problem} \crev{is} expressed through subdifferentials instead of gradients.
\crev{For a fixed $\bar\lambda\geq 0$, define the function $\Phi_{\bar\lambda}(x)\triangleq f(x)+\bar\lambda g(x)+\iota_X(x)$.} Since the maximizations defining $f$ and $g$ involve separate variables, we can equivalently write
\begin{equation}\label{eq:Phi-as-max}
\Phi_{\bar\lambda}(x) =
\max_{y\in Y,\,w\in W}F(x,y,w)+\iota_X(x),
\qquad
F(x,y,w)\triangleq\phi(x,y)+\bar\lambda\psi(x,w).
\end{equation}
A pair $(\bar x,\bar\lambda)\in X\times\mathbb R_+$ is a KKT point of \eqref{original-problem} if
\begin{align}
0\in\partial\Phi_{\bar\lambda}(\bar x),
\qquad
g(\bar x)\leq 0,
\qquad
\bar\lambda g(\bar x)=0.
\label{eq:kkt-implicit}
\end{align}
Here $\partial$ denotes the limiting subdifferential. \crev{Since $f$ and $g$ are finite-valued and weakly convex, the sum rule for convex functions, applied after adding a quadratic term, gives
$\partial\Phi_{\bar\lambda}(x)=\partial f(x)+\bar\lambda\partial g(x)+\mathcal N_X(x)$ for $x\in X$.}
When $X=\mathbb R^n$, the normal cone \crev{reduces to $\{0\}$} and $\Phi_{\bar\lambda}=f+\bar\lambda g$.

The following lemma summarizes the properties of $F$ and $\Phi_{\bar\lambda}$.

\begin{lemma}[\crev{Properties of $F$ and $\Phi_{\bar{\lambda}}$}]\label{lem:smooth-weak-Phi}
Let Assumptions~\ref{assum:diameters}--\ref{assum:con} hold, fix $\bar\lambda\ge0$, and let
$\ell_{\bar{\lambda}}\triangleq L_{xx}^\phi+\bar\lambda L_{xx}^\psi$,
$L_{\bar{\lambda}}^{\phi,\psi}\triangleq C_\phi+\bar\lambda C_\psi$,
and $F$ as in \eqref{eq:Phi-as-max}. Then the following hold.
\begin{enumerate}
\item[(i)] For every $(y,w)\in Y\times W$, \crev{$F(\cdot,y,w)$ has an $\ell_{\bar\lambda}$-Lipschitz gradient and is $\ell_{\bar\lambda}$-weakly convex} on $\mathbb R^n$, and \crev{is} $L^{\phi,\psi}_{\bar\lambda}$-Lipschitz on $K$.
\item[(ii)] For every $x\in\mathbb R^n$, $F(x,\cdot,\cdot)$ is concave on $Y\times W$.
\item[(iii)] $\Phi_{\bar\lambda}$ is $\ell_{\bar\lambda}$-weakly convex on $\mathbb R^n$, i.e., $\Phi_{\bar\lambda}+\frac{\ell_{\bar\lambda}}{2}\|\cdot\|^2$ is convex; equivalently,
$\Phi_{\bar{\lambda}}(x+d)-\Phi_{\bar{\lambda}}(x)-\langle\crev{\zeta},d\rangle\ge -\frac{\ell_{\bar{\lambda}}}{2}\|d\|^2$ for all $x\in X$, $d\in\mathbb R^n$, and \crev{$\zeta\in\partial\Phi_{\bar{\lambda}}(x)$}.
\item[(iv)] $\Phi_{\bar\lambda}$ is $L^{\phi,\psi}_{\bar\lambda}$-Lipschitz on $K$.
\end{enumerate}
\end{lemma}

\begin{proof}
(i) Fix $(y,w)\in Y\times W$. Applying \eqref{eq:phi-Lx} and \eqref{eq:psi-Lx} with $y=y'$ and $w=w'$ gives, for all \crev{$x_1,x_2\in\mathbb R^n$}, $\|\nabla_x F(x_1,y,w)-\nabla_x F(x_2,y,w)\|\le \|\nabla_x\phi(x_1,y)-\nabla_x\phi(x_2,y)\|+\bar\lambda\|\nabla_x\psi(x_1,w)-\nabla_x\psi(x_2,w)\|\le \ell_{\bar\lambda}\|x_1-x_2\|$, \crev{so $\nabla_xF(\cdot,y,w)$ is $\ell_{\bar\lambda}$-Lipschitz and hence $F(\cdot,y,w)$ is $\ell_{\bar\lambda}$-weakly convex}. Assumptions~\ref{assum:obj}(iii) and \ref{assum:con}(iii) give $\|\nabla_xF(x,y,w)\|\le C_\phi+\bar\lambda C_\psi=L^{\phi,\psi}_{\bar\lambda}$ for $x\in K$\crev{, and the Lipschitz property follows from the convexity of $K$}.

(ii) By Assumptions~\ref{assum:obj}(i) and \ref{assum:con}(i), $F(x,\cdot,\cdot)$ is the sum of a concave function of $y$ alone and a nonnegative multiple of a concave function of $w$ alone, hence jointly concave on $Y\times W$.

(iii) By (i), $F(\cdot,y,w)+\frac{\ell_{\bar\lambda}}{2}\|\cdot\|^2$ is convex for every $(y,w)\in Y\times W$. By \eqref{eq:Phi-as-max}, $\Phi_{\bar\lambda}(x)+\tfrac{\ell_{\bar\lambda}}{2}\|x\|^2=\max_{y\in Y,\,w\in W}\big\{F(x,y,w)+\tfrac{\ell_{\bar\lambda}}{2}\|x\|^2\big\}+\iota_X(x)$, which is a pointwise maximum of convex functions plus a convex indicator and therefore convex. \crev{The subgradient inequality follows since, for a weakly convex function,} the limiting subdifferential of $\Phi_{\bar\lambda}$ at $x$ coincides with $\partial\big(\Phi_{\bar\lambda}+\frac{\ell_{\bar\lambda}}{2}\|\cdot\|^2\big)(x)-\ell_{\bar\lambda}x$.

(iv) By (i), each $F(\cdot,y,w)$ is $L^{\phi,\psi}_{\bar\lambda}$-Lipschitz \crev{on $K$, and a pointwise maximum of functions that are $L$-Lipschitz on $K$ is $L$-Lipschitz on $K$.} Since $K\subseteq X$, the indicator is zero there.
\end{proof}

\crev{Because $\Phi_{\bar\lambda}$ may be nonsmooth, we measure stationarity through its Moreau envelope, which is continuously differentiable for a suitable parameter $\nu>0$ by the weak convexity of $\Phi_{\bar\lambda}$.}

\begin{definition}[Moreau envelope]\label{def:moreau}
For $\nu>0$, the Moreau envelope and the proximal map of $\Phi_{\bar{\lambda}}$ are $M^{\bar{\lambda}}_{\nu}(x)\triangleq\min_{u\in\mathbb{R}^n}\{\Phi_{\bar{\lambda}}(u)+\tfrac{1}{2\nu}\|u-x\|^2\}$ and $\prox_{\nu\Phi_{\bar\lambda}}(x)\triangleq\argmin_{u\in\mathbb{R}^n}\{\Phi_{\bar{\lambda}}(u)+\tfrac{1}{2\nu}\|u-x\|^2\}$.
\end{definition}

By Lemma~\ref{lem:smooth-weak-Phi}(iii), whenever $\nu\ell_{\bar\lambda}<1$ the objective in Definition~\ref{def:moreau} is $(\nu^{-1}-\ell_{\bar\lambda})$-strongly convex, so $\prox_{\nu\Phi_{\bar\lambda}}(x)$ is a singleton, $M^{\bar\lambda}_\nu$ is continuously differentiable, and
\begin{equation}\label{eq:moreau-grad}
\nabla M^{\bar\lambda}_\nu(x)=\nu^{-1}\big(x-\prox_{\nu\Phi_{\bar\lambda}}(x)\big).
\end{equation}
Moreover, $\nabla M^{\bar\lambda}_\nu(\bar x)=0$ if and only if $0\in\partial\Phi_{\bar\lambda}(\bar x)$. \crev{More generally, the optimality condition of the proximal subproblem gives $\nabla M^{\bar\lambda}_\nu(\bar x)\in\partial\Phi_{\bar\lambda}(\hat x)$ for $\hat x\triangleq\prox_{\nu\Phi_{\bar\lambda}}(\bar x)$, so that $\|\hat x-\bar x\|=\nu\|\nabla M^{\bar\lambda}_\nu(\bar x)\|$ and $\dist\big(0,\partial\Phi_{\bar\lambda}(\hat x)\big)\le\|\nabla M^{\bar\lambda}_\nu(\bar x)\|$; that is, a small value of $\|\nabla M^{\bar\lambda}_\nu(\bar x)\|$ implies that $\bar x$ is close to a nearly stationary point of $\Phi_{\bar\lambda}$.} Thus, $\|\nabla M^{\bar\lambda}_\nu(\bar x)\|$ measures the stationarity residual in \eqref{eq:kkt-implicit}. We use this quantity to define an approximate KKT point for \eqref{original-problem}.

\begin{definition}\label{def:eps-KKT}
A pair $(\bar{x},\bar{\lambda})\in X\times \mathbb R_+$ is an $\hat\varepsilon$-KKT point of \eqref{original-problem} if, for $\nu\triangleq\tfrac{1}{2\ell_{\bar\lambda}}$, $\|\nabla M_\nu^{\bar{\lambda}} (\bar{x}) \|\leq \hat\varepsilon$, $[g(\bar{x})]_+\leq \hat\varepsilon$, and $|\bar{\lambda}\, g(\bar{x})|\leq \hat\varepsilon$.
\end{definition}

\crev{The stationarity condition in Definition~\ref{def:eps-KKT} cannot be verified directly}, since evaluating $\partial\Phi_{\bar\lambda}$ or $M^{\bar\lambda}_\nu$ requires solving the inner maximizations exactly. \crev{To relate this criterion to} the iterates generated by the algorithm, we introduce a second optimality notion in terms of $(x,y,w,\lambda)$ that also accounts for the accuracy of the inner maximization problems.

\begin{definition}\label{def:eps-delta-KKT}
\crev{Let $\eta_y,\eta_w>0$ be given stepsizes.} A quadruple $(x,y,w,\lambda)\in X\times Y\times W \times \mathbb R_+$ is a $(\delta,\varepsilon)$-KKT point of \eqref{original-problem} if
\begin{align}
    &\dist\big(0,\nabla_x\phi(x,y)+\lambda\nabla_x \psi(x,w)+\mathcal N_X(x)\big)\leq \varepsilon,
    \qquad
    \frac{1}{\eta_y}\big\| y-\Pi_Y \big(y+\eta_y\nabla_y \phi(x,y)\big) \big\|\leq \delta,
    \label{eq:kkt-explicit-1}\\
&\frac{\lambda}{\eta_w} \big\|w-\Pi_W \big(w+\eta_w\nabla_w\psi(x,w)\big) \big\| \leq \delta,
\qquad
    \big[\max_{w'\in W}\psi(x,w')\big]_+\leq \varepsilon,
\qquad
    \big|\lambda \max_{w'\in W}\psi(x,w') \big|\leq \varepsilon.
    \label{eq:kkt-explicit-2}
\end{align}
\end{definition}

\begin{remark}\label{rem:lambda-weights}
\crev{The projected-gradient residual of $w$ in \eqref{eq:kkt-explicit-2} is weighted by $\lambda$, whereas that of $y$ in \eqref{eq:kkt-explicit-1} is not. This weighting reflects the structure $\Phi_\lambda=f+\lambda g+\iota_X$: in the proof of Proposition~\ref{prop:KKTconnection}, the error of the inner maximization in $y$ enters the bound on $\Phi_\lambda$ with weight one, while that in $w$ enters with weight $\lambda$. With this weighting, both inner residuals are measured against the same tolerance $\delta$. The last two conditions in \eqref{eq:kkt-explicit-2} involve $g(x)=\max_{w'\in W}\psi(x,w')$; in the analysis, they are verified through the computable bounds on $g$ in Remark~\ref{cons-env-bounds}.}
\end{remark}

The next lemma bounds the inner maximization gaps in terms of the corresponding one-step projected-ascent residuals.

\begin{lemma}[One-step projected ascent bounds]\label{descent-bds}
Let Assumptions~\ref{assum:diameters}--\ref{assum:con} hold. Fix $\bar x\in\mathbb R^n$, $\bar y\in Y$, $\bar w\in W$, $\bar\lambda\ge0$, and $\eta_y,\eta_w>0$, and let $\hat{\bar{y}}\triangleq\Pi_Y\big(\bar{y}+\eta_y\nabla_y\phi(\bar{x},\bar{y})\big)$ and $\hat{\bar{w}}\triangleq\Pi_W\big(\bar{w}+\eta_w\nabla_w\psi(\bar{x},\bar{w})\big)$. Then, with $a_y\triangleq 2D_Y\big(\tfrac{1}{\eta_y}+L_{yy}^{\phi}\big)$ and $a_w\triangleq 2D_W\big(\tfrac{1}{\eta_w}+L_{ww}^{\psi}\big)$,
\crev{$\phi(\bar{x},y)-\phi(\bar{x},\hat{\bar{y}})\leq a_y\,\|\hat{\bar{y}}-\bar{y}\|$ for all $y\in Y$ and $\bar{\lambda}\big(\psi(\bar{x},w)-\psi(\bar{x},\hat{\bar{w}})\big)\leq\bar\lambda\, a_w \|\hat{\bar{w}}-\bar{w}\|$ for all $w\in W$.}
In particular, maximizing over $y$ and $w$ gives
$f(\bar x)-\phi(\bar x,\hat{\bar y})\le a_y\|\hat{\bar y}-\bar y\|$ and $\bar\lambda\big(g(\bar x)-\psi(\bar x,\hat{\bar w})\big)\le\bar\lambda a_w\|\hat{\bar w}-\bar w\|$.
\end{lemma}

\begin{proof}
\crev{We prove the first inequality, then the second follows} by replacing $(\phi,y,Y,\eta_y,L^\phi_{yy},D_Y)$ with $(\psi,w,W,\eta_w,L^\psi_{ww},D_W)$ and multiplying by $\bar\lambda\ge0$.

By Lemma~\ref{lemma:eucl-proj} applied to $\hat{\bar y}=\Pi_Y(\bar y+\eta_y\nabla_y\phi(\bar x,\bar y))$, for every $y\in Y$,
$\big\langle \bar y+\eta_y\nabla_y\phi(\bar x,\bar y)-\hat{\bar y},\,y-\hat{\bar y}\big\rangle\le0$, i.e.,
\begin{align}
\big\langle \nabla_y\phi(\bar{x},\bar{y}),\,y-\hat{\bar{y}}\big\rangle
\leq
\tfrac{1}{\eta_y}\big\langle y-\hat{\bar{y}},\,\hat{\bar{y}}-\bar{y} \big\rangle
\le
\tfrac{2 D_Y}{\eta_y}\,\|\hat{\bar{y}}-\bar{y}\|,
\label{eq:first-term-bound}
\end{align}
where the last step uses \crev{the Cauchy--Schwarz inequality} and $\|y-\hat{\bar y}\|\le 2D_Y$ from Assumption~\ref{assum:diameters}.
Since $\phi(\bar x,\cdot)$ is concave, the first-order inequality at $\hat{\bar y}$ gives
$\phi(\bar{x},y)-\phi(\bar{x},\hat{\bar{y}})\le\langle \nabla_y\phi(\bar{x},\hat{\bar{y}}),\,y-\hat{\bar{y}}\rangle$. Adding and subtracting $\nabla_y\phi(\bar x,\bar y)$,
\begin{align}
\phi(\bar{x},y)-\phi(\bar{x},\hat{\bar{y}})
\le
\big\langle \nabla_y\phi(\bar{x},\bar{y}),\,y-\hat{\bar{y}}\big\rangle
+
\big\langle \nabla_y\phi(\bar{x},\hat{\bar{y}})-\nabla_y\phi(\bar{x},\bar{y}),\,y-\hat{\bar{y}}\big\rangle .
\label{eq:split-two-terms}
\end{align}
The first term is bounded by \eqref{eq:first-term-bound}. For the second, \eqref{eq:phi-Ly} with $x=x'=\bar x$ gives
$\|\nabla_y\phi(\bar{x},\hat{\bar{y}})-\nabla_y\phi(\bar{x},\bar{y})\|\le L_{yy}^\phi\|\hat{\bar{y}}-\bar{y}\|$, so by \crev{the Cauchy--Schwarz inequality} and $\|y-\hat{\bar y}\|\le2D_Y$ it is at most $2 L_{yy}^\phi D_Y \|\hat{\bar{y}}-\bar{y}\|$. Substituting both bounds into \eqref{eq:split-two-terms} yields \crev{the first inequality}.
\end{proof}

\crev{We conclude this section by showing that a $(\delta,\varepsilon)$-KKT point in the sense of Definition~\ref{def:eps-delta-KKT} yields an $\hat\varepsilon$-KKT point in the sense of Definition~\ref{def:eps-KKT}.}

\begin{proposition}\label{prop:KKTconnection}
Suppose Assumptions~\ref{assum:diameters}--\ref{assum:con} hold. Let $(\bar x,\bar y,\bar w,\bar\lambda)$ be a $(\delta,\varepsilon)$-KKT point of \eqref{original-problem} in the sense of Definition~\ref{def:eps-delta-KKT}. Define
$C_1\triangleq 2D_Y\big(1+\eta_yL^\phi_{yy}\big)+2D_W\big(1+\eta_wL^\psi_{ww}\big)$,
$C_2\triangleq \eta_y L^\phi_{xy}+\eta_w L^\psi_{xw}$,
and let $\nu=\tfrac{1}{2\ell_{\bar\lambda}}$ as in Definition~\ref{def:eps-KKT}. Then
\begin{align}\label{eq:moreau-final}
\big\|\nabla M_\nu^{\bar\lambda}(\bar x)\big\|
\;\le\;
4\varepsilon+4C_2\,\delta
+2\sqrt{2C_1\,\ell_{\bar\lambda}\,\delta} ,
\qquad
[g(\bar x)]_+\le\varepsilon,
\qquad
|\bar\lambda g(\bar x)|\le\varepsilon .
\end{align}
\crev{Consequently, for $\varepsilon\in(0,1]$ the following hold.
\begin{enumerate}
\item[(i)] If $\delta\le\varepsilon^2$, then $(\bar x,\bar\lambda)$ is an $\hat\varepsilon$-KKT point of \eqref{original-problem} in the sense of Definition~\ref{def:eps-KKT} with
$\hat\varepsilon=\big(4+4C_2+2\sqrt{2C_1\ell_{\bar\lambda}}\big)\varepsilon$.
\item[(ii)] If $\bar\lambda\le\Lambda$ for some $\Lambda>0$ and $\delta\le\varepsilon^2/(1+\ell_\Lambda)$, where $\ell_\Lambda\triangleq L_{xx}^\phi+\Lambda L_{xx}^\psi$, then $(\bar x,\bar\lambda)$ is an $\hat\varepsilon$-KKT point with $\hat\varepsilon=\big(4+4C_2+2\sqrt{2C_1}\big)\varepsilon$.
\end{enumerate}
In case (ii), $\hat\varepsilon/\varepsilon$ does not depend on $\Lambda$, and it is bounded independently of $\delta$ and $\varepsilon$ whenever the stepsizes $\eta_y,\eta_w$ are; this holds for the stepsizes in Lemma~\ref{lem:inner-loop-accuracy}, which satisfy $\eta_y\le1/L_{yy}^\phi$ and $\eta_w\le1/L_{ww}^\psi$.}
\end{proposition}

\begin{proof}
\crev{Since $\mathcal N_X(\bar x)$ is closed, there exists $v\in\mathcal N_X(\bar x)$ such that
$\|\nabla_x\phi(\bar x,\bar y)+\bar\lambda\nabla_x\psi(\bar x,\bar w)+v\|\le\varepsilon$.} Write $\hat{\bar y}\triangleq\Pi_Y(\bar y+\eta_y\nabla_y\phi(\bar x,\bar y))$ and $\hat{\bar w}\triangleq\Pi_W(\bar w+\eta_w\nabla_w\psi(\bar x,\bar w))$, and set
\crev{$\bar r_y\triangleq\|\hat{\bar y}-\bar y\|$ and $\bar r_w\triangleq\|\hat{\bar w}-\bar w\|$}. Conditions \eqref{eq:kkt-explicit-1}--\eqref{eq:kkt-explicit-2} give
\begin{equation}\label{eq:rho-bounds}
\bar r_y\le\eta_y\,\delta,
\qquad
\bar\lambda\,\bar r_w\le\eta_w\,\delta .
\end{equation}
The last two assertions in \eqref{eq:moreau-final} are immediate from \eqref{eq:kkt-explicit-2} and $g(\bar x)=\max_{w\in W}\psi(\bar x,w)$, so only the stationarity bound requires proof.

Define the smooth \crev{function} $\hat h(x)\triangleq\phi(x,\hat{\bar y})+\bar\lambda\psi(x,\hat{\bar w})$. Because $\hat{\bar y}\in Y$, $\hat{\bar w}\in W$, and $\bar\lambda\ge0$, we have $\Phi_{\bar\lambda}(u)\ge \hat h(u)$ for all $u\in\mathbb R^n$. At $\bar x$ the gap is controlled by Lemma~\ref{descent-bds}: summing its two conclusions and using \eqref{eq:rho-bounds},
\begin{align}\label{eq:phi-gap}
\Delta\triangleq f(\bar x)+\bar\lambda g(\bar x)-\hat h(\bar x)
= \big(f(\bar x)-\phi(\bar x,\hat{\bar y})\big)+\bar\lambda\big(g(\bar x)-\psi(\bar x,\hat{\bar w})\big)
\le a_y\bar r_y+ a_w\,\bar\lambda\bar r_w
\le C_1\,\delta,
\end{align}
where the last inequality uses $a_y\eta_y+a_w\eta_w=C_1$. Note that $\Delta\ge0$.

By \eqref{eq:phi-Lx} and \eqref{eq:psi-Lx} with $x=x'=\bar x$, together with \crev{the choice of $v$} and \eqref{eq:rho-bounds},
\begin{align}\label{eq:surrogate-grad}
\|\nabla \hat h(\bar x)+\crev{v}\|
&\le \|\nabla_x\phi(\bar x,\bar y)+\bar\lambda\nabla_x\psi(\bar x,\bar w)+\crev{v}\|
+L^\phi_{xy}\bar r_y+ L^\psi_{xw}\,\bar\lambda\bar r_w
\le \varepsilon+C_2\,\delta\triangleq \crev{\varepsilon'} .
\end{align}
By Lemma~\ref{lem:smooth-weak-Phi}(i), \crev{$\nabla\hat h$ is $\ell_{\bar\lambda}$-Lipschitz}, so for all $u\in X$,
\begin{align}\label{eq:model-lower-bound}
\Phi_{\bar\lambda}(u)\ge\hat h(u)
&\ge\hat h(\bar x)+\langle\nabla\hat h(\bar x),u-\bar x\rangle
-\tfrac{\ell_{\bar\lambda}}2\|u-\bar x\|^2\notag\\
&=\Phi_{\bar\lambda}(\bar x)-\Delta+\langle\nabla\hat h(\bar x),u-\bar x\rangle
-\tfrac{\ell_{\bar\lambda}}2\|u-\bar x\|^2.
\end{align}
With $\nu=\frac{1}{2\ell_{\bar\lambda}}$, let $z\triangleq\prox_{\nu\Phi_{\bar\lambda}}(\bar x)$, which is well defined since $\nu\ell_{\bar\lambda}=\frac12<1$. \crev{The definition of the proximal map gives} $\Phi_{\bar\lambda}(z)+\frac{1}{2\nu}\|z-\bar x\|^2\le\Phi_{\bar\lambda}(\bar x)$. Combining this with \eqref{eq:model-lower-bound} at $u=z\in X$, using
\crev{$\langle v,z-\bar x\rangle\le0$, and applying the Cauchy--Schwarz inequality to $\langle\nabla\hat h(\bar x)+v,z-\bar x\rangle$,}
\begin{align}\label{eq:prox-distance-bound}
\Big(\tfrac{1}{2\nu}-\tfrac{\ell_{\bar\lambda}}{2}\Big)\|z-\bar x\|^2
\le
\Delta+\|\nabla \hat h(\bar x)+\crev{v}\|\,\|z-\bar x\| .
\end{align}
Since $\nu\ell_{\bar\lambda}=\frac12$, we have $\frac{1}{2\nu}-\frac{\ell_{\bar\lambda}}{2}=\frac{1}{4\nu}$. \crev{Writing $\tau\triangleq\|z-\bar x\|$, \eqref{eq:prox-distance-bound} and \eqref{eq:surrogate-grad} give $\tau^2-4\nu\varepsilon' \tau-4\nu\Delta\le0$, whence $\tau\le 2\nu\varepsilon'+\sqrt{4\nu^2(\varepsilon')^2+4\nu\Delta}\le 4\nu\varepsilon'+2\sqrt{\nu\Delta}$}, using $\sqrt{a+b}\le\sqrt a+\sqrt b$ for $a,b\ge0$. By \eqref{eq:moreau-grad}, \crev{$\|\nabla M^{\bar\lambda}_\nu(\bar x)\|=\tau/\nu$}, so \crev{$\|\nabla M_\nu^{\bar\lambda}(\bar x)\|\le 4\varepsilon'+2\sqrt{\Delta/\nu}\le 4\varepsilon+4C_2\,\delta+2\sqrt{2C_1\,\ell_{\bar\lambda}\,\delta}$}, where the last step substitutes \eqref{eq:phi-gap}, \eqref{eq:surrogate-grad}, and $1/\nu=2\ell_{\bar\lambda}$. This is \eqref{eq:moreau-final}.

\crev{Finally, let $\varepsilon\in(0,1]$. If $\delta\le\varepsilon^2$, then $4C_2\delta\le 4C_2\varepsilon$ and $2\sqrt{2C_1\ell_{\bar\lambda}\delta}\le2\sqrt{2C_1\ell_{\bar\lambda}}\,\varepsilon$, which together with the feasibility and complementary slackness bounds in \eqref{eq:moreau-final} proves (i). If $\bar\lambda\le\Lambda$ and $\delta\le\varepsilon^2/(1+\ell_\Lambda)$, then $\delta\le\varepsilon^2$ and $\ell_{\bar\lambda}\delta\le\ell_\Lambda\delta\le\varepsilon^2$, so that $2\sqrt{2C_1\ell_{\bar\lambda}\delta}\le2\sqrt{2C_1}\,\varepsilon$, which proves (ii).}
\end{proof}

\section{\crev{Regularized Reformulation}}\label{sec:penalized}
\crev{When $\phi(x,\cdot)$ and $\psi(x,\cdot)$ are merely concave, their maximizers may be nonunique and the max-functions $f$ and $g$ may be nondifferentiable. To enable the use of first-order methods, we add a quadratic regularization term to each inner maximization problem.} For parameters $\bphi,\bpsi>0$, define
\begin{align}
\tphi(x,y)
\triangleq \phi(x,y)-\frac{\bphi}{2}\|y\|^2,
\qquad
\tpsi(x,w) \triangleq \psi(x,w)-\frac{\bpsi}{2}\|w\|^2,
\label{eq:pen-functions}
\end{align}
and the corresponding \crev{regularized} problem $\min_{x\in X}\max_{y\in Y} \tphi(x,y)$ \crev{subject to} $\tpsi(x,w)\leq 0$ for all $w\in W$. \crev{The regularized and original functions have identical partial gradients with respect to $x$,} i.e.,
\begin{equation}\label{eq:same-x-gradients}
\nabla_x\tphi(x,y)=\nabla_x\phi(x,y),
\qquad
\nabla_x\tpsi(x,w)=\nabla_x\psi(x,w).
\end{equation}

\begin{remark}\label{rem:penalized-props}
For every $x\in\mathbb R^n$, $\tphi(x,\cdot)$ is $\bphi$-strongly concave on $Y$ and $\tpsi(x,\cdot)$ is $\bpsi$-strongly concave on $W$. By \eqref{eq:same-x-gradients}, $\tphi$ and $\tpsi$ inherit continuous differentiability, the gradient bounds $\|\nabla_x\tphi\|\le C_\phi$ and $\|\nabla_x\tpsi\|\le C_\psi$ \crev{on $K\times Y$ and $K\times W$}, and the Lipschitz estimates \eqref{eq:phi-Lx} and \eqref{eq:psi-Lx} without modification. \crev{The estimates \eqref{eq:phi-Ly} and \eqref{eq:psi-Lw} for the partial gradients with respect to the maximization variables hold with $L^\phi_{yy}$ and $L^\psi_{ww}$ replaced by $L^\phi_{yy}+\bphi$ and $L^\psi_{ww}+\bpsi$, respectively:}
\begin{align}
 \|\nabla_y\tphi(x,y)-\nabla_y\tphi( x', y')\|
&\leq L_{xy}^\phi\|x- x'\|+(L_{yy}^\phi+\bphi)\|y-y'\|, \label{eq:pen-phi-Ly}\\
     \|\nabla_w\tpsi(x,w)-\nabla_w\tpsi(x',w')\|
&\leq L_{xw}^\psi\|x- x'\|+(L_{ww}^\psi+\bpsi)\|w- w'\| . \label{eq:pen-psi-Lw}
\end{align}
\end{remark}

\crev{The regularized max-functions and the corresponding regularized problem are}
\begin{align}
    \fbeta(x)\triangleq\max_{y \in Y} \tphi(x,y),
    \qquad
    \gbeta(x)\triangleq \max_{w\in W} \tpsi(x,w),
    \label{eq:penalized-envelopes}
\end{align}
\begin{align}\label{reform-prob-pen}
    \min_{x\in X}~ \fbeta(x) \quad \text{s.t.} \quad \gbeta(x)\leq 0 .
\end{align}
Since $0\le\frac{\bphi}{2}\|y\|^2\le\frac{\bphi}{2}D_Y^2$ on $Y$ and similarly on $W$, taking maxima in \eqref{eq:pen-functions} gives the uniform bounds
\begin{equation}\label{eq:envelope-sandwich}
f(x)-\tfrac{\bphi}{2}D_Y^2\;\le\;\fbeta(x)\;\le\; f(x),
\qquad
g(x)-\tfrac{\bpsi}{2}D_W^2\;\le\;\gbeta(x)\;\le\; g(x),
\qquad\forall x\in\mathbb R^n .
\end{equation}
\crev{Thus, every feasible point of \eqref{original-problem} is feasible for \eqref{reform-prob-pen}, any point satisfying $\gbeta(x)\leq0$ satisfies $g(x)\leq\frac{\bpsi}{2}D_W^2$, and the regularized objective differs from $f$ by at most $\frac{\bphi}{2}D_Y^2$. As $\bphi,\bpsi\rightarrow 0$, these errors vanish, but the Lipschitz constants of the gradients of $\fbeta$ and $\gbeta$ grow without bound (see Lemma~\ref{lem:pen-obj-env}). The choices of $\bphi$ and $\bpsi$ in Section~\ref{sec:conv} balance these two effects.}

\crev{The following lemma collects the properties of the regularized max-functions used in the analysis.} Part (ii) follows from Danskin's theorem \citep{danskin1966theory,bertsekas1997nonlinear}, while parts (i) and (iii) are standard consequences of strong concavity \citep{nesterov2005smooth,lin2020gradient}. We include the proofs to make the dependence on $\bphi$ and $\bpsi$ explicit.

\begin{lemma}[\crev{Properties of the regularized max-functions}]\label{lem:pen-obj-env}
Let Assumptions~\ref{assum:diameters}--\ref{assum:con} hold and let $\bphi,\bpsi>0$. Then for every $x\in\mathbb R^n$ the maximizers $\ystar(x)\triangleq \argmax_{y\in Y}\tphi(x,y)$ and $\wstar(x)\triangleq \argmax_{w\in W}\tpsi(x,w)$ exist and are unique, and the following hold for all $x,x'\in\mathbb R^n$.
\begin{enumerate}
\item[(i)] \emph{(Lipschitz maximizers.)}
$\ \|\ystar(x)-\ystar(x')\|\leq \tfrac{L^{\phi}_{xy}}{\bphi}\|x-x'\|$
and
$\ \|\wstar(x)-\wstar(x')\|\leq \tfrac{L^{\psi}_{xw}}{\bpsi}\|x-x'\|$.
\item[(ii)] \emph{(Differentiability.)} $\fbeta$ and $\gbeta$ are continuously differentiable and satisfy $\nabla \fbeta (x)=\nabla_x\tphi(x,\ystar(x))=\nabla_x\phi(x,\ystar(x))$ and $\nabla \gbeta (x)=\nabla_x\tpsi(x,\wstar(x))=\nabla_x\psi(x,\wstar(x))$. In particular, for $x\in K$, $\|\nabla\fbeta(x)\|\le C_\phi$ and $\|\nabla\gbeta(x)\|\le C_\psi$.
\item[(iii)] \emph{(Lipschitz gradients.)} $\nabla\fbeta$ and $\nabla\gbeta$ are Lipschitz with constants $L_{\fbeta}\triangleq L^{\phi}_{xx}+(L^{\phi}_{xy})^2/\bphi$ and $L_{\gbeta}\triangleq L^{\psi}_{xx}+(L^{\psi}_{xw})^2/\bpsi$\crev{, respectively}.
\end{enumerate}
\end{lemma}

\begin{proof}
We prove the statements for $\tphi$; those for $\tpsi$ follow by identical steps with $(\phi,y,Y,\bphi,\allowbreak L^\phi_{xy},L^\phi_{xx},C_\phi)$ replaced by $(\psi,w,W,\bpsi,\allowbreak L^\psi_{xw},L^\psi_{xx},C_\psi)$. Existence and uniqueness of $\ystar(x)$ \crev{follow from} Remark~\ref{rem:penalized-props}: $\tphi(x,\cdot)$ is continuous and strongly concave on the nonempty compact convex set $Y$.

\emph{(i)} Abbreviate $y\triangleq\ystar(x)$ and $y'\triangleq\ystar(x')$. \crev{The first-order optimality conditions give}
$\langle \nabla_y\tphi(x,y),\,z-y\rangle \leq 0$ and $\langle \nabla_y\tphi(x',y'),\,z-y'\rangle \leq 0$ for all $z\in Y$. Choosing $z=y'$ in the first and $z=y$ in the second and adding,
\begin{align}\label{eq:vi-sum}
\big\langle \nabla_y\tphi(x,y)-\nabla_y\tphi(x',y'),\, y-y'\big\rangle \geq 0 .
\end{align}
\crev{Adding and subtracting $\nabla_y\tphi(x,y')$ in \eqref{eq:vi-sum} gives} $\langle \nabla_y \tphi(x,y)-\nabla_y\tphi(x,y'),\,y-y'\rangle+\langle \nabla_y \tphi(x,y')-\nabla_y \tphi(x',y'),\,y-y' \rangle \geq0$. By $\bphi$-strong concavity of $\tphi(x,\cdot)$ the first term is at most $-\bphi\|y-y'\|^2$, hence $\bphi\|y-y'\|^2\le\langle\nabla_y\tphi(x,y')-\nabla_y\tphi(x',y'),y-y'\rangle\le\|\nabla_y\phi(x,y')-\nabla_y\phi(x',y')\|\,\|y-y'\|\le L_{xy}^{\phi}\|x-x'\|\,\|y-y'\|$, where the second step \crev{uses the Cauchy--Schwarz inequality together with the identity} $\nabla_y\tphi(x,y')-\nabla_y\tphi(x',y')=\nabla_y\phi(x,y')-\nabla_y\phi(x',y')$, and the third is \eqref{eq:phi-Ly}. Dividing by $\bphi\|y-y'\|$ gives (i).

\emph{(ii)} Since $Y$ is nonempty and compact, $\tphi$ is continuously differentiable, and the maximizer $\ystar(x)$ is unique for every $x$, Danskin's theorem \citep{danskin1966theory,bertsekas1997nonlinear} applies to $\fbeta(x)=\max_{y\in Y}\tphi(x,y)$ and yields differentiability with $\nabla\fbeta(x)=\nabla_x\tphi(x,\ystar(x))$, which equals $\nabla_x\phi(x,\ystar(x))$ by \eqref{eq:same-x-gradients}. Continuity of $\nabla\fbeta$ follows from continuity of $\nabla_x\phi$ and of $\ystar(\cdot)$, the latter by (i). The bound $\|\nabla\fbeta(x)\|\le C_\phi$ on $K$ is Assumption~\ref{assum:obj}(iii).

\emph{(iii)} Combining (ii), \eqref{eq:phi-Lx}, and (i), $\|\nabla \fbeta(x)-\nabla \fbeta(x')\|= \|\nabla_x\phi(x,\ystar(x))-\nabla_x\phi(x',\ystar(x'))\|\leq L^{\phi}_{xx}\|x-x'\| + L^{\phi}_{xy}\|\ystar(x)-\ystar(x')\|\leq L_{\fbeta}\|x-x'\|$.
\end{proof}

\crev{Lemma~\ref{lem:pen-obj-env} quantifies the trade-off introduced by the regularization: decreasing $\bphi$ and $\bpsi$ reduces the approximation error in \eqref{eq:envelope-sandwich}, while the constants $L_{\fbeta}$ and $L_{\gbeta}$ grow at the rates $1/\bphi$ and $1/\bpsi$, respectively.}

Because $\tphi(x,\cdot)$ and $\tpsi(x,\cdot)$ are strongly concave, projected gradient ascent solves the inner maximization problems in \eqref{eq:penalized-envelopes} at a linear rate\crev{, so that these problems need only be solved approximately at each iteration of Algorithm~\ref{alg1}. For a given $x$, a projected gradient ascent step for $\tphi(x,\cdot)$ with stepsize $\eta_y>0$ maps $y\in Y$ to $\Pi_Y\big(y+\eta_y\nabla_y\tphi(x,y)\big)$, and similarly for $\tpsi(x,\cdot)$ with stepsize $\eta_w>0$.} The following lemma states the standard linear convergence bounds \citep{karimi2016linear,nesterov2018lectures,necoara2019linear}, with the proof included to make the constants explicit.

\begin{lemma}[\crev{Accuracy of the inner maximization}]\label{lem:inner-loop-accuracy}
Let Assumptions~\ref{assum:diameters}--\ref{assum:con} hold and let $\bphi,\bpsi>0$. \crev{Suppose that, in Algorithm~\ref{alg1}, $y_k$ and $w_k$ are obtained by $N_k\ge1$ and $M_k\ge1$ projected gradient ascent steps for $\tphi(x_k,\cdot)$ and $\tpsi(x_k,\cdot)$, respectively, started from arbitrary points of $Y$ and $W$,} with stepsizes $\eta_y=(L^\phi_{yy}+\bphi)^{-1}$ and $\eta_w=(L^\psi_{ww}+\bpsi)^{-1}$, and set
$\delta_y\triangleq\sqrt{L^\phi_{yy}/(L^\phi_{yy}+\bphi)}\in(0,1)$ and $\delta_w\triangleq\sqrt{L^\psi_{ww}/(L^\psi_{ww}+\bpsi)}\in(0,1)$.
Then, with $\Delta_1^y\triangleq 4D_Y^2$, $\Delta_1^w\triangleq 4D_W^2$, and $\Delta_2^w\triangleq 8D_W^2(L^\psi_{ww}+\bpsi)(1+\delta_w^{-1})$,
\crev{$\|y_k-\ystar(x_k)\|^2\leq\Delta_1^y\delta_y^{N_k}$, $\|w_k-\wstar(x_k)\|^2\leq\Delta_1^w\delta_w^{M_k}$, and}
\begin{align}\label{eq:psi-value}
\tpsi(x_k,w_k)\leq\gbeta(x_k)\leq\tpsi(x_k,w_k)+\Delta_2^w\delta_w^{M_k}.
\end{align}
\end{lemma}

\begin{proof}
Fix $x\in\mathbb R^n$ and write $u^*\triangleq\wstar(x)$; the argument for $y$ is identical. By Remark~\ref{rem:penalized-props}, $h\triangleq-\tpsi(x,\cdot)$ is $\bpsi$-strongly convex \crev{on $W$ and $\nabla h$ is $L$-Lipschitz on $W$ with $L\triangleq L^\psi_{ww}+\bpsi$.} 
For $u\in W$ let $u^+\triangleq\Pi_W(u-L^{-1}\nabla h(u))$. Lemma~\ref{lemma:eucl-proj} gives $\langle\nabla h(u),u^+-z\rangle\le L\langle u-u^+,u^+-z\rangle$ for all $z\in W$. Adding this to the descent inequality $h(u^+)\le h(u)+\langle\nabla h(u),u^+-u\rangle+\frac L2\|u^+-u\|^2$ 
and to the strong convexity inequality $h(u)\le h(z)-\langle\nabla h(u),z-u\rangle-\frac{\bpsi}{2}\|z-u\|^2$, and using $2\langle u-u^+,u^+-z\rangle+\|u^+-u\|^2=\|u-z\|^2-\|u^+-z\|^2$, we get $h(u^+)-h(z)\le\frac L2\big(\|u-z\|^2-\|u^+-z\|^2\big)-\frac{\bpsi}2\|u-z\|^2$. Taking $z=u^*$ and using $h(u^+)\ge h(u^*)$ gives $\|u^+-u^*\|^2\le(1-\bpsi/L)\|u-u^*\|^2=\delta_w^2\|u-u^*\|^2$. Hence, after $M$ steps started at any $u_0\in W$,
\begin{equation}\label{eq:inner-contraction}
\|u_M-u^*\|\le\delta_w^{M}\|u_0-u^*\|\le 2D_W\,\delta_w^{M},
\end{equation}
using Assumption~\ref{assum:diameters}. Squaring and using $\delta_w\in(0,1)$ gives $\|u_M-u^*\|^2\le4D_W^2\delta_w^{2M}\le\Delta_1^w\delta_w^{M}$, \crev{which is the bound on $w_k$; the proof of the bound on $y_k$ is identical}.

For \eqref{eq:psi-value}, the left inequality \crev{follows from} the definition of $\gbeta$. For the right inequality, \crev{we apply the argument of Lemma~\ref{descent-bds} to $\tpsi(x,\cdot)$ at the point $u_{M-1}$, whose projected gradient ascent step is $u_M$. Since $\tpsi(x,\cdot)$ is concave and its gradient is $(L^\psi_{ww}+\bpsi)$-Lipschitz on $W$ by \eqref{eq:pen-psi-Lw}}, taking the maximum over $w\in W$ gives $\gbeta(x)-\tpsi(x,u_M)\le 2D_W(\tfrac{1}{\eta_w}+L^\psi_{ww}+\bpsi)\|u_M-u_{M-1}\|= 4D_W(L^\psi_{ww}+\bpsi)\|u_M-u_{M-1}\|$. By \eqref{eq:inner-contraction} and the triangle inequality, $\|u_M-u_{M-1}\|\le\|u_M-u^*\|+\|u^*-u_{M-1}\|\le 2D_W(1+\delta_w^{-1})\delta_w^{M}$. Combining the two bounds yields \eqref{eq:psi-value} with the stated $\Delta_2^w$.
\end{proof}

\begin{remark}\label{cons-env-bounds}
\crev{Combining \eqref{eq:psi-value} with \eqref{eq:envelope-sandwich} and $\tpsi(x_k,w_k)\leq\psi(x_k,w_k)$ relates the computed value $\psi(x_k,w_k)$ to the constraint value $g(x_k)$ of the original problem:}
\begin{align}\label{eq:g-two-sided}
    \psi(x_k,w_k) \;\leq\; g(x_k)\;\leq\; \psi(x_k,w_k)+\Delta_2^w \delta_w^{M_k}+\tfrac{\bpsi}{2}D_W^2 .
\end{align}
\crev{The lower bound is immediate from the definition of $g$. The upper bound separates the error due to the inexact inner maximization, $\Delta_2^w\delta_w^{M_k}$, which decreases as $M_k$ increases, from the regularization error, $\frac{\bpsi}{2}D_W^2$, which decreases with $\bpsi$.}
\end{remark}

\section{\crev{Proposed Method}}\label{sec:approach}
Suppose first that the inner maximization problems are solved exactly. By Lemma~\ref{lem:pen-obj-env}, the gradients of the \crev{regularized max-functions} are $\nabla\fbeta(x_k)=\nabla_x\tphi(x_k,\ystar(x_k))$ and $\nabla\gbeta(x_k)=\nabla_x\tpsi(x_k,\wstar(x_k))$. \crev{In the absence of the semi-infinite constraint, a natural primal update is a projected gradient step on $X$. To account for the constraint, the search direction must satisfy a linear inequality that ensures a decrease in the linearized constraint function. We then relax the inequality by a nonnegative slack variable, so that the direction-finding subproblem is feasible at every iterate.}

\crev{Let $s>0$ be a threshold on the computed constraint value and let $\Lambda>0$ be an upper bound imposed on the multiplier. Given the iterates $x_k\in X$, $y_k\in Y$, and $w_k\in W$, let us define the normalized barrier function}
\begin{align}\label{eq:normalized-barrier}
\rho_k\triangleq
\frac{\|\nabla_x\psi(x_k,w_k)\|}
{1+\Lambda\|\nabla_x\psi(x_k,w_k)\|}.
\end{align}
\crev{We call iteration $k$ \emph{active} if $\psi(x_k,w_k)\ge s$ and \emph{inactive} otherwise. At an active iteration, given a stepsize $\gamma_k>0$ and a barrier parameter $\alpha_k>0$, we compute}
\begin{align}\label{eq:qp}
(x_{k+1},\xi_k)=\argmin_{z\in X,\;\xi\ge0}\quad&
\langle\nabla_x\phi(x_k,y_k),z-x_k\rangle
+\frac{\|z-x_k\|^2}{2\gamma_k}+\Lambda\xi\notag\\
\textnormal{s.t.}\quad&
\langle\nabla_x\psi(x_k,w_k),z-x_k\rangle
\le-\gamma_k\alpha_k\rho_k+\xi.
\end{align}
The point $z=x_k$, $\xi=\gamma_k\alpha_k\rho_k$ is feasible \crev{for \eqref{eq:qp}}. Eliminating the slack \crev{variable shows that $x_{k+1}$ is the unique solution of the strongly convex problem}
\begin{align}\label{eq:hinge-model}
x_{k+1}=\argmin_{z\in X}\quad
\langle\nabla_x\phi(x_k,y_k),z-x_k\rangle
+\frac{\|z-x_k\|^2}{2\gamma_k}
+\Lambda\big[\langle\nabla_x\psi(x_k,w_k),z-x_k\rangle
+\gamma_k\alpha_k\rho_k\big]_+.
\end{align}
\crev{At an inactive iteration, we set $\lambda_k=\xi_k=0$ and take the projected gradient step
$x_{k+1}=\Pi_X(x_k-\gamma_k\nabla_x\phi(x_k,y_k))$.
By \eqref{eq:same-x-gradients}, the regularization does not affect the partial gradients with respect to $x$ used in these updates. Note also that the test for an active iteration uses the value $\psi(x_k,w_k)$ of the original function rather than $\tpsi(x_k,w_k)$.} We would also like to highlight that since the slack variable makes \eqref{eq:qp} feasible at every iterate, the analysis does not require a constraint qualification for the linearized constraint.

\crev{The multiplier $\lambda_k$ of the linear constraint in \eqref{eq:qp} is computed from its Lagrangian dual.} For $\lambda\in[0,\Lambda]$, let $z_k(\lambda)\triangleq\Pi_X\big(x_k-\gamma_k(\nabla_x\phi(x_k,y_k)+\lambda\nabla_x\psi(x_k,w_k))\big)$. \crev{Minimizing the Lagrangian of \eqref{eq:qp} over $\xi\ge0$ and $z\in X$ gives the one-dimensional concave dual problem}
\begin{align}\label{eq:lambda-dual}
\lambda_k\in\argmax_{0\le\lambda\le\Lambda}\quad&
\frac{1}{2\gamma_k}\dist^2\!\left(
x_k-\gamma_k(\nabla_x\phi(x_k,y_k)
+\lambda\nabla_x\psi(x_k,w_k)),X\right)\notag\\
&-\frac{\gamma_k}{2}\|\nabla_x\phi(x_k,y_k)
+\lambda\nabla_x\psi(x_k,w_k)\|^2
+\gamma_k\alpha_k\lambda\rho_k.
\end{align}
\crev{The dual objective is differentiable with derivative $\langle\nabla_x\psi(x_k,w_k),z_k(\lambda)-x_k\rangle+\gamma_k\alpha_k\rho_k$, which is continuous and nonincreasing in $\lambda$. Hence, $\lambda_k=0$ if this derivative is nonpositive at $\lambda=0$, $\lambda_k=\Lambda$ if it is nonnegative at $\lambda=\Lambda$, and otherwise $\lambda_k$ is a root of the derivative in $(0,\Lambda)$, which can be computed, e.g., by bisection. Each evaluation of the derivative requires one projection onto $X$, and $x_{k+1}=z_k(\lambda_k)$.}

\crev{Let $d_k\triangleq(x_{k+1}-x_k)/\gamma_k$. At every iteration, $x_{k+1}=\Pi_X\big(x_k-\gamma_k(\nabla_x\phi(x_k,y_k)+\lambda_k\nabla_x\psi(x_k,w_k))\big)$, and therefore there exists $v_k\in\mathcal N_X(x_{k+1})$ such that}
\begin{align}\label{eq:dk}
d_k=-\nabla_x\phi(x_k,y_k)
-\lambda_k\nabla_x\psi(x_k,w_k)-\crev{v_k}.
\end{align}
\crev{At an active iteration, the remaining optimality conditions of \eqref{eq:qp} are}
\begin{align}\label{eq:db-kkt}
&0\le\lambda_k\le\Lambda,\qquad \xi_k\ge0,\qquad
\langle\nabla_x\psi(x_k,w_k),\gamma_kd_k\rangle
+\gamma_k\alpha_k\rho_k-\xi_k\le0,\notag\\
&\lambda_k\big(\langle\nabla_x\psi(x_k,w_k),\gamma_kd_k\rangle
+\gamma_k\alpha_k\rho_k-\xi_k\big)=0,\qquad
(\Lambda-\lambda_k)\xi_k=0.
\end{align}
\crev{In particular, $\xi_k>0$ implies $\lambda_k=\Lambda$. In Section~\ref{sec:conv} we show that, under Assumption~\ref{assum:reg} and suitable parameter choices, $\lambda_k<\Lambda$ at every active iteration. Consequently, $\xi_k=0$ and the direction $d_k$ satisfies the dynamic barrier constraint without relaxation, i.e.,}
\begin{align}\label{eq:hard-barrier-guarantee}
\langle\nabla_x\psi(x_k,w_k),d_k\rangle\le-\alpha_k\rho_k.
\end{align}

For $X=\mathbb R^n$ and $\nabla_x\psi(x_k,w_k)\ne0$, \crev{the multiplier at an active iteration has the closed form}
\begin{align}\label{eq:lambdak}
\lambda_k=\Pi_{[0,\Lambda]}\left(
\frac{\alpha_k\rho_k
-\langle\nabla_x\psi(x_k,w_k),\nabla_x\phi(x_k,y_k)\rangle}
{\|\nabla_x\psi(x_k,w_k)\|^2}\right)\crev{,}
\end{align}
\crev{and $v_k=0$ in \eqref{eq:dk}. If $\nabla_x\psi(x_k,w_k)=0$ at an active iteration, then $\rho_k=0$ and we set $\lambda_k=\xi_k=0$, which satisfies \eqref{eq:db-kkt}.
Algorithm~\ref{alg1} summarizes the proposed method.}

\begin{algorithm}[H]
\caption{Inexact Dynamic Barrier Primal-Dual Method with Normalized Barrier (iDB-PD)}\label{alg1}
\begin{algorithmic}[1]
\State \textbf{Input:} $x_0\in X$, \crev{$y_{-1}\in Y$, $w_{-1}\in W$, $s,\Lambda,\varepsilon>0$, $\bphi,\bpsi>0$, $\eta_y,\eta_w>0$, $\gamma_k,\alpha_k>0$, $N_k,M_k\ge1$, $T\ge1$}
\State \crev{Compute $y_0$ and $w_0$ by $N_0$ and $M_0$ projected gradient ascent steps for $\tphi(x_0,\cdot)$ and $\tpsi(x_0,\cdot)$, starting from $y_{-1}$ and $w_{-1}$}
\For{$k=0,\dots,T-1$}
 \State Compute $\rho_k$ by \eqref{eq:normalized-barrier}
 \If{$\psi(x_k,w_k)<s$ or $\nabla_x\psi(x_k,w_k)=0$}
  \State $\lambda_k\gets0$
 \ElsIf{$X=\mathbb R^n$}
  \State Compute $\lambda_k$ by \eqref{eq:lambdak}
 \Else
  \State \crev{Compute $\lambda_k$ by solving \eqref{eq:lambda-dual}}
 \EndIf
 \State $x_{k+1}\gets\Pi_X\big(x_k-\gamma_k(\nabla_x\phi(x_k,y_k)+\lambda_k\nabla_x\psi(x_k,w_k))\big)$
 \State $d_k\gets(x_{k+1}-x_k)/\gamma_k$
 \State \crev{Compute $y_{k+1}$ and $w_{k+1}$ by $N_{k+1}$ and $M_{k+1}$ projected gradient ascent steps for $\tphi(x_{k+1},\cdot)$ and $\tpsi(x_{k+1},\cdot)$, starting from $y_k$ and $w_k$}
\EndFor
\State Choose $t\in\argmin_{0\le k<T}\big\{\|d_k\|^2+(\varepsilon^2/16)\mathbf1_{\{\psi(x_k,w_k)\ge3s\}}\big\}$
\State \crev{\textbf{Output:} $(x_{t+1},y_t,w_t,\lambda_t)$}
\end{algorithmic}
\end{algorithm}
\crev{Note that the selection of the index $t$ in Algorithm~\ref{alg1} uses only computed quantities; moreover, the method requires projections onto $X$, $Y$, and $W$.} 

\crev{Subproblems with penalized slack variables and bounded multipliers are standard in prox-linear methods~\citep{drusvyatskiy2016efficiency}. In \eqref{eq:qp}, the penalty is applied to the violation of the dynamic barrier constraint on the direction rather than to a linearization of the constraint $g(x)\le s$. The normalization in \eqref{eq:normalized-barrier} guarantees $\Lambda\rho_k\le1$, which yields a bound on the direction $d_k$ that is independent of $\Lambda$ (Lemma~\ref{lem:barrier-bounds}) and is used to show that the slack variable vanishes at every active iteration (Lemma~\ref{lem:hard-enforcement}). As a result, the method retains the decrease property \eqref{eq:hard-barrier-guarantee} of dynamic barrier methods.}

\section{Convergence Analysis}\label{sec:conv}
\crev{This section establishes the convergence guarantees for Algorithm~\ref{alg1}. We first bound the direction $d_k$ and the multiplier $\lambda_k$ using the feasibility of \eqref{eq:qp}. We then use Assumption~\ref{assum:reg} at the iterate $x_{k+1}$ to show that $\lambda_k<\Lambda$, and hence $\xi_k=0$, at every active iteration. Next, we combine the resulting inequality \eqref{eq:hard-barrier-guarantee} with the descent of the objective through a merit function. Finally, we specify the parameters and derive the complexity bounds.}

\crev{Throughout this section, $s>0$ and $\Lambda>0$ are fixed, and $\eta_y,\eta_w$ denote the stepsizes of the inner updates. We define the projected-gradient residuals of the original inner problems by} $r^y(x,y)\triangleq\|y-\Pi_Y(y+\eta_y\nabla_y\phi(x,y))\|$ and $r^w(x,w)\triangleq\|w-\Pi_W(w+\eta_w\nabla_w\psi(x,w))\|$, and write $r_k^y\crev{\triangleq}r^y(x_k,y_k)$ and $r_k^w\crev{\triangleq}r^w(x_k,w_k)$. \crev{For the set $X$, primal stationarity is measured at $x_{k+1}$, since the normal vector $v_k$ in \eqref{eq:dk} belongs to $\mathcal N_X(x_{k+1})$.}

\subsection{\crev{Bounds on the Subproblem Solution}}\label{sec:conv-prelim}
\begin{lemma}[\crev{Bounds on the direction and the multiplier}]\label{lem:barrier-bounds}
Let Assumptions~\ref{assum:diameters}--\ref{assum:con} hold, and let $0<\alpha_k\le1$. For every $\gamma_k,\Lambda,s>0$, \crev{problem \eqref{eq:qp} has a unique solution $(x_{k+1},\xi_k)$, and there exists a multiplier $\lambda_k$ such that \eqref{eq:dk}--\eqref{eq:db-kkt} hold. Moreover, at every iteration of Algorithm~\ref{alg1},}
\begin{align}\label{eq:db-basic-bounds}
0\le\lambda_k\le\Lambda,\qquad
\Lambda\rho_k\le1,\qquad \lambda_k\rho_k\le1,\qquad
\|d_k\|\le D\triangleq C_\phi+\sqrt{C_\phi^2+2}.
\end{align}
\end{lemma}
\begin{proof}
\crev{By \eqref{eq:hinge-model}, $x_{k+1}$ minimizes the sum of a strongly convex quadratic function and a convex function over the nonempty closed convex set $X$; hence it exists and is unique, and so is $\xi_k=[\langle\nabla_x\psi(x_k,w_k),x_{k+1}-x_k\rangle+\gamma_k\alpha_k\rho_k]_+$ since $\Lambda>0$. Problem \eqref{eq:qp} is convex with an affine inequality constraint that is strictly satisfied for $z$ in the relative interior of $X$ and $\xi$ sufficiently large; therefore a Lagrange multiplier $\lambda_k\ge0$ exists. Minimizing the Lagrangian over $\xi\ge0$ shows that $\lambda_k\le\Lambda$ and $(\Lambda-\lambda_k)\xi_k=0$, and minimizing it over $z\in X$ gives $x_{k+1}=z_k(\lambda_k)$, which yields \eqref{eq:dk} by Lemma~\ref{lemma:eucl-proj}; the remaining conditions in \eqref{eq:db-kkt} are primal feasibility and complementary slackness. By strong duality, the Lagrange multipliers of \eqref{eq:qp} are exactly the solutions of the dual problem \eqref{eq:lambda-dual}; hence the multiplier $\lambda_k$ computed in Algorithm~\ref{alg1}, as well as the choice $\lambda_k=0$ when $\nabla_x\psi(x_k,w_k)=0$, satisfies \eqref{eq:dk}--\eqref{eq:db-kkt}. The definition \eqref{eq:normalized-barrier} gives $\Lambda\rho_k\le1$, and hence $\lambda_k\rho_k\le1$.}

\crev{At an active iteration, we compare the optimal value of \eqref{eq:qp} with the objective value at the feasible point $z=x_k$, $\xi=\gamma_k\alpha_k\rho_k$. Since $\Lambda\xi_k\ge0$,} $\gamma_k\langle\nabla_x\phi(x_k,y_k),d_k\rangle+\frac{\gamma_k}{2}\|d_k\|^2\le\Lambda\gamma_k\alpha_k\rho_k\le\gamma_k$. \crev{Since $x_k\in K$, Assumption~\ref{assum:obj}(iii) gives $\|d_k\|^2/2-C_\phi\|d_k\|\le1$, and therefore $\|d_k\|\le D$. At an inactive iteration, or if $\nabla_x\psi(x_k,w_k)=0$, we have $\lambda_k=0$ and $x_{k+1}=\Pi_X(x_k-\gamma_k\nabla_x\phi(x_k,y_k))$; since $x_k=\Pi_X(x_k)$, the nonexpansiveness of $\Pi_X$ gives $\|d_k\|\le C_\phi\le D$.}
\end{proof}

\crev{The bounds in Lemma~\ref{lem:barrier-bounds} do not require Assumption~\ref{assum:reg}, and the constant $D$ is independent of $\Lambda$, $s$, and $\gamma_k$. The next lemma shows that, under Assumption~\ref{assum:reg}, the upper bound $\Lambda$ on the multiplier is not attained.}

\begin{lemma}[\crev{Zero slack at active iterations}]\label{lem:hard-enforcement}
Let Assumptions~\ref{assum:diameters}--\ref{assum:reg} hold. With $D$ in \eqref{eq:db-basic-bounds}, \crev{let $A\ge\max\{1,2\mu(C_\phi+2D+1)\}$, $0<s\le1$, and $\Lambda=A s^{1-2\theta}$, and define $\ell_\Lambda\triangleq L_{xx}^\phi+\Lambda L_{xx}^\psi$.} Suppose $0<\alpha_k\le1$, $\gamma_k\ell_\Lambda\le1$, and $\gamma_k C_\psi D\le s/2$. \crev{Then, at every active iteration, $\nabla_x\psi(x_k,w_k)\neq0$,} $\lambda_k<\Lambda$, $\xi_k=0$, $\langle\nabla_x\psi(x_k,w_k),d_k\rangle\le-\alpha_k\rho_k$ \crev{with equality if $\lambda_k>0$}, $\rho_k\ge1/(2\Lambda)$, \crev{and} $\psi(x_{k+1},w_k)\ge s/2$.
\end{lemma}
\begin{proof}
\crev{Consider an active iteration, so that $\psi(x_k,w_k)\ge s>0$. Since $0\in\mathcal N_X(x_k)$, Assumption~\ref{assum:reg} at $x_k\in K$ gives
\begin{equation}\label{eq:grad-lower}
\|\nabla_x\psi(x_k,w_k)\|\ge\dist\big(\nabla_x\psi(x_k,w_k),-\mathcal N_X(x_k)\big)\ge\mu^{-1}\psi(x_k,w_k)^{2\theta-1}\ge\mu^{-1}s^{2\theta-1}>0,
\end{equation}
where the third inequality uses $2\theta-1\ge0$. In particular, $\nabla_x\psi(x_k,w_k)\ne0$, so $\lambda_k$ is a solution of \eqref{eq:lambda-dual} and satisfies \eqref{eq:dk}--\eqref{eq:db-kkt} by Lemma~\ref{lem:barrier-bounds}. Moreover, $\Lambda\|\nabla_x\psi(x_k,w_k)\|\ge A/\mu\ge1$, and \eqref{eq:normalized-barrier} gives $\Lambda\rho_k\ge1/2$.}

\crev{Since $x_k,x_{k+1}\in K$ and $K$ is convex, Assumption~\ref{assum:con}(iii) and $\|d_k\|\le D$ give $\psi(x_{k+1},w_k)\ge \psi(x_k,w_k)-C_\psi\gamma_k\|d_k\|\ge s-\gamma_kC_\psi D\ge s/2$. Next, by \eqref{eq:dk}, \eqref{eq:phi-Lx}, \eqref{eq:psi-Lx}, and $\gamma_k\ell_{\lambda_k}\le\gamma_k\ell_\Lambda\le1$,}
\begin{align}\label{eq:db-next-residual-bound}
\crev{\big\|\nabla_x\phi(x_{k+1},y_k)
+\lambda_k\nabla_x\psi(x_{k+1},w_k)+v_k\big\|
\le(1+\gamma_k\ell_{\lambda_k})\|d_k\|\le2D.}
\end{align}
\crev{Suppose, to arrive at a contradiction, that $\lambda_k=\Lambda$. Since $v_k\in\mathcal N_X(x_{k+1})$, $\mathcal N_X(x_{k+1})$ is a cone, and $\|\nabla_x\phi(x_{k+1},y_k)\|\le C_\phi$, the left-hand side of \eqref{eq:db-next-residual-bound} is at least $\Lambda\dist\big(\nabla_x\psi(x_{k+1},w_k),-\mathcal N_X(x_{k+1})\big)-C_\phi$. Applying Assumption~\ref{assum:reg} at $x_{k+1}\in K$ with $\psi(x_{k+1},w_k)\ge s/2>0$, this quantity is at least}
$\frac{\Lambda}{\mu}(s/2)^{2\theta-1}-C_\phi=\frac{A}{\mu\,2^{2\theta-1}}-C_\phi\ge\crev{\frac{A}{2\mu}-C_\phi\ge}2D+1$, \crev{which contradicts \eqref{eq:db-next-residual-bound}.} Hence $\lambda_k<\Lambda$, and \eqref{eq:db-kkt} gives $\xi_k=0$ and \crev{$\langle\nabla_x\psi(x_k,w_k),d_k\rangle\le-\alpha_k\rho_k$}, with equality when $\lambda_k>0$.
\end{proof}

\begin{remark}[\crev{Choice of the barrier function}]\label{rem:barrier-choice}
\crev{The normalization in \eqref{eq:normalized-barrier} is critical in Lemma~\ref{lem:barrier-bounds}. In particular, one may \nrev{use} $\rho_k=\|\nabla_x\psi(x_k,w_k)\|$ following \cite{melcher2026semi}\nrev{; however,} with this choice one only obtains $\lambda_k\rho_k\le\Lambda C_\psi$, whereas \eqref{eq:normalized-barrier} gives $\lambda_k\rho_k\le1$ for every $\Lambda$. The results of this section remain valid if $\|\nabla_x\psi(x_k,w_k)\|$ in \eqref{eq:normalized-barrier} is replaced by
$\dist(\nabla_x\psi(x_k,w_k),-\mathcal N_X(x_k))
=\|\Pi_{T_X(x_k)}(-\nabla_x\psi(x_k,w_k))\|$, since Assumption~\ref{assum:reg} provides the same lower bound \eqref{eq:grad-lower} for this quantity at active iterations. This alternative requires a projection onto the tangent cone, whereas \eqref{eq:normalized-barrier} requires only the gradient. In contrast, Assumption~\ref{assum:reg} does not provide a lower bound on the norm of the projected gradient mapping with a fixed stepsize $h>0$. For example, for $X=[0,\infty)$, $\psi(x,w)=x$, and $0<x<h$, we have $\|\Pi_{T_X(x)}(-\nabla_x\psi(x,w))\|=1$, while $h^{-1}|x-\Pi_X(x-h)|=x/h$.}
\end{remark}

\begin{proposition}[\crev{Residual bounds}]\label{thm:pen-unpen}
\crev{Let Assumptions~\ref{assum:diameters}--\ref{assum:con} hold, and let $y_k$ and $w_k$ be computed as in Lemma~\ref{lem:inner-loop-accuracy}. Then, for every $k\ge0$, $\dist\big(0,\nabla_x\phi(x_{k+1},y_k)+\lambda_k\nabla_x\psi(x_{k+1},w_k)+\mathcal N_X(x_{k+1})\big)\le(1+\gamma_k\ell_{\lambda_k})\|d_k\|$
and, if $X=\mathbb R^n$, $\|\nabla_x\phi(x_k,y_k)+\lambda_k\nabla_x\psi(x_k,w_k)\|=\|d_k\|$. Moreover,}
\begin{align}\label{eq:inner-original-bounds}
\eta_y^{-1}r_k^y
&\le(2/\eta_y+\bphi+L_{yy}^\phi)(\Delta_1^y)^{1/2}\delta_y^{N_k/2}+\bphi D_Y,\notag\\
\eta_w^{-1}r_k^w
&\le(2/\eta_w+\bpsi+L_{ww}^\psi)(\Delta_1^w)^{1/2}\delta_w^{M_k/2}+\bpsi D_W,
\end{align}
\crev{and the residuals at $x_{k+1}$ satisfy}
\begin{align}\label{eq:point-transfer}
[g(x_{k+1})]_+&\le[g(x_k)]_++C_\psi\gamma_k\|d_k\|,\qquad
|\lambda_kg(x_{k+1})|\le|\lambda_kg(x_k)|+\lambda_kC_\psi\gamma_k\|d_k\|,\notag\\
\eta_y^{-1}r^y(x_{k+1},y_k)&\le\eta_y^{-1}r_k^y+L_{xy}^\phi\gamma_k\|d_k\|,\qquad
\lambda_k\eta_w^{-1}r^w(x_{k+1},w_k)\le\lambda_k\eta_w^{-1}r_k^w
+\lambda_k L_{xw}^\psi\gamma_k\|d_k\|.
\end{align}
\end{proposition}
\begin{proof}
\crev{By \eqref{eq:dk}, $\nabla_x\phi(x_{k+1},y_k)+\lambda_k\nabla_x\psi(x_{k+1},w_k)+v_k=-d_k+\big(\nabla_x\phi(x_{k+1},y_k)-\nabla_x\phi(x_k,y_k)\big)+\lambda_k\big(\nabla_x\psi(x_{k+1},w_k)-\nabla_x\psi(x_k,w_k)\big)$, whose norm is at most $\|d_k\|+\gamma_k\ell_{\lambda_k}\|d_k\|$ by \eqref{eq:phi-Lx}, \eqref{eq:psi-Lx}, and $x_{k+1}-x_k=\gamma_kd_k$. Since $v_k\in\mathcal N_X(x_{k+1})$, this proves the first claim. If $X=\mathbb R^n$, then $v_k=0$ and the stated identity follows from \eqref{eq:dk}.}

\crev{To prove \eqref{eq:inner-original-bounds}, let $\tilde r_k^y\triangleq\|y_k-\Pi_Y(y_k+\eta_y\nabla_y\tphi(x_k,y_k))\|$. Since $\ystar(x_k)$ is a fixed point of the map $y\mapsto\Pi_Y(y+\eta_y\nabla_y\tphi(x_k,y))$, the triangle inequality, the nonexpansiveness of $\Pi_Y$, and \eqref{eq:pen-phi-Ly} give
$\tilde r_k^y\le(2+\eta_y(\bphi+L_{yy}^\phi))\|y_k-\ystar(x_k)\|$.
Moreover, $\nabla_y\phi(x_k,y_k)-\nabla_y\tphi(x_k,y_k)=\bphi y_k$, so that $r_k^y\le\tilde r_k^y+\eta_y\bphi\|y_k\|\le\tilde r_k^y+\eta_y\bphi D_Y$. Dividing by $\eta_y$ and using Lemma~\ref{lem:inner-loop-accuracy} gives the first bound in \eqref{eq:inner-original-bounds}; the second follows in the same way.}

\crev{Finally, $g$ is $C_\psi$-Lipschitz on the convex set $K\ni x_k,x_{k+1}$ and $u\mapsto[u]_+$ is nonexpansive, which gives the first line of \eqref{eq:point-transfer}. The second line follows from the nonexpansiveness of $\Pi_Y$ and $\Pi_W$ together with \eqref{eq:phi-Ly} and \eqref{eq:psi-Lw}, e.g., $|r^y(x_{k+1},y_k)-r^y(x_k,y_k)|\le\eta_y\|\nabla_y\phi(x_{k+1},y_k)-\nabla_y\phi(x_k,y_k)\|\le\eta_yL_{xy}^\phi\gamma_k\|d_k\|$.}
\end{proof}

\subsection{\crev{Decrease of a Merit Function}}\label{sec:conv-descent}
\crev{In our analysis, we consider the following merit function} $\mathcal V_{\beta,s}(x)\triangleq\fbeta(x)+c\,\pi_s(\gbeta(x)-s)$ with $c\triangleq8\Lambda$, where \crev{$\pi_s(\tau)\triangleq0$ for $\tau\le0$, $\pi_s(\tau)\triangleq \tau^2/(2s)$ for $0<\tau<s$, and $\pi_s(\tau)\triangleq \tau-s/2$ for $\tau\ge s$. 
The function $\pi_s$ is continuously differentiable with $\pi_s'(\tau)=\min\{1,[\tau]_+/s\}\in[0,1]$, which is $(1/s)$-Lipschitz. Since $\gbeta$ is $C_\psi$-Lipschitz on $K$ and $\|\nabla\gbeta\|\le C_\psi$ on $K$ by Lemma~\ref{lem:pen-obj-env}, it follows that $\nabla\mathcal V_{\beta,s}=\nabla\fbeta+c\,\pi_s'(\gbeta-s)\nabla\gbeta$ is Lipschitz on $K$ with constant $L_{\mathcal V}\triangleq L_{\fbeta}+c(L_{\gbeta}+C_\psi^2/s)$. We denote the error in the computed constraint value by $e_k\triangleq\gbeta(x_k)-\tpsi(x_k,w_k)$; by \eqref{eq:psi-value}, $0\le e_k\le\Delta_2^w\delta_w^{M_k}$. Finally, let}
\begin{align}\label{eq:db-gap}
\Delta_V\triangleq\fbeta(x_0)-\min_{x\in K}\fbeta(x)
+c[\gbeta(x_0)-s]_+
\le C_\phi\operatorname{diam}(K)+c[g(x_0)]_+\crev{,}
\end{align}
where the inequality follows from Lemma~\ref{lem:pen-obj-env}(ii) and \eqref{eq:envelope-sandwich}. By \eqref{eq:psi-value}, the second term of $\Delta_V$ is bounded by 
$c[\tpsi(x_0,w_0)+\Delta_2^w\delta_w^{M_0}-s]_+$.

\begin{lemma}[\crev{Decrease of the merit function}]\label{lem:db-merit}
Let the hypotheses of Lemma~\ref{lem:hard-enforcement} hold, \crev{let $y_k$ and $w_k$ be computed as in Lemma~\ref{lem:inner-loop-accuracy}, and suppose that $\gamma_k=\gamma\le L_{\mathcal V}^{-1}$ for all $k\ge0$ and that, for every $k\ge0$,}
\begin{align}\label{eq:db-merit-errors}
DL_{xy}^\phi\sqrt{\Delta_1^y}\,\delta_y^{N_k/2}\le \crev{\frac{\alpha_k}{2}},\quad
cDL_{xw}^\psi\sqrt{\Delta_1^w}\,\delta_w^{M_k/2}\le \crev{\frac{\alpha_k}{2}},
\quad 
\frac{cDC_\psi\Delta_2^w}{s}\delta_w^{M_k}\le \crev{\frac{\alpha_k}{2}},\quad
\frac{\bpsi D_W^2}{2}\le \frac{s}{4}.
\end{align}
Then\crev{, for every $k\ge0$,}
\begin{align}\label{eq:db-directional-merit}
\langle\nabla\mathcal V_{\beta,s}(x_k),d_k\rangle
\le-\|d_k\|^2+\crev{2\alpha_k-4\alpha_k}\mathbf1_{\{\psi(x_k,w_k)\ge3s\}}.
\end{align}
Consequently, \crev{for every $T\ge1$,}
\begin{align}\label{eq:db-accumulation}
\crev{\sum_{k=0}^{T-1}\left(\|d_k\|^2+8\alpha_k\mathbf1_{\{\psi(x_k,w_k)\ge3s\}}\right)
\le\frac{2\Delta_V}{\gamma}+4\sum_{k=0}^{T-1}\alpha_k.}
\end{align}
\end{lemma}
\begin{proof}
\crev{At every iteration, $\langle v_k,d_k\rangle\ge0$, because $v_k\in\mathcal N_X(x_{k+1})$ and $x_k\in X$. Hence, taking the inner product of \eqref{eq:dk} with $d_k$,
\begin{equation}\label{eq:obj-dir}
\langle\nabla_x\phi(x_k,y_k),d_k\rangle\le-\|d_k\|^2-\lambda_k\langle\nabla_x\psi(x_k,w_k),d_k\rangle.
\end{equation}
Moreover, by Lemma~\ref{lem:pen-obj-env}(ii), \eqref{eq:phi-Lx}, \eqref{eq:psi-Lx}, Lemma~\ref{lem:inner-loop-accuracy}, and $\|d_k\|\le D$,
\begin{align}\label{eq:grad-errors}
\langle\nabla\fbeta(x_k)-\nabla_x\phi(x_k,y_k),d_k\rangle&\le DL_{xy}^\phi\sqrt{\Delta_1^y}\,\delta_y^{N_k/2},\notag\\
\langle\nabla\gbeta(x_k)-\nabla_x\psi(x_k,w_k),d_k\rangle&\le DL_{xw}^\psi\sqrt{\Delta_1^w}\,\delta_w^{M_k/2}.
\end{align}
Let $\pi_k'\triangleq\pi_s'(\gbeta(x_k)-s)\in[0,1]$.}

\crev{For an active iteration, by Lemma~\ref{lem:hard-enforcement}, $\xi_k=0$, $\langle\nabla_x\psi(x_k,w_k),d_k\rangle\le-\alpha_k\rho_k$, and $\lambda_k\langle\nabla_x\psi(x_k,w_k),d_k\rangle=-\alpha_k\lambda_k\rho_k$. Hence \eqref{eq:obj-dir} gives $\langle\nabla_x\phi(x_k,y_k),d_k\rangle\le-\|d_k\|^2+\alpha_k\lambda_k\rho_k\le-\|d_k\|^2+\alpha_k$, where the last step uses $\lambda_k\rho_k\le1$. Combining this bound with \eqref{eq:grad-errors}, $\pi_k'\in[0,1]$, and the first two conditions in \eqref{eq:db-merit-errors},
\begin{equation*}
\langle\nabla\mathcal V_{\beta,s}(x_k),d_k\rangle\le-\|d_k\|^2+2\alpha_k-c\,\alpha_k\,\pi_k'\rho_k.
\end{equation*}
The last term is nonpositive. If $\psi(x_k,w_k)\ge3s$, then by the last condition in \eqref{eq:db-merit-errors},
$\gbeta(x_k)\ge\tpsi(x_k,w_k)\ge3s-\bpsi D_W^2/2\ge 11s/4>2s$, so that $\pi_k'=1$; moreover, $c\rho_k=8\Lambda\rho_k\ge4$ by Lemma~\ref{lem:hard-enforcement}. This proves \eqref{eq:db-directional-merit}.}

\crev{\nrev{At an inactive iteration}, we have $\lambda_k=0$, so \eqref{eq:obj-dir} gives
$\langle\nabla_x\phi(x_k,y_k),d_k\rangle\le-\|d_k\|^2$.
Since $\gbeta(x_k)=\tpsi(x_k,w_k)+e_k\le\psi(x_k,w_k)+e_k<s+e_k$, we have
$\pi_k'\le e_k/s\le\Delta_2^w\delta_w^{M_k}/s$, and therefore $c\,\pi_k'\langle\nabla\gbeta(x_k),d_k\rangle\le cDC_\psi\Delta_2^w\delta_w^{M_k}/s\le\alpha_k/2$ by Lemma~\ref{lem:pen-obj-env}(ii) and the third condition in \eqref{eq:db-merit-errors}. Together with the first bound in \eqref{eq:grad-errors} and the first condition in \eqref{eq:db-merit-errors}, this gives $\langle\nabla\mathcal V_{\beta,s}(x_k),d_k\rangle\le-\|d_k\|^2+\alpha_k$. Since $\psi(x_k,w_k)<s$, the indicator in \eqref{eq:db-directional-merit} is zero, and \eqref{eq:db-directional-merit} holds.}

\crev{Since $x_k,x_{k+1}\in K$, $K$ is convex, $\nabla\mathcal V_{\beta,s}$ is $L_{\mathcal V}$-Lipschitz on $K$, and $\gamma L_{\mathcal V}\le1$, the descent lemma and \eqref{eq:db-directional-merit} give} $\mathcal V_{\beta,s}(x_{k+1})-\mathcal V_{\beta,s}(x_k)\le\crev{\gamma\langle\nabla\mathcal V_{\beta,s}(x_k),d_k\rangle+\frac{\gamma}{2}\|d_k\|^2\le}-\frac\gamma2\|d_k\|^2+\crev{2\gamma\alpha_k-4\gamma\alpha_k}\mathbf1_{\{\psi(x_k,w_k)\ge3s\}}$. \crev{Summing over $k=0,\dots,T-1$, using $\mathcal V_{\beta,s}(x_T)\ge\fbeta(x_T)\ge\min_{x\in K}\fbeta(x)$ and
$\pi_s(\gbeta(x_0)-s)\le[\gbeta(x_0)-s]_+$, and multiplying by $2/\gamma$ gives \eqref{eq:db-accumulation}.}
\end{proof}

\subsection{\crev{Output Selection}}\label{sec:conv-feasibility}
\begin{lemma}[\crev{Output selection}]\label{lem:db-output}
\crev{Under the premises of Lemma~\ref{lem:db-merit}, let $\varepsilon\in(0,1]$, and let $K_0\ge0$ be an integer such that $\alpha_k\le\varepsilon^2/128$ for all $k\ge K_0$. Suppose that}
\begin{align}\label{eq:db-horizon}
\crev{\sum_{k=K_0}^{T-1}\alpha_k>\frac{\Delta_V}{2\gamma}+\sum_{k=0}^{K_0-1}\alpha_k,}
\end{align}
\crev{and let $t$ be the index selected in Algorithm~\ref{alg1}.} Then \crev{$\|d_t\|\le\varepsilon/4$ and $\psi(x_t,w_t)<3s$.}
If in addition \crev{$e_t\le s/4$}, then
\begin{align}\label{eq:db-feas-output}
[g(x_{t+1})]_+\le4s,\qquad
|\lambda_tg(x_{t+1})|\le4\Lambda s.
\end{align}
\crev{For $X=\mathbb R^n$, the bounds in \eqref{eq:db-feas-output} also hold with $x_t$ in place of $x_{t+1}$.}
\end{lemma}
\begin{proof}
\crev{Let $u\triangleq\varepsilon/4$ and $\mathbf 1_k\triangleq\mathbf1_{\{\psi(x_k,w_k)\ge3s\}}$. Condition \eqref{eq:db-horizon} implies $T>K_0$, since otherwise its left-hand side is zero. Suppose, to arrive at a contradiction, that $\|d_k\|^2+u^2\mathbf 1_k\ge u^2$ for all $0\le k<T$. For $k\ge K_0$, we have $8\alpha_k\le u^2$; hence either $\mathbf 1_k=1$, or $\mathbf 1_k=0$ and $\|d_k\|^2\ge u^2\ge8\alpha_k$, and in both cases $\|d_k\|^2+8\alpha_k\mathbf 1_k\ge8\alpha_k$. Bounding the summands in \eqref{eq:db-accumulation} with $k<K_0$ from below by zero, we obtain $8\sum_{k=K_0}^{T-1}\alpha_k\le2\Delta_V/\gamma+4\sum_{k=0}^{T-1}\alpha_k$, that is, $\sum_{k=K_0}^{T-1}\alpha_k\le\Delta_V/(2\gamma)+\sum_{k=0}^{K_0-1}\alpha_k$, which contradicts \eqref{eq:db-horizon}. Hence $\min_{0\le k<T}\{\|d_k\|^2+u^2\mathbf 1_k\}<u^2$, and the index $t$ selected in Algorithm~\ref{alg1} satisfies $\|d_t\|^2+u^2\mathbf 1_t<u^2$, that is, $\mathbf 1_t=0$ and $\|d_t\|<u$. This proves the first claim.}

\crev{By \eqref{eq:envelope-sandwich}, the definition of $e_t$, and the last condition in \eqref{eq:db-merit-errors}, $g(x_t)\le\gbeta(x_t)+\bpsi D_W^2/2\le\psi(x_t,w_t)+e_t+\bpsi D_W^2/2<7s/2$. By \eqref{eq:point-transfer}, $[g(x_{t+1})]_+\le[g(x_t)]_++C_\psi\gamma\|d_t\|\le 7s/2+\gamma C_\psi D\le4s$, which is the first inequality in \eqref{eq:db-feas-output}. If $\lambda_t=0$, the second inequality is trivial. If $\lambda_t>0$, then iteration $t$ is active and Lemma~\ref{lem:hard-enforcement} gives $g(x_{t+1})\ge\psi(x_{t+1},w_t)\ge s/2>0$; hence $|\lambda_tg(x_{t+1})|=\lambda_t[g(x_{t+1})]_+\le4\Lambda s$. For $X=\mathbb R^n$ and the point $x_t$, the first bound follows from $g(x_t)<7s/2$; if $\lambda_t>0$, then $g(x_t)\ge\psi(x_t,w_t)\ge s>0$, and therefore $|\lambda_tg(x_t)|\le 7\Lambda s/2$.}
\end{proof}

\subsection{Parameter Choices and Complexity}\label{sec:conv-complexity}
Now, we are ready to establish the complexity of our proposed method. We also would like to highlight that each outer iteration of iDB-PD requires one evaluation of $\nabla_x\phi$, $\nabla_x\psi$, and $\psi$, and either a projected gradient step or the solution of the one-dimensional dual problem \eqref{eq:lambda-dual}.
\begin{theorem}[\crev{Iteration complexity of iDB-PD}]\label{thm:db-complexity}
Let Assumptions~\ref{assum:diameters}--\ref{assum:reg} hold with $\theta\in[1/2,1)$, and let $\varepsilon\in(0,1]$ \crev{and $\alpha_0\in(0,1]$}. With $D$ in \eqref{eq:db-basic-bounds}, set $p\triangleq1/(2-2\theta)$, $A\triangleq\max\{1,2\mu(C_\phi+2D+1)\}$, $s\triangleq(\varepsilon/(40A))^p$, $\Lambda\triangleq A s^{1-2\theta}$, $c\triangleq8\Lambda$, $\delta_\varepsilon\triangleq\varepsilon^2/(16(1+\ell_\Lambda))$, and \crev{$\alpha_k\triangleq\alpha_0(k+1)^{\theta-1}$ for all $k\ge0$. Choose the regularization parameters $\bphi\triangleq\min\{1,\delta_\varepsilon/(4D_Y)\}$ and $\bpsi\triangleq\min\{1,\delta_\varepsilon/(4\Lambda D_W),s/(2D_W^2)\}$, the inner stepsizes $\eta_y$ and $\eta_w$ of Lemma~\ref{lem:inner-loop-accuracy}, and the constant stepsize $\gamma_k=\gamma$ for all $k\ge0$, where}
\begin{align}\label{eq:db-step}
\gamma\triangleq\min\left\{1,\ L_{\mathcal V}^{-1},\
\frac1{1+\ell_\Lambda},\ \frac{s}{2D(1+C_\psi)},\
\frac{\delta_\varepsilon}{\varepsilon(1+\Lambda)(1+L_{xy}^\phi+L_{xw}^\psi)}\right\}.
\end{align}
\crev{Define $\Gamma_y\triangleq\max\big\{1,\allowbreak\,2(2/\eta_y+\bphi+L_{yy}^\phi)\sqrt{\Delta_1^y},\allowbreak\,16DL_{xy}^\phi\sqrt{\Delta_1^y}\big\}$ and $\Gamma_w\triangleq\max\big\{1,\allowbreak\,2\Lambda(2/\eta_w+\bpsi+L_{ww}^\psi)\sqrt{\Delta_1^w},\allowbreak\,\sqrt{2\Delta_2^w},\allowbreak\,16cDL_{xw}^\psi\sqrt{\Delta_1^w},\allowbreak\,\sqrt{16cDC_\psi\Delta_2^w}\big\}$, and, for $k\ge0$, let $\tau_k\triangleq\min\{\delta_\varepsilon,16\alpha_k\}$, $N_k\triangleq\max\big\{1,\big\lceil4\log(2\Gamma_y/\tau_k)/\log(1+\bphi/L_{yy}^\phi)\big\rceil\big\}$, and $M_k\triangleq\max\big\{1,\big\lceil4\log(2\Gamma_w/(\tau_ks))/\log(1+\bpsi/L_{ww}^\psi)\big\rceil\big\}$. Let $T$ be an integer such that}
\begin{align}\label{eq:db-T}
\crev{T\ge\max\Big\{16\big\lceil(128\alpha_0/\varepsilon^2)^{1/(1-\theta)}\big\rceil,\ \big(\Delta_V/(\gamma\alpha_0)\big)^{1/\theta}\Big\},}
\end{align}
\crev{and suppose that the dual problem \eqref{eq:lambda-dual} is solved exactly at every active iteration. Then the following hold.
\begin{enumerate}
\item[(i)] At every active iteration, $\lambda_k<\Lambda$, $\xi_k=0$, and \eqref{eq:hard-barrier-guarantee} holds.
\item[(ii)] The output $(x_{t+1},y_t,w_t,\lambda_t)$ of Algorithm~\ref{alg1} is a $(\delta_\varepsilon,\varepsilon)$-KKT point of \eqref{original-problem} in the sense of Definition~\ref{def:eps-delta-KKT}.
\item[(iii)] The pair $(x_{t+1},\lambda_t)$ is an $\hat\varepsilon$-KKT point of \eqref{original-problem} in the sense of Definition~\ref{def:eps-KKT} with $\hat\varepsilon=\big(4+4C_2+2\sqrt{2C_1}\big)\varepsilon$, where the constants $C_1$ and $C_2$ of Proposition~\ref{prop:KKTconnection} satisfy $C_1\le4(D_Y+D_W)$ and $C_2\le L_{xy}^\phi/L_{yy}^\phi+L_{xw}^\psi/L_{ww}^\psi$.
\item[(iv)] If $X=\mathbb R^n$, then (ii) and (iii) also hold with $x_t$ in place of $x_{t+1}$.
\item[(v)] Let $T$ be the smallest integer satisfying \eqref{eq:db-T} with $\Delta_V$ replaced by its upper bound in \eqref{eq:db-gap}. Then, for fixed $\theta$, $\alpha_0$, and problem data, as $\varepsilon\downarrow0$, $T=\mathcal O(\varepsilon^{-4p})$, and $N_k=\mathcal O(\varepsilon^{-(p+1)}\log(1/\varepsilon))$ and $M_k=\mathcal O(\varepsilon^{-2p}\log(1/\varepsilon))$ uniformly for $0\le k\le T$.
In particular, Algorithm~\ref{alg1} requires
\begin{align}\label{eq:db-total-work}
T&=\mathcal O\big(\varepsilon^{-2/(1-\theta)}\big)\ \ \textnormal{outer iterations and}\notag\\
\textstyle\sum_{k=0}^{T}(N_k+M_k)&=\mathcal O\big(\varepsilon^{-3/(1-\theta)}\log(1/\varepsilon)\big)\ \ \textnormal{inner gradient evaluations}.
\end{align}
\end{enumerate}}%
\end{theorem}
\begin{proof}
\crev{\emph{Part (i).} Since $\varepsilon\le1$, $A\ge1$, and $p\ge1$, we have $s\le\varepsilon/(40A)\le1$, and since $1-2\theta\le0$, $\Lambda=As^{1-2\theta}\ge1$. Moreover, $0<\alpha_k\le\alpha_0\le1$, $\gamma\ell_\Lambda\le1$, and $\gamma C_\psi D\le s/2$ by \eqref{eq:db-step}. Hence the hypotheses of Lemma~\ref{lem:hard-enforcement} hold, which proves (i).}

\crev{Since $\delta_y^{N_k/2}=\exp\big(-\tfrac{N_k}4\log(1+\bphi/L^\phi_{yy})\big)$ and $\delta_w^{M_k/2}=\exp\big(-\tfrac{M_k}4\log(1+\bpsi/L^\psi_{ww})\big)$, the choice of $N_k$ and $M_k$ gives $\delta_y^{N_k/2}\le\tau_k/(2\Gamma_y)$ and $\delta_w^{M_k/2}\le\tau_ks/(2\Gamma_w)$. Using the definitions of $\Gamma_y$ and $\Gamma_w$, $\tau_k\le16\alpha_k$, $\tau_k\le\delta_\varepsilon\le1$, and $s\le1$, the first two quantities in \eqref{eq:db-merit-errors} are at most $\tau_k/32\le\alpha_k/2$, and the third is at most $\tau_k^2s/64\le\alpha_k/4$. The last condition in \eqref{eq:db-merit-errors} holds by the choice of $\bpsi$, and $\gamma\le L_{\mathcal V}^{-1}$ by \eqref{eq:db-step}. Hence Lemma~\ref{lem:db-merit} applies. Moreover, $e_k\le\Delta_2^w\delta_w^{M_k}\le\tau_k^2s^2/8\le s/4$ for all $k$.}

\crev{Next, let $K_0\triangleq\lceil(128\alpha_0/\varepsilon^2)^{1/(1-\theta)}\rceil-1\ge0$. For $k\ge K_0$, we have $(k+1)^{1-\theta}\ge128\alpha_0/\varepsilon^2$, that is, $\alpha_k\le\varepsilon^2/128$. Since $x\mapsto x^{\theta-1}$ is decreasing on $(0,\infty)$ and $T>K_0$ by \eqref{eq:db-T}, comparing sums with integrals gives
\begin{align*}
\sum_{k=K_0}^{T-1}\alpha_k&\ge\alpha_0\int_{K_0+1}^{T+1}x^{\theta-1}\,dx=\frac{\alpha_0}{\theta}\big((T+1)^\theta-(K_0+1)^\theta\big),\\
\sum_{k=0}^{K_0-1}\alpha_k&\le\alpha_0\int_0^{K_0}x^{\theta-1}\,dx\le\frac{\alpha_0}{\theta}(K_0+1)^\theta.
\end{align*}
By \eqref{eq:db-T} and $\theta\ge1/2$, we have $T\ge16(K_0+1)\ge4^{1/\theta}(K_0+1)$, that is, $T^\theta\ge4(K_0+1)^\theta$, and $T^\theta\ge\Delta_V/(\gamma\alpha_0)$. Hence, using $\theta\le1$,
\begin{equation*}
\sum_{k=K_0}^{T-1}\alpha_k-\sum_{k=0}^{K_0-1}\alpha_k>\frac{\alpha_0}{\theta}\big(T^\theta-2(K_0+1)^\theta\big)\ge\frac{\alpha_0T^\theta}{2\theta}\ge\frac{\Delta_V}{2\gamma},
\end{equation*}
which is \eqref{eq:db-horizon}. Therefore, Lemma~\ref{lem:db-output} applies. Finally, in \eqref{eq:inner-original-bounds} the terms involving $\delta_y^{N_k/2}$ and $\Lambda\delta_w^{M_k/2}$ are at most $\tau_k/4\le\delta_\varepsilon/4$ by the definitions of $\Gamma_y$ and $\Gamma_w$, and $\bphi D_Y\le\delta_\varepsilon/4$ and $\Lambda\bpsi D_W\le\delta_\varepsilon/4$ by the choice of $\bphi$ and $\bpsi$; since $\lambda_k\le\Lambda$, we obtain}
\begin{equation}\label{eq:inner-res-half}
\crev{\eta_y^{-1}r_k^y\le\delta_\varepsilon/2,\qquad \lambda_k\eta_w^{-1}r_k^w\le\delta_\varepsilon/2,\qquad\forall k\ge0.}
\end{equation}

\crev{\emph{Part (ii).} By Lemma~\ref{lem:db-output}, $\|d_t\|\le\varepsilon/4$, $[g(x_{t+1})]_+\le4s$, and $|\lambda_tg(x_{t+1})|\le4\Lambda s$. Since $\Lambda s=A s^{2-2\theta}=As^{1/p}=\varepsilon/40$ and $\Lambda\ge1$, we have $4s\le4\Lambda s=\varepsilon/10$. By Proposition~\ref{thm:pen-unpen} and $\gamma\ell_{\lambda_t}\le1$, the stationarity residual at $x_{t+1}$ is at most $2\|d_t\|\le\varepsilon/2$. By \eqref{eq:point-transfer}, \eqref{eq:inner-res-half}, $\|d_t\|\le\varepsilon/4$, and the last term in \eqref{eq:db-step}, $\eta_y^{-1}r^y(x_{t+1},y_t)\le\delta_\varepsilon/2+L_{xy}^\phi\gamma\varepsilon/4\le\delta_\varepsilon$ and $\lambda_t\eta_w^{-1}r^w(x_{t+1},w_t)\le\delta_\varepsilon/2+\Lambda L_{xw}^\psi\gamma\varepsilon/4\le\delta_\varepsilon$. These are the five conditions of Definition~\ref{def:eps-delta-KKT}, which proves (ii). Since $\lambda_t\le\Lambda$ and $\delta_\varepsilon\le\varepsilon^2/(1+\ell_\Lambda)$, Proposition~\ref{prop:KKTconnection}(ii) gives (iii); the bounds on $C_1$ and $C_2$ follow from $\eta_yL_{yy}^\phi\le1$ and $\eta_wL_{ww}^\psi\le1$. If $X=\mathbb R^n$, then by Proposition~\ref{thm:pen-unpen} the stationarity residual at $x_t$ equals $\|d_t\|\le\varepsilon/4$, the feasibility and complementary slackness bounds at $x_t$ follow from Lemma~\ref{lem:db-output}, and the inner residuals at $(x_t,y_t,w_t)$ satisfy \eqref{eq:inner-res-half}; this proves (iv).}

\crev{\nrev{\emph{Part (v).}} Since $p(2\theta-1)=p-1$, we have $s=\Theta(\varepsilon^p)$, $\Lambda=\Theta(\varepsilon^{1-p})$, $\delta_\varepsilon=\Theta(\varepsilon^{p+1})$, $\bphi=\Theta(\varepsilon^{p+1})$, and $\bpsi=\Theta(\varepsilon^{2p})$. Consequently, $L_{\fbeta}=\Theta(\varepsilon^{-(p+1)})$, $cL_{\gbeta}=\Theta(\varepsilon^{-(3p-1)})$, and $cC_\psi^2/s=\Theta(\varepsilon^{-(2p-1)})$, so that $L_{\mathcal V}=\Theta(\varepsilon^{-(3p-1)})$ because $p\ge1$. The remaining terms in \eqref{eq:db-step} are of orders $1$, $\varepsilon^{p-1}$, $\varepsilon^{p}$, and $\varepsilon^{2p-1}$, each of which dominates $\varepsilon^{3p-1}$. Thus $\gamma=\Theta(\varepsilon^{3p-1})$.}

\crev{By \eqref{eq:db-gap}, $\Delta_V\le C_\phi\operatorname{diam}(K)+8\Lambda[g(x_0)]_+=\mathcal O(\varepsilon^{1-p})$, so that $\Delta_V/(\gamma\alpha_0)=\mathcal O(\varepsilon^{2-4p})$. Since $1/(1-\theta)=2p$ and $(4p-2)/\theta=4p$, both terms in \eqref{eq:db-T} are $\mathcal O(\varepsilon^{-4p})$, and hence $T=\mathcal O(\varepsilon^{-4p})$. Consequently, $\alpha_T=\alpha_0(T+1)^{-1/(2p)}=\Omega(\varepsilon^2)$, and since $\delta_\varepsilon=\Theta(\varepsilon^{p+1})$ and $p\ge1$, the nonincreasing sequence $\{\tau_k\}$ satisfies $\tau_k\ge\tau_T=\Omega(\varepsilon^{p+1})$ for $0\le k\le T$. Since $\log(1+a)\ge a/(1+a)$ for $a\ge0$, the denominators in the definitions of $N_k$ and $M_k$ are bounded below by positive multiples of $\bphi$ and $\bpsi$, respectively, while $\Gamma_y$, $\Gamma_w$, $1/\tau_T$, and $1/s$ grow at most polynomially in $1/\varepsilon$. This gives the stated orders of $N_k$ and $M_k$. Since $p\ge1$, we have $2p\ge p+1$, hence $\sum_{k=0}^T(N_k+M_k)=\mathcal O(\varepsilon^{-6p}\log(1/\varepsilon))$, and \eqref{eq:db-total-work} follows from $4p=2/(1-\theta)$ and $6p=3/(1-\theta)$.}
\end{proof}

\begin{remark}[\nrev{A practical choice of parameters}]
\label{rem:alpha-schedules}
\nrev{The barrier parameter $\alpha_k$ in Theorem~\ref{thm:db-complexity} depends on $\theta$ and keeps $\alpha_k\le1$. In practice, a large barrier parameter in the initial iterations enforces a large decrease of the constraint value, after which the barrier parameter can be decreased at a rate that does not depend on $\theta$. Let $K_0\ge0$ be an integer, $\alpha_0>0$ (possibly $\alpha_0\gg1$), and $\bar\alpha>0$, and let
\begin{equation}\label{eq:alpha-practical}
\alpha_k\triangleq\alpha_0\quad\text{for }k<K_0,\qquad
\alpha_k\triangleq\max\Big\{\frac{\varepsilon^2}{128},\ \bar\alpha\Big(1+{k-K_0}\Big)^{-1/2}\Big\}\quad\text{for }k\ge K_0,
\end{equation}
so that, after $K_0$ iterations, $\alpha_k$ decreases at the rate $(k-K_0)^{-1/2}$ until it reaches $\varepsilon^2/128$. Let the remaining parameters be as in Theorem~\ref{thm:db-complexity}, let $K_1\triangleq K_0+\lceil [\bar\alpha^2-1]_+\rceil$, so that $\alpha_k\le1$ for all $k\ge K_1$, and let $\Delta_V'$ be the quantity $\Delta_V$ in \eqref{eq:db-gap} with $x_0$ replaced by $x_{K_1}$, so that $\Delta_V'\le C_\phi\operatorname{diam}(K)+c\,[g(x_{K_1})]_+$. Then parts (ii)--(iv) of Theorem~\ref{thm:db-complexity} hold for every integer
\begin{equation}\label{eq:T-practical}
T\ge K_0+3k_0\big(128\bar\alpha/\varepsilon^2\big)^2+64\Delta_V'/(\gamma\varepsilon^2),
\end{equation}
and part (i) holds at every active iteration $k\ge K_1$. Since $\alpha_k\ge\varepsilon^2/128$ for $k\ge K_0$, we have $\tau_k=\delta_\varepsilon$ for $k\ge K_0$ and $\tau_k=\min\{\delta_\varepsilon,16\alpha_0\}$ for $k<K_0$. Moreover, $[g(x_{K_1})]_+\le\max_{x\in K}[g(x)]_+$. Hence, by the proof of Theorem~\ref{thm:db-complexity}, for fixed $K_0$, $\alpha_0$, and $\bar\alpha$, the right-hand side of \eqref{eq:T-practical} is $\mathcal O(\varepsilon^{-4}+\varepsilon^{-4p})=\mathcal O(\varepsilon^{-4p})$, and $N_k$ and $M_k$ satisfy the bounds in Theorem~\ref{thm:db-complexity}(v). Therefore, the complexity bounds of Theorem~\ref{thm:db-complexity} hold for every $\theta\in[1/2,1)$.}

\nrev{More specifically, this leads to a two-phase algorithm with a warm-up phase with large barrier, and then re-initializing the algorithm with $x_{K_1}$, with the inner variables initialized at $y_{K_1-1}$ and $w_{K_1-1}$, in which $\alpha_k\le1$. Following the proof of Theorem~\ref{thm:db-complexity}, Lemmas~\ref{lem:hard-enforcement} and \ref{lem:db-merit} apply to iterates $k\geq K_1$, so that \eqref{eq:db-accumulation} holds with the sums taken over $K_1\le k<T$ and with $\Delta_V'$ in place of $\Delta_V$. Let $K_2\triangleq K_0+\lceil [(128\bar\alpha/\varepsilon^2)^2-1]_+\rceil$, then $K_1\le K_2\le K_0+(128\bar\alpha/\varepsilon^2)^2$ and $\alpha_k=\varepsilon^2/128$ for $k\ge K_2$. If $K_2>K_0$, then $(1+(K_2-K_0-1))^{1/2}<128\bar\alpha/\varepsilon^2$, and since $j\mapsto(1+j)^{-1/2}$ is decreasing, comparing the sum with an integral gives
\begin{equation*}
\sum_{k=K_1}^{K_2-1}\alpha_k\le\sum_{j=0}^{K_2-K_0-1}\frac{\bar\alpha}{(1+j)^{1/2}}\le2\bar\alpha k_0\Big(1+{K_2-K_0-1}\Big)^{1/2}<\frac{256\bar\alpha^2}{\varepsilon^2},
\end{equation*}
otherwise it holds trivially if $K_2=K_0$. Together with \eqref{eq:T-practical}, it yields $\sum_{k=K_2}^{T-1}\alpha_k=(T-K_2)\varepsilon^2/128>\Delta_V'/(2\gamma)+\sum_{k=K_1}^{K_2-1}\alpha_k$, which is \eqref{eq:db-horizon} for the second phase, with the index $K_0$ in Lemma~\ref{lem:db-output} replaced by $K_2$. Moreover, in Lemma~\ref{lem:db-output}, the minimum index selection of Algorithm~\ref{alg1} is taken over $K_1\le k<T$, and hence over $0\le k<T$, so the proof follows leading to $\|d_t\|<\varepsilon/4$ and $\psi(x_t,w_t)<3s$. At the index $t$, the remaining arguments in the proofs of Lemma~\ref{lem:db-output} and Theorem~\ref{thm:db-complexity} use only these two properties together with $\|d_t\|\le D$, $\lambda_t\le\Lambda$, $e_t\le s/4$, and \eqref{eq:inner-res-half}, which hold also if $t<K_1$.}

Finally, the parameters $s$ and $\Lambda$ in Theorem~\ref{thm:db-complexity} depend on the constants $\mu$ and $\theta$ of Assumption~\ref{assum:reg}, which may not be known in practice. However, this assumption is used only to guarantee that $\lambda_k<\Lambda$ and $\Lambda\rho_k\ge1/2$ at every active iteration, and both conditions are computed by the algorithm. Hence, for any $\Lambda\ge1$ and $s=\varepsilon/(40\Lambda)$, with \nrev{$\alpha_k$ and $T$ as in \eqref{eq:alpha-practical} and \eqref{eq:T-practical},} and the remaining parameters defined as in the theorem, the results of Theorem~\ref{thm:db-complexity} parts (ii)--(iv) hold whenever these two conditions are satisfied \nrev{at every active iteration $k\ge K_1$}. 
\end{remark}

\begin{corollary}[\crev{Complexity for $\theta=1/2$ and $\theta=3/4$}]\label{cor:db-regimes}
\crev{Under the conditions of Theorem~\ref{thm:db-complexity}, if $\theta=1/2$, then $\alpha_k=\alpha_0(k+1)^{-1/2}$, $\Lambda=A$ is independent of $\varepsilon$, $T=\mathcal O(\varepsilon^{-4})$, and the number of inner gradient evaluations is $\mathcal O(\varepsilon^{-6}\log(1/\varepsilon))$. If $\theta=3/4$, then $\alpha_k=\alpha_0(k+1)^{-1/4}$, $T=\mathcal O(\varepsilon^{-8})$, and the number of inner gradient evaluations is $\mathcal O(\varepsilon^{-12}\log(1/\varepsilon))$.}
\end{corollary}
\begin{proof}
Substitute $p=1$ and $p=2$, respectively, into Theorem~\ref{thm:db-complexity}(v).
\end{proof}

\section{\crev{Numerical Experiments}}\label{sec:numeric}
\crev{In this section, we evaluate the performance of the proposed method (iDB-PD) on two instances of the semi-infinite safe reinforcement learning problem \eqref{eq:safe-rl}. In the first one, $W$ is a simplex implying that the semi-infinite constraint reduces to finitely many constraints, while in the second experiment, $W$ is a Euclidean ball and the problem has a continuum of constraints. We compare iDB-PD with two methods: \emph{gradient descent multi-ascent} (GDMA) applied to the penalty reformulation $\min_{x}\max_{y\in Y,w\in W}\phi(x,y)+\sigma\psi(x,w)$ with a fixed penalty parameter $\sigma\in\{0.1,1,10\}$ (denoted by rho in the legends), and an \emph{adaptive discretization} method based on the approach of \citet{blankenship1976infinitely}. The latter replaces $Y$ and $W$ with finite subsets, to which the maximizers of $\phi(x_k,\cdot)$ and $\psi(x_k,\cdot)$ are added at every iteration, and applies one simultaneous gradient descent-ascent step of Cooper\footnote{\url{https://github.com/cooper-org/cooper}} to the resulting restricted problem. All experiments are implemented in Python with PyTorch and run on Google Colab using a CPU runtime with high RAM.}

\crev{In both problems $X=\mathbb R^n$; hence, $\lambda_k$ is computed by the closed form \eqref{eq:lambdak} with the normalized barrier function \eqref{eq:normalized-barrier}, and $x_{k+1}=x_k+\gamma d_k$ with $d_k=-\nabla_x\phi(x_k,y_k)-\lambda_k\nabla_x\psi(x_k,w_k)$. Since the constants $\mu$ and $\theta$ in Assumption~\ref{assum:reg} are not known for these problems, the step-sizes are tuned. 
For iDB-PD, we use a constant stepsize $\gamma$, the threshold $s=10^{-3}$, $N_k=30\lceil\log(k+2)\rceil$, $M_k=75\lceil\log(k+2)\rceil$, and the inner stepsizes $1/\bphi$ and $1/\bpsi$.
The barrier parameter follows the schedule \eqref{eq:alpha-practical} of Remark~\ref{rem:alpha-schedules} selected as $\alpha_k=\alpha_0$ for $k<K_0$ and $\alpha_k=\bar\alpha(1+k-K_0)^{-1/2}$ for $k\ge K_0$. GDMA uses the same stepsize $\gamma$ and the same inner updates as iDB-PD. All methods are initialized from the same point $x_0$ with i.i.d.\ Gaussian entries of standard deviation $10^{-2}$. For all methods, we report the objective value $f(x_k)$ and the infeasibility $[g(x_k)]_+$, which are evaluated exactly.}

\subsection{\crev{Finitely Many Safety Constraints}}\label{sec:num-finite}
\crev{We consider problem \eqref{eq:safe-rl} on the deterministic $8\times 8$ Frozen Lake environment of the Gymnasium library\footnote{\url{https://gymnasium.farama.org/environments/toy_text/frozen_lake/}} with a tabular softmax policy parameterized by $x\in\mathbb{R}^{64\times 4}$ and the discount factor $0.99$. We use $m=2$ reward functions, namely the indicator of reaching the goal and the decrease of the Manhattan distance to the goal divided by $14$, and we denote by $C_j(x)$ the discounted cost of entering hole $j$, for $j=1,\dots,\ell$ with $\ell=10$. Therefore, $\phi(x,y)=-\sum_{i=1}^{m}y_iJ_i(x)$ with $Y=\Delta_m$, and $\psi(x,w)=\sum_{j=1}^{\ell}w_jC_j(x)-b$ with $W=\Delta_\ell$ and $b=0.05$, so that $g(x)=\max_{1\le j\le\ell}C_j(x)-b$. The returns, the costs, and their gradients are computed exactly. We run all methods for $T=5000$ iterations with $\gamma=2\times10^{-3}$, $\Lambda=10^{2}$, $\bphi=\bpsi=10^{-2}$, $\alpha_0=50$, $K_0=300$, and $\bar\alpha=10$; adaptive discretization uses the primal stepsize $10^{-4}$ and the dual stepsize $10^{-2}$. The stationarity measure is $\|d_k\|$ for iDB-PD, $\|\nabla_x\phi(x_k,y_k)+\sigma\nabla_x\psi(x_k,w_k)\|$ for GDMA, and the norm of the gradient of the restricted Lagrangian with respect to $x$ for adaptive discretization; the complementary slackness is $|\lambda_kg(x_k)|$, where $\lambda_k$ is the multiplier of the corresponding method.}

\begin{figure}[t]
{\begin{minipage}{\textwidth}
\begin{minipage}{0.32\textwidth}
\centering
\includegraphics[width=\linewidth]{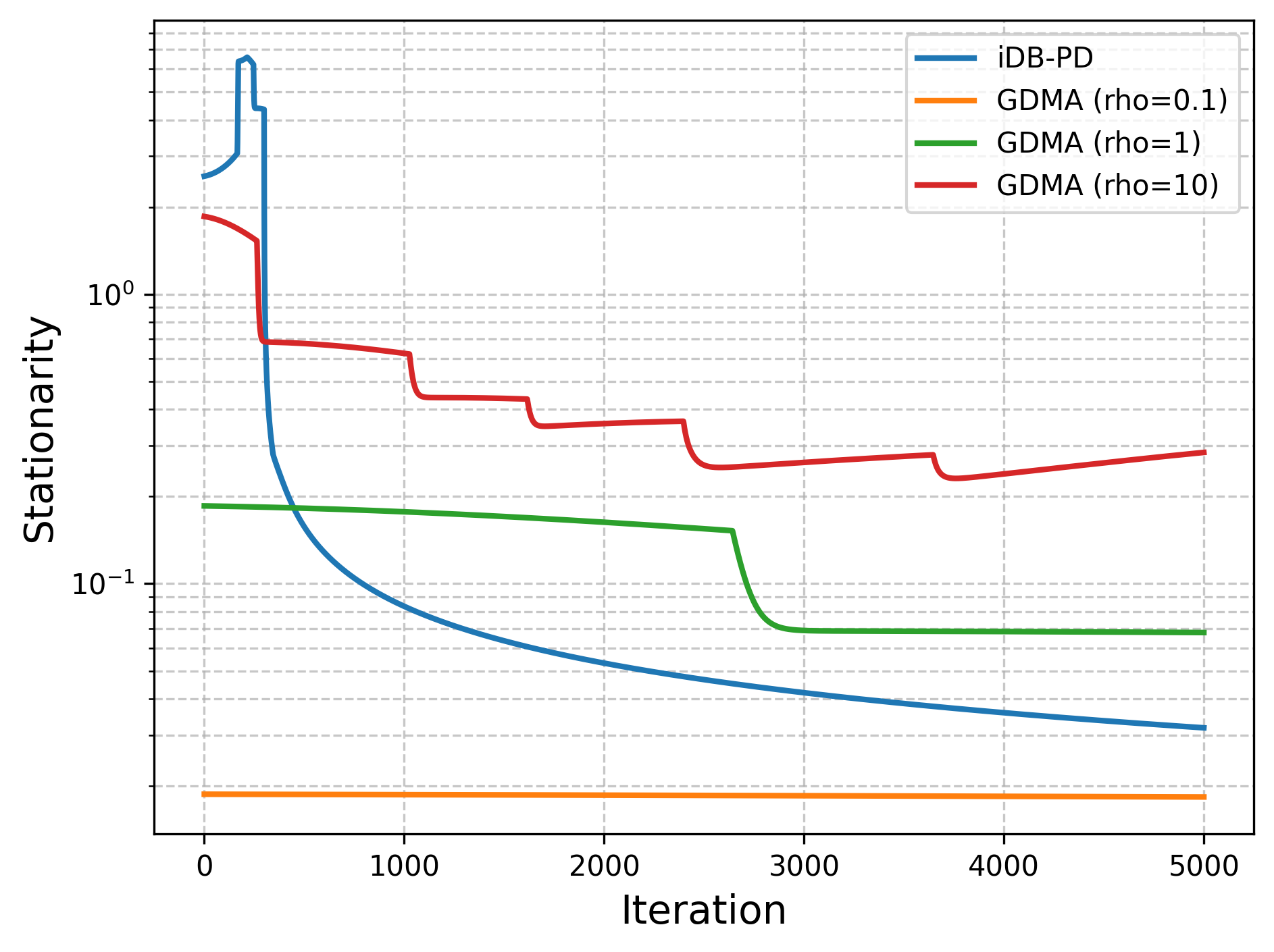}
\end{minipage}
\hfill
\begin{minipage}{0.32\textwidth}
\centering
\includegraphics[width=\linewidth]{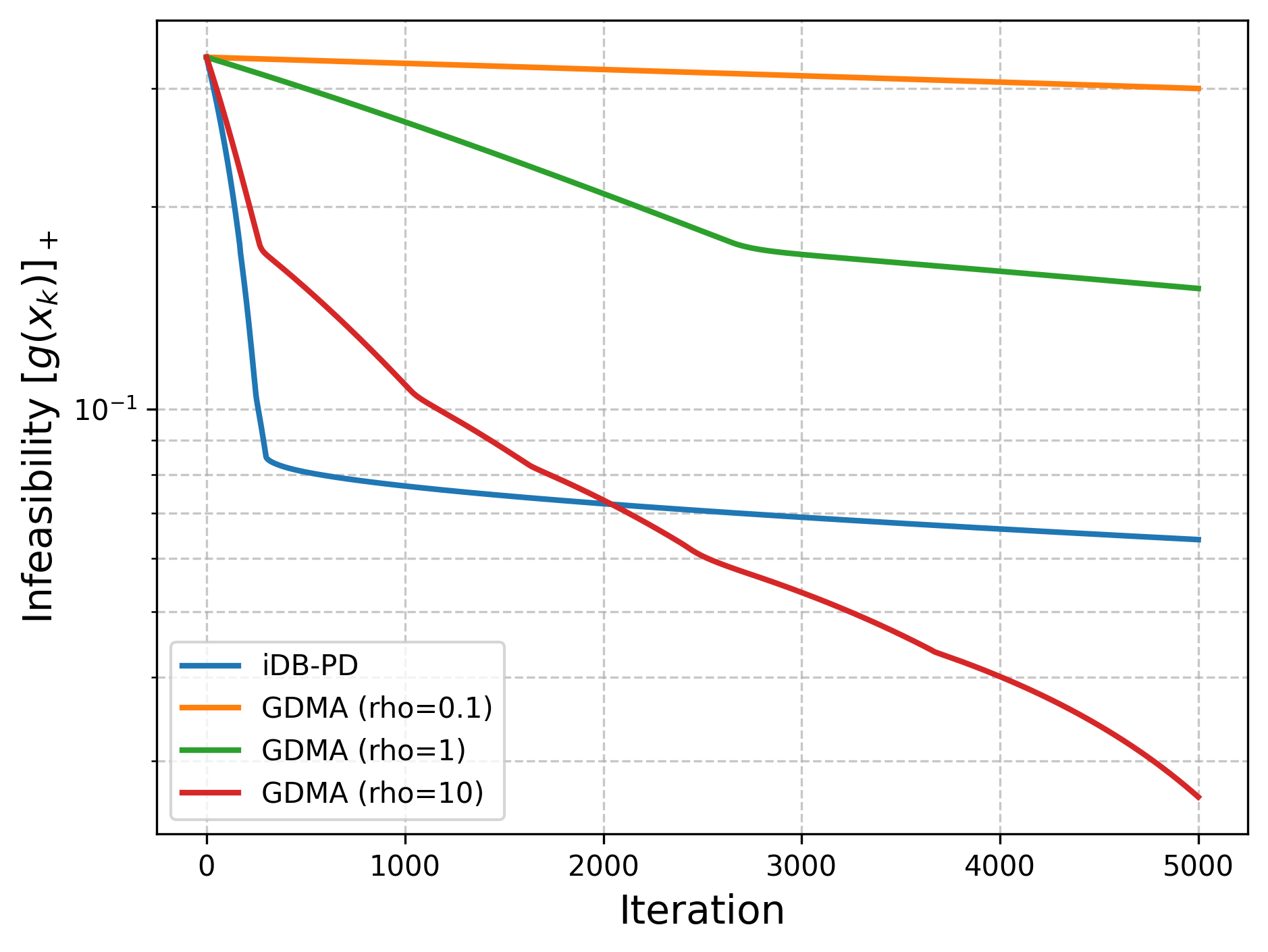}
\end{minipage}
\hfill
\begin{minipage}{0.32\textwidth}
\centering
\includegraphics[width=\linewidth]{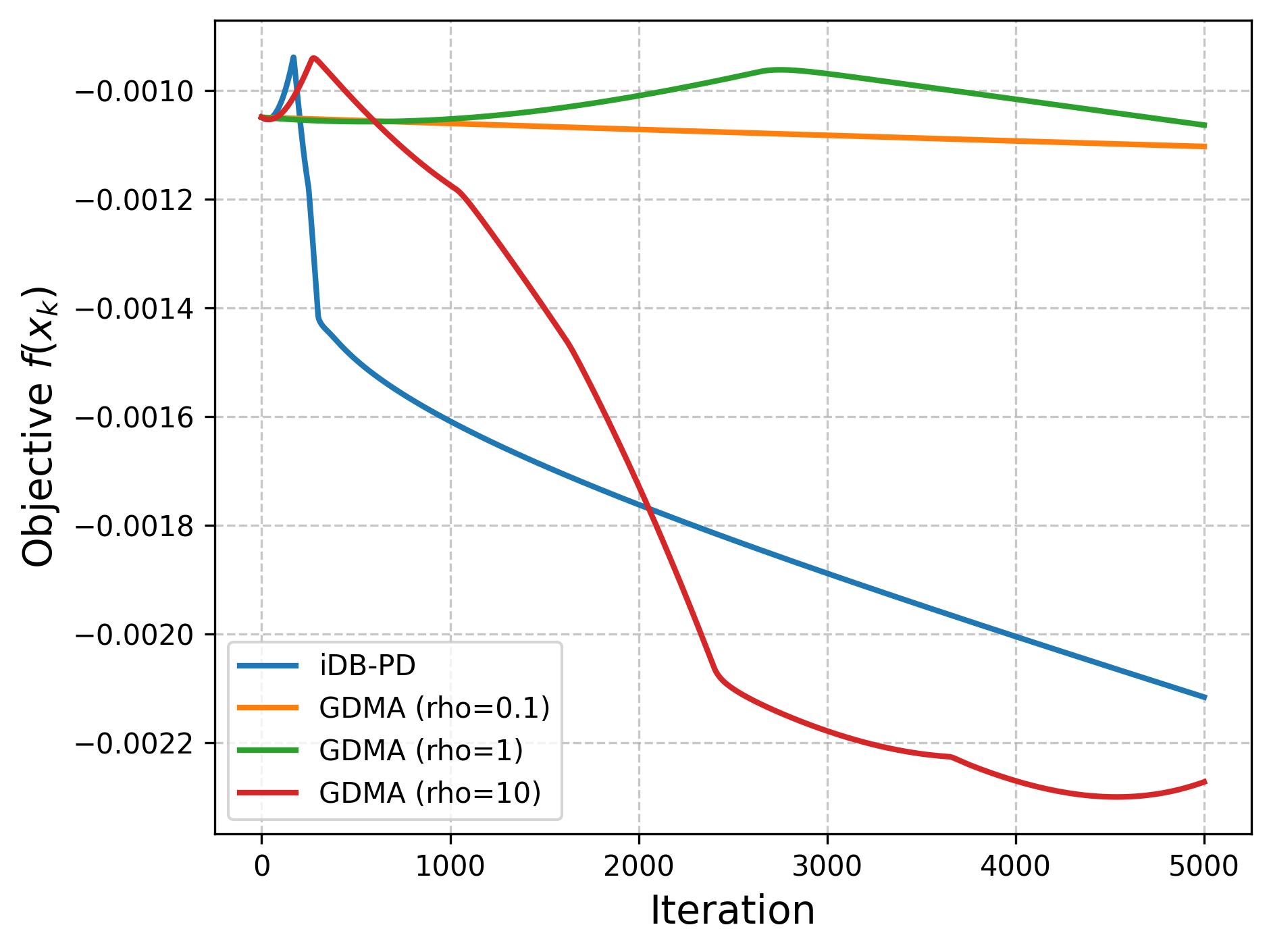}
\end{minipage}
\end{minipage}}
\caption{\crev{iDB-PD vs GDMA on the Frozen Lake problem in terms of stationarity (left), infeasibility (middle), and objective value (right).}}\label{fig:frozenlake-idbpd-gdma}
\end{figure}

\begin{figure}[t]
{\begin{minipage}{\textwidth}
\begin{minipage}{0.32\textwidth}
\centering
\includegraphics[width=\linewidth]{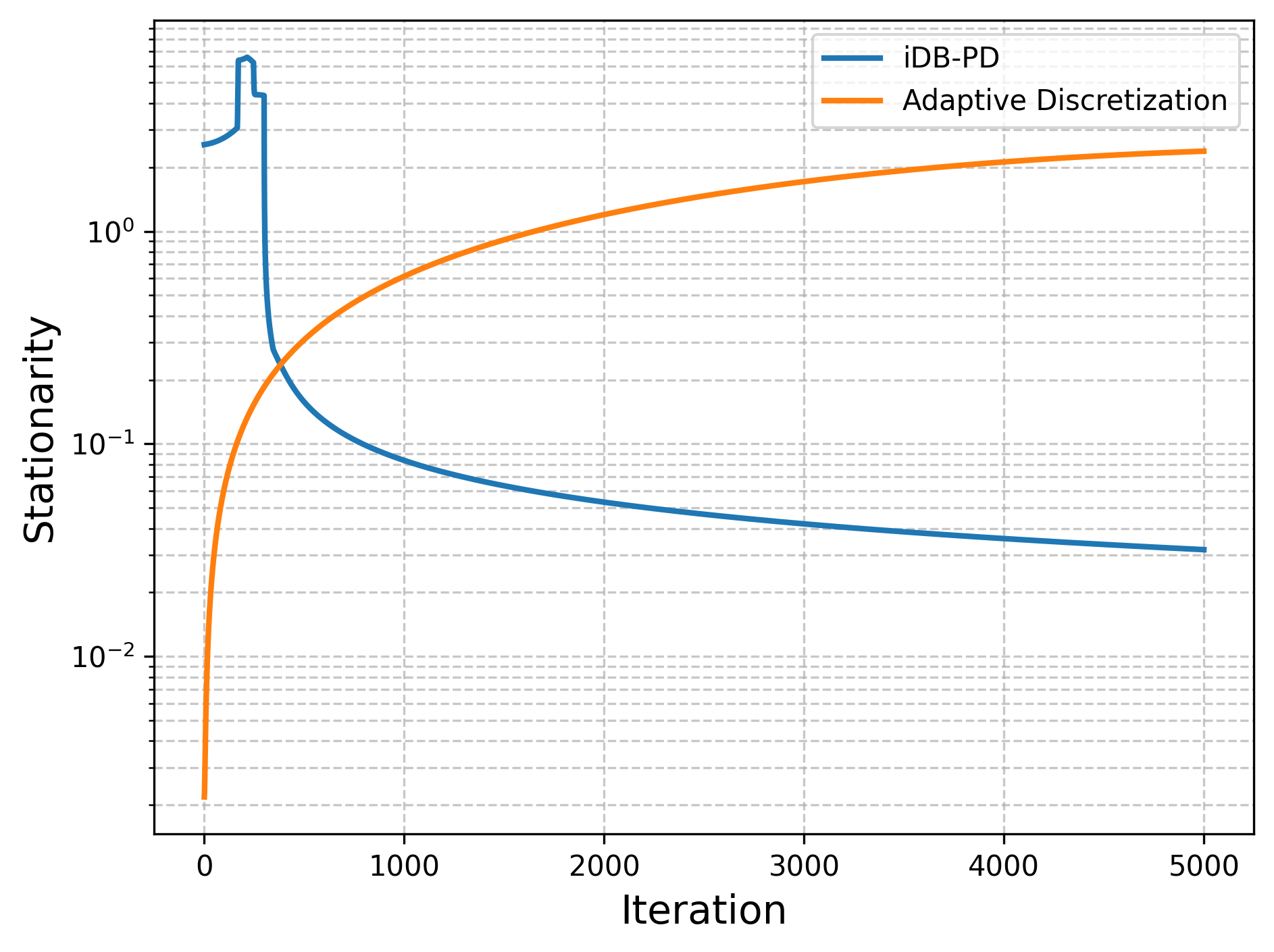}
\end{minipage}
\hfill
\begin{minipage}{0.32\textwidth}
\centering
\includegraphics[width=\linewidth]{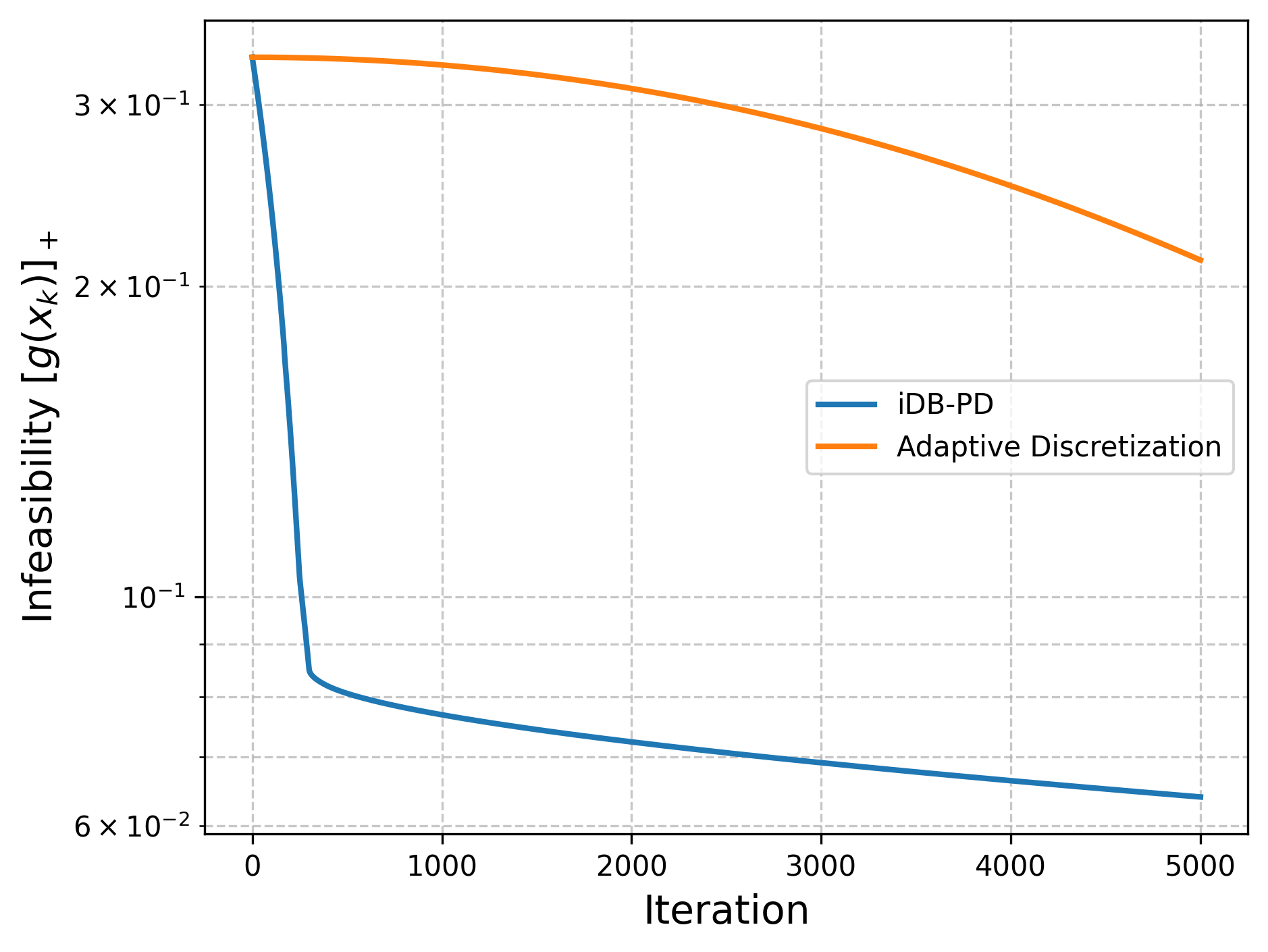}
\end{minipage}
\hfill
\begin{minipage}{0.32\textwidth}
\centering
\includegraphics[width=\linewidth]{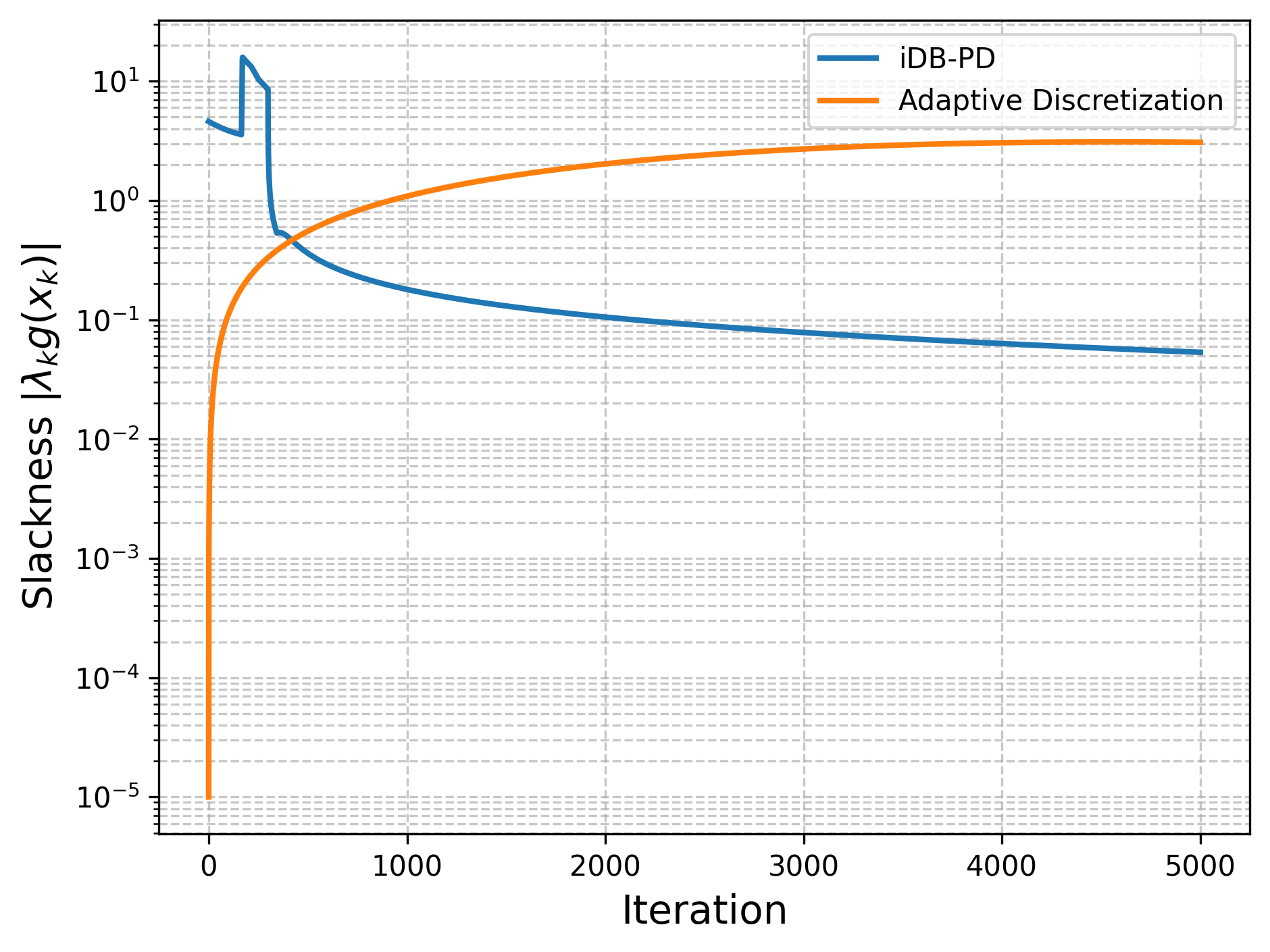}
\end{minipage}
\end{minipage}}
\caption{\crev{iDB-PD vs adaptive discretization on the Frozen Lake problem in terms of stationarity (left), infeasibility (middle), and complementary slackness (right).}}\label{fig:frozenlake-idbpd-ad}
\end{figure}

\crev{\textbf{iDB-PD vs GDMA.} In Figure~\ref{fig:frozenlake-idbpd-gdma}, we compare iDB-PD with GDMA for different penalty parameters. We observe that the performance of GDMA is highly sensitive to the choice of $\sigma$, with a small $\sigma$ the stationarity measure is small but there is almost no progress toward feasibility, whereas a larger $\sigma$ reduces the infeasibility at the expense of a larger stationarity measure that does not decrease steadily. In contrast, after the initial iterations, in which the large barrier parameter enforces a rapid decrease of the constraint violation, iDB-PD steadily decreases the stationarity measure and the objective value while it keeps improving feasibility. We note that GDMA with $\sigma=10$ eventually attains a smaller infeasibility; however, its stationarity measure is roughly an order of magnitude larger than that of iDB-PD. Overall, iDB-PD achieves a better balance among the three criteria without tuning a penalty parameter.}

\crev{\textbf{iDB-PD vs adaptive discretization.} From Figure~\ref{fig:frozenlake-idbpd-ad} we observe that iDB-PD outperforms adaptive discretization in all three measures. In particular, iDB-PD reduces the infeasibility significantly faster, and its stationarity measure and complementary slackness decrease along the iterations, while those of adaptive discretization increase. A possible reason is that the multiplier of adaptive discretization is updated by a gradient ascent step and adapts slowly to the constraint violation, whereas iDB-PD computes the multiplier at every iteration from the direction-finding subproblem.}

\subsection{\crev{A Continuum of Safety Constraints}}\label{sec:num-continuum}
\crev{Next, we consider an instance of \eqref{eq:safe-rl} in which the semi-infinite constraint cannot be reduced to finitely many constraints. An agent moves on an $8\times8$ grid with four actions. With probability $0.9$ it moves to the neighboring cell in the chosen direction, and with probability $0.1$ in a direction drawn uniformly at random; a move off the grid leaves the state unchanged. The initial distribution is uniform, the discount factor is $\varrho=0.9$, and the policy is a tabular softmax policy with $x\in\mathbb R^{64\times4}$. Let $p(\mathrm s)\in\{0,\dots,7\}^2$ denote the position of cell $\mathrm s$. We consider $m=3$ reward functions $r_i(\mathrm s)=a_i\exp(-\|p(\mathrm s)-t_i\|^2/4.5)$ with targets $t_i\in\{(0,7),(7,7),(7,0)\}$ and $a=(1,0.9,0.8)$, and $\ell=6$ hazards with cost functions $c_j(\mathrm s)=\exp(-\|p(\mathrm s)-h_j\|^2/2)$ and $h_j\in\{(1,6),(6,6),(6,1),(3,4),(4,3),(2,2)\}$. Following the common practice in policy optimization, we add an entropy bonus to each reward, i.e., $J_i(x)=\mathbb E_{p_0,\pi_x,P}\big[\sum_{t=0}^\infty\varrho^t\big(r_i(\mathrm s_t)-\tau\log\pi_x(\mathrm a_t\,|\,\mathrm s_t)\big)\big]$ with $\tau=0.02$. The weights of the hazards in the safety cost are assumed to be known only up to a Euclidean ball, i.e., $c_w=\sum_{j=1}^{\ell}(\bar w+rw_j)c_j$ with $\bar w=1/6$ and $r=0.1$, where $w$ belongs to the unit Euclidean ball $W\subset\mathbb R^\ell$, and the budget is $b=0.65$. Let $C_j(x)$ denote the discounted cost of $c_j$ and $C(x)\triangleq(C_1(x),\dots,C_\ell(x))$. Then $\phi(x,y)=-\sum_{i=1}^{m}y_iJ_i(x)$ with $Y=\Delta_m$, and}
\begin{equation}\label{eq:continuum-psi}
\crev{\psi(x,w)=\sum_{j=1}^{\ell}(\bar w+rw_j)C_j(x)-b,\qquad g(x)=\max_{w\in W}\psi(x,w)=\bar w\sum_{j=1}^{\ell}C_j(x)+r\|C(x)\|-b.}
\end{equation}
\crev{Note that the maximizer of $\psi(x,\cdot)$ over $W$ is $C(x)/\|C(x)\|$, which varies continuously with $x$ over the unit sphere; hence, the constraint cannot be replaced by finitely many of the constraints $\psi(\cdot,w)\le0$, and the closed form of $g$ in \eqref{eq:continuum-psi} is only used to evaluate the infeasibility. Moreover, in terms of the discounted state-action occupancy measure this problem is convex, which allows us to compute its optimal value $f^*$ and the optimal multiplier $\lambda^*$ of the constraint with CVXPY which we use them as reference values in the plots.}

\crev{We run all methods for $T=10^4$ iterations with $\gamma=0.15$, $\Lambda=20$, $\bphi=\bpsi=0.1$, $K_0=0$, and $\bar\alpha=10$; adaptive discretization uses the primal stepsize $\gamma$ and the dual stepsize $10$. In this problem, the maximizers $\ystar(x)$ and $\wstar(x)$ of the regularized inner problems are available in closed form, and so are $\nabla\fbeta(x)$ and $\nabla\gbeta(x)$ by Lemma~\ref{lem:pen-obj-env}(ii). Therefore, we evaluate all methods with the same measures, defined through the least-squares multiplier $\hat\lambda(x)\triangleq[-\langle\nabla\fbeta(x),\nabla\gbeta(x)\rangle]_+/\|\nabla\gbeta(x)\|^2$, namely, the stationarity measure $\|\nabla\fbeta(x_k)+\hat\lambda(x_k)\nabla\gbeta(x_k)\|=\min_{\lambda\ge0}\|\nabla\fbeta(x_k)+\lambda\nabla\gbeta(x_k)\|$ and the complementary slackness $\hat\lambda(x_k)|g(x_k)|$.}

\begin{figure}[t]
{\begin{minipage}{\textwidth}
\begin{minipage}{0.32\textwidth}
\centering
\includegraphics[width=\linewidth]{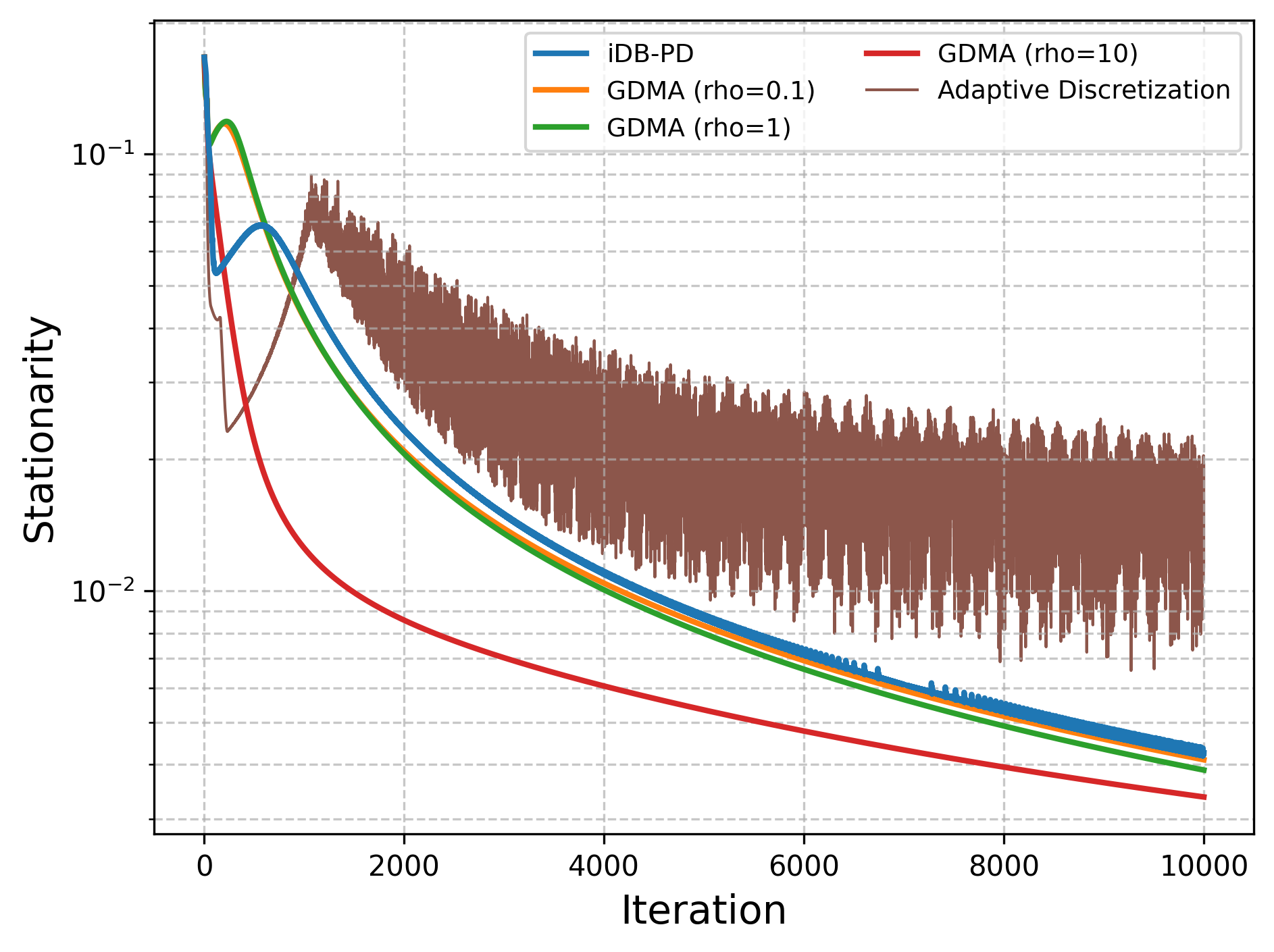}
\end{minipage}
\hfill
\begin{minipage}{0.32\textwidth}
\centering
\includegraphics[width=\linewidth]{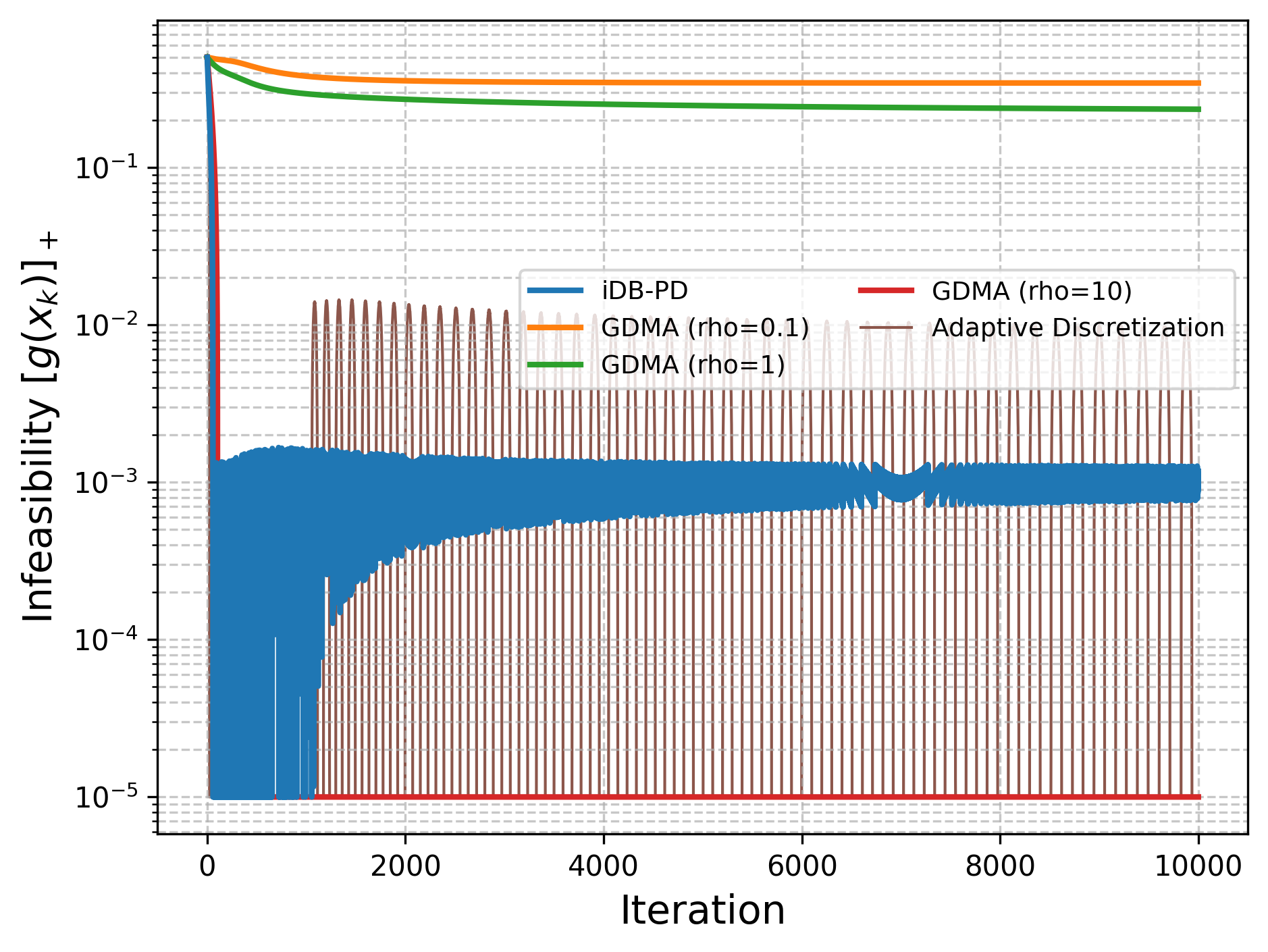}
\end{minipage}
\hfill
\begin{minipage}{0.32\textwidth}
\centering
\includegraphics[width=\linewidth]{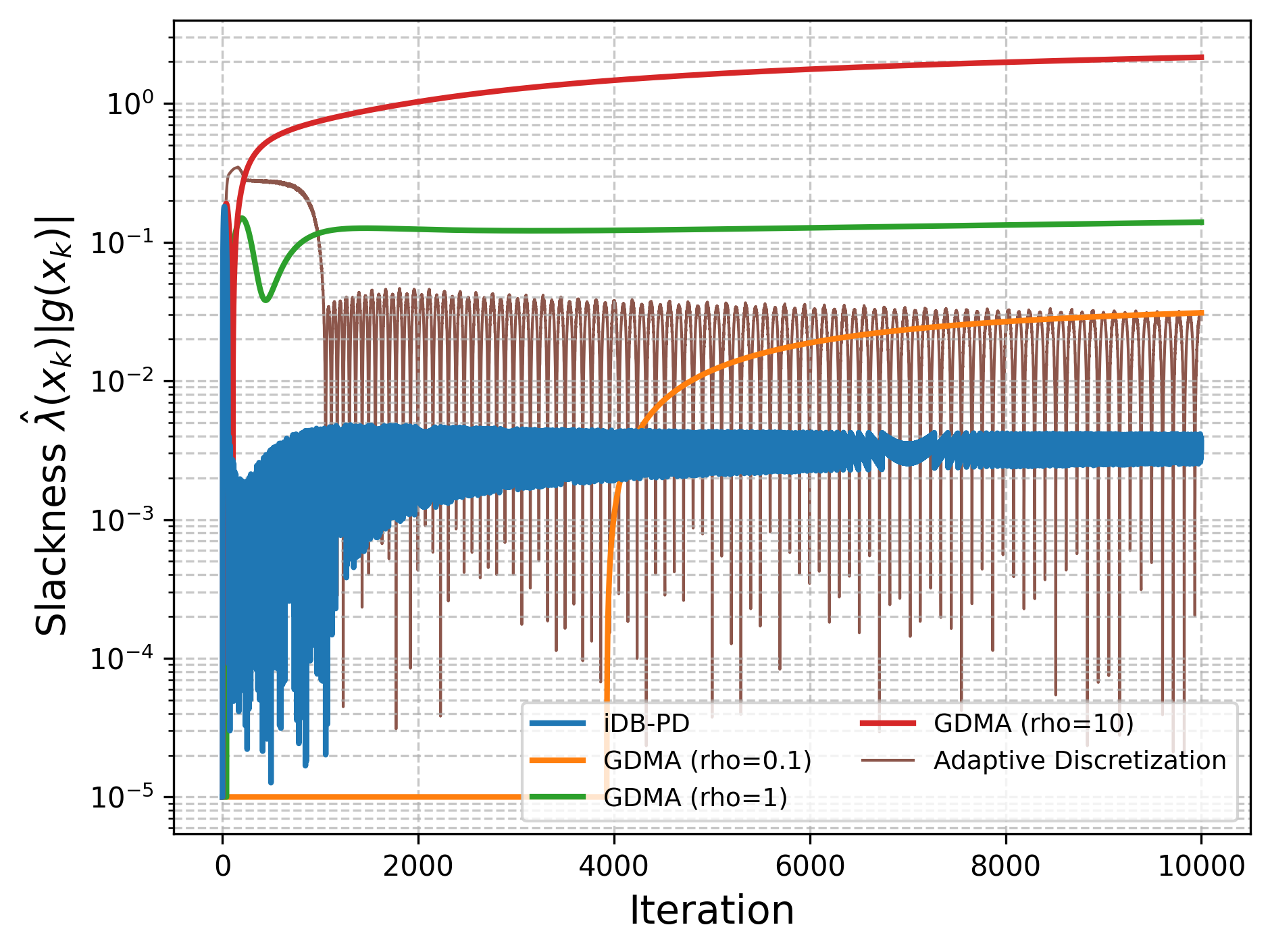}
\end{minipage}\\[0.4em]
\begin{minipage}{0.32\textwidth}
\centering
\includegraphics[width=\linewidth]{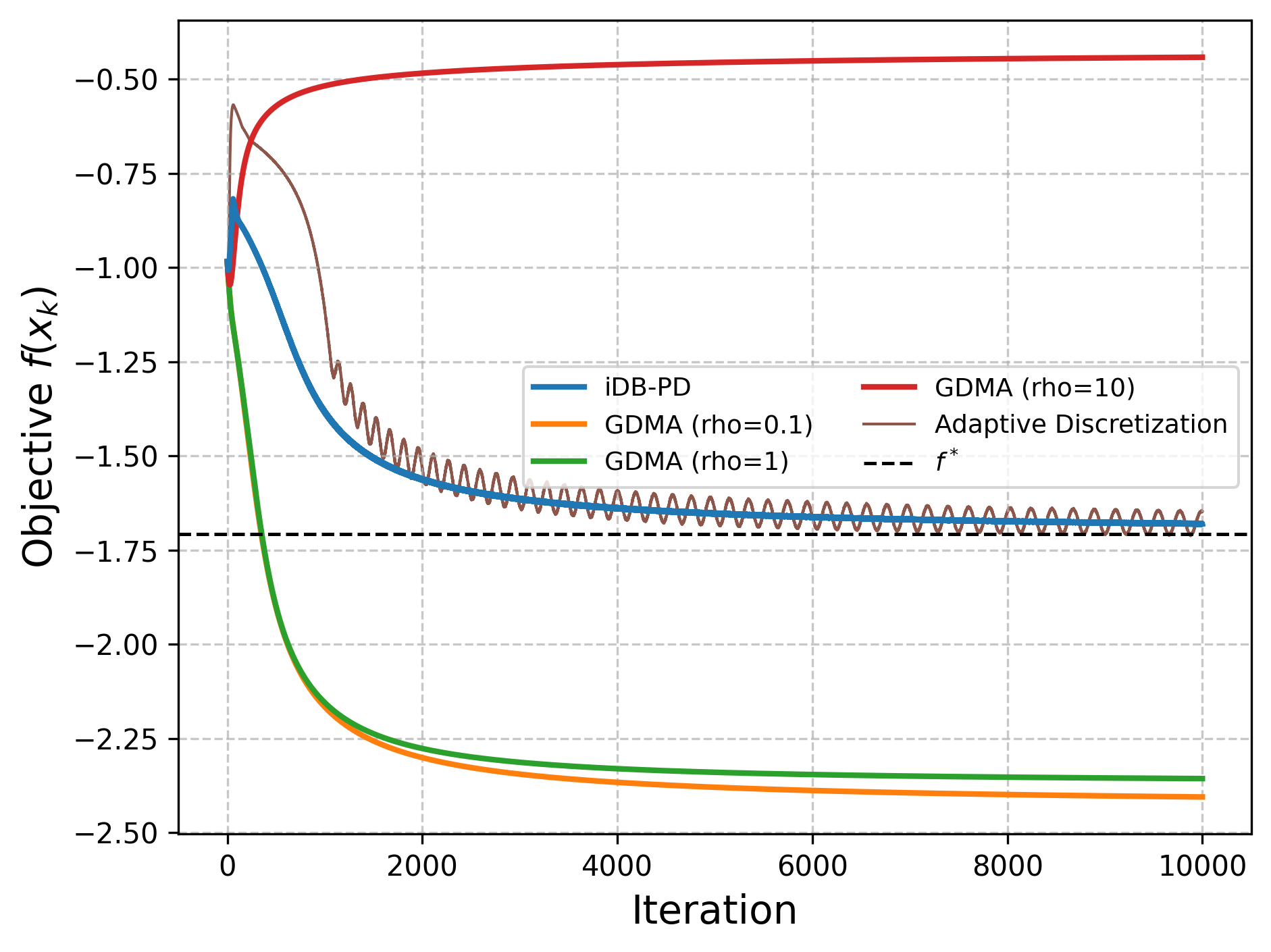}
\end{minipage}
\hfill
\begin{minipage}{0.32\textwidth}
\centering
\includegraphics[width=\linewidth]{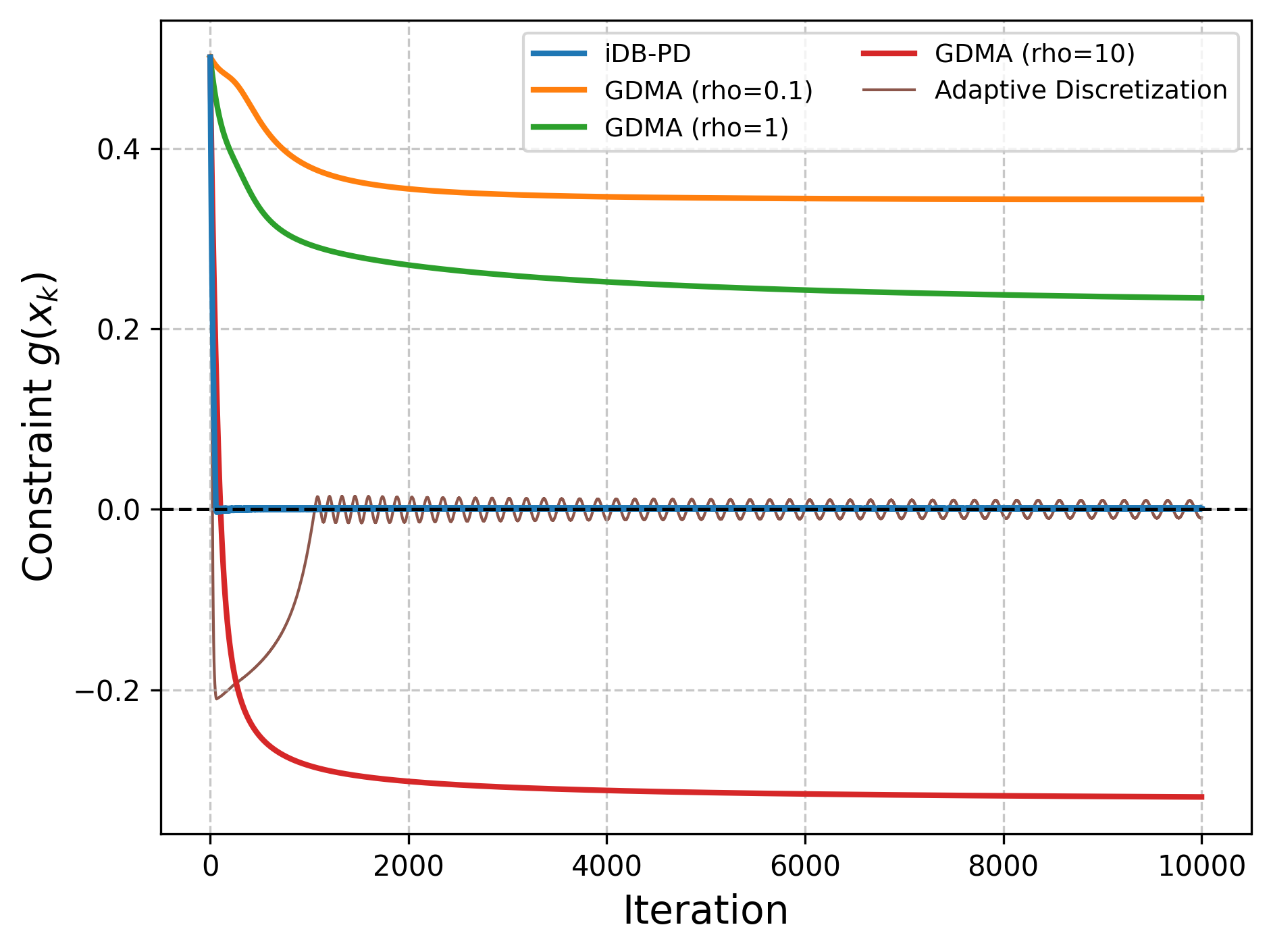}
\end{minipage}
\hfill
\begin{minipage}{0.32\textwidth}
\centering
\includegraphics[width=\linewidth]{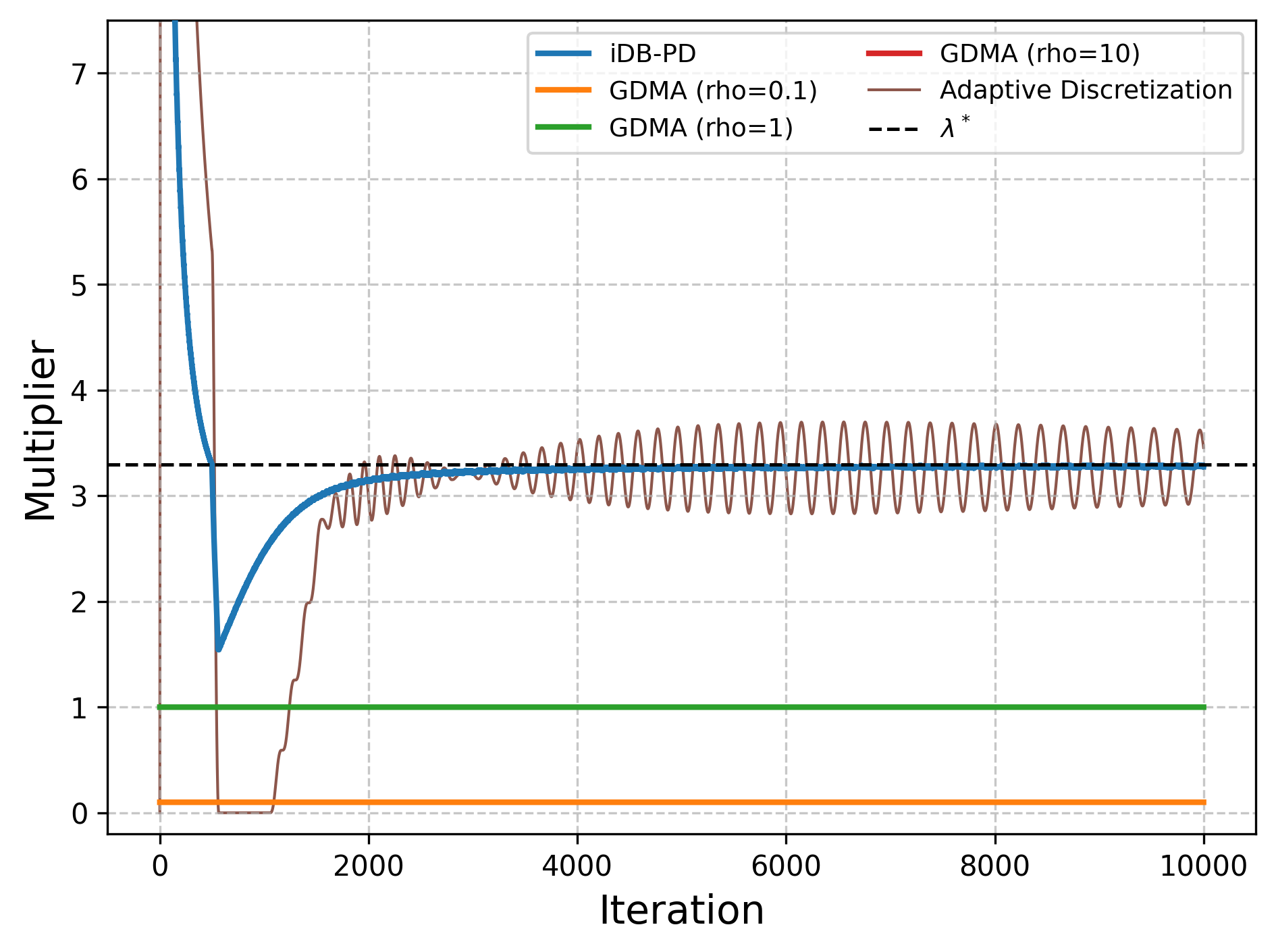}
\end{minipage}
\end{minipage}}
\caption{\crev{iDB-PD vs GDMA and adaptive discretization on the problem with a continuum of safety constraints. Top row: stationarity, infeasibility, and complementary slackness. Bottom row: objective value, constraint value, and the multiplier used by each method.  The dashed lines indicate $f^*$, $0$, and $\lambda^*$, respectively.}}\label{fig:continuum}
\end{figure}

\crev{The results are depicted in Figure~\ref{fig:continuum}. We observe that a fixed penalty parameter favors either the objective or feasibility. In particular, the iterates of GDMA with $\sigma\in\{0.1,1\}$ approach infeasible points whose objective values are below $f^*$, while with $\sigma=10$ they approach a feasible point with a significantly larger objective value. In both cases, the stationarity measure decreases but the complementary slackness remains large; indeed, GDMA can approach a KKT point only if $\sigma$ matches the optimal multiplier $\lambda^*$, which is not known in advance. In contrast, iDB-PD adjusts the multiplier dynamically, and its average multiplier approaches $\lambda^*$. Consequently, the objective value and the constraint value of iDB-PD approach $f^*$ and zero, respectively, and it attains, on average, the smallest complementary slackness among all methods with a stationarity measure comparable to that of GDMA. Adaptive discretization also updates its multiplier and approaches a neighborhood of the solution; however, its iterates oscillate, its constraint violation and stationarity measure are noticeably larger than those of iDB-PD, and it needs to store a set of discretization points that grows with the number of iterations. These results highlight the advantage of the dynamic multiplier of iDB-PD in balancing optimality and feasibility for problems with infinitely many constraints.}

\section{Conclusion}\label{sec:conclusion}
\crev{We studied nonsmooth nonconvex optimization problems with a max-structured objective and a semi-infinite constraint over a closed convex set, in which the inner maximization problems are merely concave. Quadratic regularization of the maximization variables yields smooth max-functions with an explicit bound on the approximation error. We proposed an inexact dynamic barrier primal-dual method that computes the search direction from a subproblem with a normalized barrier function and a penalized slack variable, which is feasible at every iterate and is solved through a one-dimensional dual problem. Under a {\L}ojasiewicz-type regularity condition with exponent $\theta\in[1/2,1)$, we showed that the slack variable vanishes at every active iteration and that the method computes an $\mathcal O(\varepsilon)$-KKT point of the original problem within $\mathcal O(\varepsilon^{-2/(1-\theta)})$ outer iterations and $\mathcal O(\varepsilon^{-3/(1-\theta)}\log(1/\varepsilon))$ inner gradient evaluations. }


\bibliographystyle{plainnat}
\bibliography{biblio}

\end{document}